\documentclass[10pt,twoside]{article}

\usepackage[
  paperwidth=170mm,paperheight=240mm,
  inner=21mm,outer=21mm,top=22mm,bottom=22mm,
  headheight=13pt,headsep=14pt,footskip=20pt
]{geometry}

\usepackage[T1]{fontenc}
\usepackage{amsmath,amssymb,amsthm,mathtools,mathrsfs}
\IfFileExists{newtxtext.sty}{%
  \usepackage{newtxtext,newtxmath}%
}{%
  \usepackage{mathptmx}
  \DeclareSymbolFont{cmletters}{OML}{cmm}{m}{it}
  \let\jmath\relax
  \DeclareMathSymbol{\jmath}{\mathord}{cmletters}{"7C}%
}

\usepackage{microtype}
\usepackage{graphicx}
\usepackage{tikz-cd}
\usepackage{enumitem}
\usepackage{titlesec}
\usepackage{fancyhdr}
\usepackage{needspace}

\usepackage[all]{xy}

\makeatletter
\renewcommand\normalsize{%
  \@setfontsize\normalsize{10.5pt}{13.6pt}%
  \abovedisplayskip=8pt plus 2pt minus 2pt
  \belowdisplayskip=8pt plus 2pt minus 2pt
  \abovedisplayshortskip=0pt plus 2pt
  \belowdisplayshortskip=6pt plus 2pt minus 2pt
}
\makeatother
\normalsize
\titleformat{\section}
  {\normalfont\fontsize{11.8}{14.5}\selectfont\bfseries}
  {\thesection}{0.65em}{}
\titlespacing*{\section}{0pt}{20pt plus 4pt minus 2pt}{9pt}
\titleformat{\subsection}
  {\normalfont\normalsize\bfseries}
  {\thesubsection}{0.65em}{}
\titlespacing*{\subsection}{0pt}{14pt plus 3pt minus 2pt}{7pt}
\fancypagestyle{plain}{%
  \fancyhf{}

}

\usepackage[breaklinks,colorlinks,citecolor=teal,linkcolor=teal,urlcolor=teal,pagebackref,hyperindex]{hyperref}
\usepackage{bookmark}
\usepackage[capitalise,nameinlink,noabbrev]{cleveref}
\hypersetup{%
  pdftitle={GW-ideals and rational connectedness},
  pdfauthor={Bohui Chen, Cheng-Yong Du, Fengyu Jiang}%
}

\newtheoremstyle{result}
  {6pt}{6pt}{\itshape}{0pt}{\bfseries}{.}{0.5em}
  {\thmname{#1}\thmnumber{ #2}\thmnote{\normalfont\ (#3)}}
\newtheoremstyle{statement}
  {6pt}{6pt}{\normalfont}{0pt}{\bfseries}{.}{0.5em}
  {\thmname{#1}\thmnumber{ #2}\thmnote{\normalfont\ (#3)}}
\theoremstyle{result}
\newtheorem{theorem}{Theorem}[section]
\newtheorem{proposition}[theorem]{Proposition}
\newtheorem{prop}[theorem]{Proposition}
\newtheorem{lemma}[theorem]{Lemma}
\newtheorem{corollary}[theorem]{Corollary}
\newtheorem{coro}[theorem]{Corollary}

\newtheorem{definition}[theorem]{Definition}
\newtheorem{defn}[theorem]{Definition}

\theoremstyle{statement}

\newtheorem{remark}[theorem]{Remark}
\newtheorem*{remark*}{Remark}

\newtheorem{question}[theorem]{Question}
\numberwithin{equation}{section}
\setlist[enumerate,1]{label=\textup{(\roman*)},leftmargin=*,
  topsep=4pt,itemsep=2pt,parsep=0pt}
\setlist[itemize]{leftmargin=*,topsep=4pt,itemsep=2pt,parsep=0pt}

\newcommand{\Q}{\mathbb{Q}}
\newcommand{\R}{\mathbb{R}}
\newcommand{\C}{\mathbb{C}}
\newcommand{\Z}{\mathbb{Z}}

\newcommand{\cO}{\mathcal{O}}

\DeclareMathOperator{\Bl}{Bl}
\DeclareMathOperator{\ev}{ev}
\DeclareMathOperator{\id}{id}
\DeclareMathOperator{\Ann}{Ann}

\DeclareMathOperator{\SRC}{SRC}
\DeclareMathOperator{\SUR}{SUR}
\newcommand{\pt}{\mathrm{pt}}
\newcommand{\vir}{\mathrm{vir}}

\newcommand{\msf}{\mathsf}
\newcommand{\mc}{\mathcal}

\def\0{\infty}
\newcommand{\cplane}{\C}
\newcommand{\integer}{\Z}
\newcommand{\rone}{\R}
\newcommand{\ration}{\Q}
\newcommand{\qq}{\quad}
\newcommand{\co}{\colon\thinspace}
\newcommand{\rto}{\rightarrow}

\newcommand{\al}{\alpha}
\newcommand{\ual}{\underline\alpha}
\newcommand{\M}{\overline{\mathscr M}}
\renewcommand{\P}{\mathbb P}
\newcommand{\T}{\mathsf T}
\newcommand{\V}{\mathsf V}
\newcommand{\E}{\mathsf E}
\newcommand{\I}{\mathsf I}
\newcommand{\B}{\mathsf B}
\newcommand{\F}{\mathsf F}
\newcommand{\sP}{\mathsf P}
\newcommand{\f}{\mathsf f}
\newcommand{\Eff}{\mathrm{Eff}}
\newcommand{\Cont}{\mathrm{Cont}}
\newcommand{\aut}{\mathrm{Aut}}
\newcommand{\dimc}{\dim_{\C}}
\newcommand{\vdimc}{\mathrm{vdim}_{\C}}

\renewcommand{\le}{\leqslant}
\renewcommand{\ge}{\geqslant}
\allowdisplaybreaks[2]

\title{GW-ideals, symplectic blowups and rational connectedness}
\author{Bohui Chen\thanks{Department of Mathematics and Yangtz Center of Mathematics,
Sichuan University, Chengdu 610065, China. Email: \texttt{chenbohui@scu.edu.cn}.}
\and Cheng-Yong Du\thanks{School of Mathematical Sciences, Sichuan Normal University,
Chengdu 610066, China. Email: \texttt{cyd9966@hotmail.com}.}
\and Fengyu Jiang\thanks{Department of Mathematics, Sichuan University,
Chengdu 610065, China. Email: \texttt{jfyscu@foxmail.com}.}}
\date{}

\begin{document}
\maketitle
\begin{abstract}
In this paper, we introduce the concept of GW-ideals for a connected closed symplectic manifold $(M,\omega)$ and use the minimal GW-ideal $I_M$ to characterize symplectic rational connectedness ($\SRC$) of $M$, i.e., $\SRC(M)\Leftrightarrow I_M=H^*(M;\ration)$. We prove that $M$ is $\SRC$ if and only if a genus-zero primary tree invariant with two distinguished point insertions is nonzero. We then study the structures of GW-ideals of blowups and projective bundles respectively. Let $p\co Y\rto X$ be the blowup of a connected closed symplectic manifold along a connected symplectic submanifold $i\co S\rto X$ of complex codimension at least two, and $q\co E=\P_S(N)\rto S$ the exceptional divisor. We prove a correspondence between GW-ideals of $Y$ and compatible pairs of GW-ideals of $X$ and $\operatorname{GW}_{S|X}$-ideals of $S$.  We also prove a correspondence between GW-ideals of $E$ and that of $S$. Applying these structural results for GW-ideals to the minimal GW-ideal $I_Y$ of $Y$ and $I_E$ of $E$, we show
\begin{align*}
    \SRC(X)\Longrightarrow \SRC(Y),\qquad&\text{for an arbitrary  }S, \text{ and}\\
    \SRC(X)\Longleftrightarrow \SRC(Y),\qquad&\text{when } S \text{ is sphere-free or }i^*I_X=0, \text{ and}\\
    \SRC(E)\Longleftrightarrow \SRC(S),\qquad&\text{for an arbitrary }S \text{ of positive dimension}.
\end{align*}
\end{abstract}
\par\smallskip
\noindent{\footnotesize\textbf{2020 Mathematics Subject Classification.}
Primary 53D45; Secondary 14N35.\par
\par}
\medskip
\tableofcontents

\section{Introduction}
\label{sec:introduction}

Symplectic birational geometry has its origins in the birational geometry of algebraic varieties. Rational curves play a central role in Mori theory and in the study of the global structure of projective varieties. Uniruledness and rational connectedness describe two basic ways in which rational curves cover and connect a variety. For smooth complex projective varieties, both properties are birational invariant and form an essential part of their birational geometry. These ideas naturally raise the question of how much of this structure can be understood and developed in the symplectic category.

Several developments provided concrete evidence for such an extension. McDuff's work on rational and ruled symplectic four-manifolds showed how pseudoholomorphic spheres determine global geometric structure and interact with symplectic blowdown \cite{McDuff1991RationalRuled}. Koll\'ar and Ruan showed that uniruledness of a smooth projective variety can be detected by a nonzero genus-zero Gromov--Witten (GW) invariant with a point insertion \cite{Kollar98,Ruan1999b}. This characterization connects a basic property of algebraic birational geometry with a symplectic invariant, and provides a formulation of uniruledness for general closed symplectic manifolds.

Motivated by the connections between rational curves, GW-theory, and birational geometry, Ruan proposed a symplectic counterpart of the birational program in algebraic geometry. The program of symplectic birational geometry was subsequently developed by Hu, Li, Ruan, and others \cite{Hu-Li-Ruan2008,Lit-Ruan2009}. Its aim is to study the structure and classification of symplectic manifolds through rational curves and symplectic birational operations. Although its origins lie in algebraic geometry, its scope includes general symplectic manifolds without an assumed projective structure.

A basic problem in this program is to establish symplectic formulations of uniruledness and rational connectedness and understand their behavior under birational transformations. A symplectic birational cobordism factors into blowups, blowdowns, and $\mathbb Z$-linear deformations of the symplectic form \cite{Guillemin-Sternberg1989,Hu-Li-Ruan2008}. Hu, Li, and Ruan proved that symplectic uniruledness, defined by the existence of a nonzero genus-zero GW-invariant in a nonzero effective class with a point insertion, is preserved under symplectic blowup and blowdown \cite[Theorem~6.1]{Hu-Li-Ruan2008}. The corresponding problem for rational connectedness, formulated using a nonzero connected genus-zero GW-invariant with two point insertions, is more delicate \cite[\S3.4]{Lit-Ruan2009}. A difficulty is already visible in the degeneration formula. The two point constraints can land on different components, leaving one point insertion on each of two relative factors. Recovering a nonzero connected absolute invariant carrying both point insertions requires additional control over these factors and their gluing.

In this paper we introduce a new type of Gromov--Witten invariant. For a connected closed symplectic manifold $M$, write $H(M)=H^*(M;\Q)$. For each stable genus-zero datum consisting of an effective class $A$ and primary auxiliary insertions $\underline\alpha$, the Poincar\'e pairing determines an operator $C^M_{A;\underline\alpha}\co H(M)\rto H(M)$ by
\[
  \int_M C^M_{A;\underline\alpha}(u)\smile v
       =\langle u,\underline\alpha,v\rangle^M_{0,A}.
\]
A graded cup-ideal of $H(M)$ preserved by all these operators is called a \textbf{GW-stable ideal}, or simply \textbf{GW-ideal}. We write $I_M$ for the smallest nonzero GW-ideal of $H(M)$ and call it the \textbf{minimal GW-ideal} of $M$. We use $I_M=H(M)$ as our criterion for symplectic rational connectedness. Section~\ref{sec:minimal-ideal-rational-connectedness} explains how $I_M$ records GW-invariants with point insertions and proves that $I_M=H(M)$ precisely when a genus-zero tree invariant with two distinguished point insertions is nonzero. In this formulation, symplectic rational connectedness is preserved by blowup along every smooth connected symplectic center of real codimension at least four. The minimal GW-ideal also gives a blowdown theorem for sphere-free centers and for centers on which $I_M$ restricts trivially. For a projective bundle over a positive-dimensional base, the total space satisfies the two-point condition exactly when the base does.

\paragraph{The blowup correspondence for GW-ideals.}

Let $i\co S\rto X$ be a closed connected symplectic submanifold of a closed connected symplectic manifold, with complex normal bundle $N=N_{S/X}$ of rank $r\ge2$. Write
\[
  p\co Y=\Bl_S X\rto X,\qquad
  j\co E=\P_S(N)\rto Y,\qquad q\co E\rto S .
\]
Set $h=c_1(\cO_E(1))$ and $e_a(\theta)=j_*(h^{a-1}q^*\theta)$ for $\theta\in H(S)$ and $1\le a\le r-1$.

The GW-stability condition on the center depends on the embedding $i\co S\rto X$. To each effective class $B$ on $S$ we associate the {\bf $S|X$-label} $\lambda(B)=(i_*B,\langle c_1(N),B\rangle)$. We call a graded cup-ideal $K\subseteq H(S)$ a $\operatorname{\bf GW}_{S|X}${\bf-stable ideal}, or simply $\operatorname{\bf GW}_{S|X}${\bf-ideal}, if it is preserved by every operator
\[
  C^{S|X}_{(A,c);\underline\alpha}
       =\sum_{\lambda(B)=(A,c)} C^S_{B;\underline\alpha}.
\]
The auxiliary insertions are fixed throughout the sum. Only finitely many effective classes occur in each sum (Section~\ref{sec:5.2}). If $H_2(S;\Z)$ is torsion-free, or more generally if $i_*$ is injective on the torsion subgroup of $H_2(S;\Z)$, then the $\operatorname{GW}_{S|X}$-stability of $K$ is equivalent to its ordinary GW-stability (see Remark~\ref{rem:center}).

Let $J\subseteq H(X)$ be a GW-ideal and $K\subseteq H(S)$ a $\operatorname{GW}_{S|X}$-ideal. Call the pair $(J,K)$ \textbf{compatible} if
\[
                   i^*J\subseteq K,\qquad i_*K\subseteq J .
\]
Inclusion defines a partial order over GW-ideals (and also $\operatorname{GW}_{S|X}$-ideal), hence an inclusion partial order over compatible pairs of GW-ideals on $X$ and $\operatorname{GW}_{S|X}$-ideals on $S$ via
\[
(J,K)\subseteq (J',K')\quad\Longleftrightarrow\quad J\subseteq J',\qquad K\subseteq K'.
\]

\begin{theorem}[Blowup correspondence]\label{thm:intro-blowup-correspondence}
The assignment
\[
  (J,K)\mapsto p^*J\oplus\bigoplus_{a=1}^{r-1} e_a(K)
\]
is a bijection from the set of compatible pairs of GW-ideals of $H(X)$ and $\operatorname{GW}_{S|X}$-ideals of $H(S)$ to the set of GW-ideals of $H(Y)$, that preserves the inclusion partial order. For a GW-ideal $I\subseteq H(Y)$, the inverse is given by
\[
    J=p_*I,\qquad K=\{\theta\in H(S)\mid e_1(\theta)\in I\}.
\]
\end{theorem}

In particular, a single ideal $K$ determines all $r-1$ exceptional summands. The proof of Theorem \ref{thm:intro-blowup-correspondence} occupies Section~\ref{sec:blowup-ideals}. We first use GW-operators in the exceptional fiber class to recover the common ideal in Theorem \ref{thm:blowup-ideal-decomposition}, then we use virtual localization on a modification of the master space of Chen and Du \cite{Chen-Du2023-Compositio} to prove $\operatorname{GW}_{S|X}$-stability of $K$ and GW-stability of $J$ in Theorem~\ref{thm:K-stable} and Theorem~\ref{thm:J-stable} respectively. Finally, we reconstructs a GW-ideal of $H(Y)$ from each compatible pair in Theorem~\ref{thm:converse-main}.

\paragraph{The projective bundle correspondence for GW-ideals.}

Now let $N\rto S$ be any complex vector bundle of rank $r\ge2$ over a connected closed symplectic manifold $(S,\omega_S)$, and let $q\co E=\P_S(N)\rto S$ be its bundle of complex lines. Equip $E$ with a projective bundle symplectic form in the class $\epsilon h+\kappa q^*[\omega_S]$, where $h=c_1(\cO_E(1))$, $\epsilon>0$, and $\kappa$ is sufficiently large.

\begin{theorem}[projective bundle correspondence]\label{thm:intro-projective-correspondence}
The assignment
\[
   K\mapsto H(E)\smile q^*K
        =\bigoplus_{a=0}^{r-1}h^a q^*K
\]
is a bijection from the set of GW-ideals of $H(S)$ to the set of GW-ideals of $H(E)$, that preserves the partial order defined by inclusion. Its inverse is integration along the fiber, $I\mapsto q_*I$.
\end{theorem}

The proof of Theorem \ref{thm:intro-projective-correspondence} occupies Section~\ref{sec:projective-bundles}. We use GW-operators in the fiber class to recover the common ideal in Lemma \ref{lem:projective-fiber-extraction}, then we use virtual localization on a projective bundle $\P_S(N\oplus L)$ for appropriate chosen line bundle $L\rto S$ to prove GW-stability of ideal on $S$ and $E$ in Proposition \ref{prop:projective-stability-on-base} and Proposition \ref{prop:projective-stability-on-total-space} respectively.

These correspondences in Theorem \ref{thm:intro-blowup-correspondence} and Theorem \ref{thm:intro-projective-correspondence} concern ideals in ordinary cohomology preserved by every primary GW-operator. Related results in the projective setting include Fan's reconstruction of the GW-theory of a projective bundle from the GW-theory of the base and the Chern classes of the bundle \cite{Fan2021-AJM}, and Iritani's decomposition of the quantum cohomology $D$-module of a blowup \cite{Iritani2023-arXiv}. Cai extended Iritani's decomposition to symplectic blowups, working with even cohomology and suitable coefficient extensions and changes of variables \cite[Theorems~3.5 and~4.20]{Cai2026-quartic}, and applied it to prove the symplectic irrationality of smooth quartic threefolds. Further related work includes the birational invariants of Katzarkov, Kontsevich, Pantev, and Yu obtained from quantum multiplication and Hodge structures \cite{KKPY2026-Hodge-atoms}.

\paragraph{Applications to symplectic birational geometry.}

Suppose $\dim_{\R} M>0$. Then the condition $I_M\supsetneq\Q[\pt_M]$ recovers symplectic uniruledness of $M$, denoted by $\SUR(M)$. We use $\SRC(M)$ for symplectic rational connectedness in the sense of Definition~\ref{def:sur-src}, so that $\SRC(M)$ means $I_M=H(M)$. Section~\ref{sec:src-comparisons} compares this condition with the formulations using a single connected two-point invariant in \cite{Lit-Ruan2009,Hu-Ruan2013,Tian2012,Hu-Li-Ruan-Zhang2024SSM}.

For symplectic uniruledness, the blowup correspondence gives
\[
\SUR(X)\quad \Longleftrightarrow\quad \SUR(Y)
\]
for every such blowup. Together with the factorization of symplectic birational cobordisms (cf. \cite{Guillemin-Sternberg1989,Hu-Li-Ruan2008}), this recovers Hu--Li--Ruan's theorem (cf. \cite[Theorem 6.1]{Hu-Li-Ruan2008}) that symplectic uniruledness is invariant under symplectic birational cobordism (Theorem~\ref{thm:sur-birational}). On smooth projective varieties equipped with a K\"ahler form, this condition agrees with algebraic uniruledness (cf. \cite{Kollar98,Ruan1999b}).

\begin{theorem}
\label{thm:intro-src-blowup}
For the symplectic blowup $p\co Y\rto X$ of Theorem~\ref{thm:intro-blowup-correspondence}, one has $p^*I_X\subseteq I_Y$. In particular,
\[
                   \SRC(X)\quad\Longrightarrow\quad\SRC(Y).
\]
If $i^*I_X=0$ or the center $S$ is sphere-free, then
\[
                   \SRC(X)\quad\Longleftrightarrow\quad\SRC(Y).
\]
\end{theorem}

The unconditional blowup implication is proved in Theorem \ref{thm:up-intro}, and the conditional bidirectional implication is proved in Theorem \ref{thm:blowdown-implication}. We also give a more intrinsic sufficient condition for bidirectional implication in Proposition \ref{prop:src-no-ambient-enlargement}.

Here we call $S$ \textbf{sphere-free} if it admits a compatible almost complex structure for which every pseudoholomorphic sphere in $S$ is constant. The forward implication here requires no positivity assumption on the center or its normal bundle. Earlier results for connected two-point invariants treat point blowups and certain centers with convex normal bundle \cite{Hu2000,Hu2001,Gathmann2001-JAG,Lai2009}, and weighted blowups along points  \cite{He-Hu2015} and positive centers \cite{Chen-Du2023-Compositio}. See \cite{Hu-Li-Ruan-Zhang2024SSM} for a survey of these results.

\paragraph{Organization of the paper}
We develop the theory of GW-ideals, relates the minimal GW-ideal to symplectic rational connectedness, and proves the vanishing results for descendant and twisted invariants in Section~\ref{sec:gw-ideals-and-src}, and then prove the blowup and projective bundle correspondences, i.e., Theorem \ref{thm:intro-blowup-correspondence} and Theorem \ref{thm:intro-projective-correspondence} in Section~\ref{sec:blowup-ideals} and Section~\ref{sec:projective-bundles} respectively. Finally, we apply these results to symplectic uniruledness and rational connectedness under blowup and blowdown in Section~\ref{sec:app-toSUR-SRC} and prove Theorem \ref{thm:intro-src-blowup}.

\section{GW-ideals and symplectic rational connectedness}
\label{sec:gw-ideals-and-src}

Throughout this section, let $(M,\omega)$ be a connected closed symplectic manifold of real dimension $2n>0$. Put
\[
  V=H(M)=H^*(M;\ration),
  \qquad
  \eta(a,b)=\eta_M(a,b)=\int_M a\smile b.
\]
$V$ is finite-dimensional, and its cup product is graded commutative. For a homogeneous class $a$, write $|a|$ for its cohomological degree. The Poincar\'e pairing is nondegenerate and satisfies
\[
  \eta(a,b)=(-1)^{|a||b|}\eta(b,a).
\]

Let $[\pt_M]\in V^{2n}$ be the point class, normalized by $\int_M[\pt_M]=1$, and let $1_M\in V^0$ be the cohomological unit. These classes are dual under the Poincar\'e pairing:
\[
 \eta(1_M,[\pt_M])=1.
\]

Let $\Delta_M\in H^{2n}(M\times M;\ration)$ be the Poincar\'e dual of the diagonal embedding $M\rto M\times M$.

Our aim is to organize the genus-zero GW-operations on $V$ into a cohomological invariant adapted to symplectic rational connectedness. We first introduce ideals preserved by these operations and their minimal nonzero member. We then relate this ideal to point insertions in genus-zero tree invariants. The vanishing results proved later in this section show that the same ideal structure also controls descendants and multiplicative twists.

\subsection{GW-ideals}

The Poincar\'e pairing identifies linear operators on $V$ with bilinear functions on $V$:
\begin{equation}
  \operatorname{End}(V)\overset{\cong}{\rto}
  \operatorname{Bil}(V,\ration),
  \qquad C\mapsto F_C,
  \qquad F_C(x,y)=\eta(Cx,y).
  \label{eq:function-operator-correspondence}
\end{equation}
Conversely, each bilinear function $F$ determines a unique operator $C_F$ satisfying $F(x,y)=\eta(C_Fx,y)$.

For a homogeneous class $a$, the operator $\smile a\co x\mapsto x\smile a$ has degree $|a|$. Its corresponding bilinear function is
\begin{equation}
  F_a(x,y)=\eta(x\smile a,y)=\int_M x\smile a\smile y.
  \label{eq:cup-product-function}
\end{equation}
We call $F_a$ a cup-product function.

\subsubsection{Invariant ideals and basic properties}

Let $\mc F$ be a collection of bilinear functions and let $\mc C=\{C_F\mid F\in\mc F\}$ be the corresponding collection of operators. A subspace $U\subseteq V$ is {\bf $\mc F$-invariant} or {\bf $\mc C$-invariant} if $C(U)\subseteq U$ for every $C\in\mc C$. Starting with a graded ideal $I$ of the ordinary cup-product ring $V$, we call $I$ a {\bf $\mc C$-stable ideal}, or equivalently an {\bf $\mc F$-stable ideal}, if it is invariant in this sense.  When the operator family contains all cup multiplications, the ideal property can also be recovered from invariance alone.
\begin{lemma}
\label{lem:invariant-subspace-cup-ideal}
If $\mc F$ contains every cup-product function and $U$ is a graded $\mc F$-invariant subspace, then $U$ is a graded cup-ideal.
\end{lemma}

\begin{proof}
For homogeneous $x\in U^p$ and $a\in V^q$,
\[
  x\smile a=C_{F_a}(x)\in U\cap V^{p+q}=U^{p+q}.
\]
Hence $U$ is a graded cup-ideal.
\end{proof}
From now on, we assume that $\mc C$ consists of homogeneous operators and contains the cup multiplications $\smile a$ for all homogeneous $a\in V$. In this setting, graded $\mc C$-invariant subspaces and $\mc C$-stable ideals are the same objects. We record their basic properties.

\begin{prop}
\label{prop:gw-sums-intersections}
For any family $(I_\lambda)_{\lambda\in\Lambda}$ of graded $\mc C$-invariant subspaces, both
\[
  \sum_{\lambda\in\Lambda}I_\lambda
  \qquad\text{and}\qquad
  \bigcap_{\lambda\in\Lambda}I_\lambda
\]
are graded $\mc C$-invariant subspaces, and hence graded cup-ideals.
\end{prop}

\begin{proof}
Sums and intersections of graded subspaces are graded. For every $C\in\mc C$,
\[
  C\!\left(\sum_\lambda I_\lambda\right)
  \subseteq\sum_\lambda I_\lambda.
\]
If $a\in\bigcap_\lambda I_\lambda$, then $Ca\in I_\lambda$ for every $\lambda$, so $Ca\in\bigcap_\lambda I_\lambda$. The cup-ideal property follows from the presence of all cup-product operators in $\mc C$.
\end{proof}

For a graded subspace $U\subseteq V$, define its {\bf Poincar\'e orthogonal complement} and {\bf cup-product annihilator} by
\begin{align}
  U^\perp
  &=\{b\in V:\eta(b,u)=0\text{ for all }u\in U\},
  \label{eq:poincare-orthogonal}\\
  \operatorname{Ann}(U)
  &=\{b\in V:b\smile u=0\text{ for all }u\in U\}.
  \label{eq:cup-annihilator}
\end{align}
Since $\eta$ is nondegenerate and $V$ is finite-dimensional, $(U^\perp)^\perp=U$.

\begin{lemma}
\label{lem:ideal-annihilator}
For every graded subspace $I\subseteq V$,
\[
  \operatorname{Ann}(I)\subseteq I^\perp.
\]
If $I\subseteq V$ is a graded cup-ideal, then
\begin{equation}
  I^\perp=\operatorname{Ann}(I).
  \label{eq:ideal-orthogonal-annihilator}
\end{equation}
In particular, $I^\perp$ is a graded cup-ideal and $I\smile I^\perp=0$.
\end{lemma}

\begin{proof}
If $b\in\operatorname{Ann}(I)$, then $\eta(b,u)=\int_M b\smile u=0$ for every $u\in I$. This proves the first inclusion.

Now assume $I$ is an ideal. Let $b\in I^\perp$ and $a\in I$. For every $c\in V$, the ideal property gives $a\smile c\in I$, and hence
\[
  \eta(b\smile a,c)
  =\eta(b,a\smile c)=0.
\]
Nondegeneracy implies $b\smile a=0$. Thus $b\in\operatorname{Ann}(I)$, proving \eqref{eq:ideal-orthogonal-annihilator}.

The annihilator is graded. Write $b=\sum_d b_d\in\operatorname{Ann}(I)$, with each $b_d$ homogeneous. For every homogeneous $a\in I$,
\[
  0=b\smile a=\sum_d b_d\smile a.
\]
The summands have distinct degrees, so $b_d\smile a=0$ for each $d$. Since $I$ is graded, its homogeneous elements span $I$. Hence every $b_d$ belongs to $\operatorname{Ann}(I)$. If $b\in\operatorname{Ann}(I)$ and $h\in V$ are homogeneous, then for every homogeneous $a\in I$,
\[
  (b\smile h)\smile a
  =(-1)^{|h||a|}(b\smile a)\smile h=0.
\]
Thus $\operatorname{Ann}(I)$ is a cup-ideal. Its product with $I$ vanishes in either order by graded commutativity.
\end{proof}

\begin{prop}
\label{prop:gw-duality-vanishing}
For each $F\in\mc F$, let $\epsilon$ denote the parity of its corresponding operator and assume that $F$ satisfies the graded endpoint symmetry
\begin{equation}
  F(x,y)=(-1)^{|x||y|+\epsilon(|x|+|y|)}F(y,x)
  \qquad(x,y\in V\text{ homogeneous}).
  \label{eq:function-endpoint-exchange}
\end{equation}
For a graded subspace $I\subseteq V$, the following conditions are equivalent:
\begin{enumerate}
\renewcommand{\theenumi}{\roman{enumi}}
\item $I$ is $\mc F$-invariant.
\item $I^\perp$ is $\mc F$-invariant.
\item For every $F\in\mc F$,
\begin{equation}
  F(a,b)=0\qquad( a\in I,\ b\in I^\perp).
  \label{eq:function-mixed-vanishing}
\end{equation}
\end{enumerate}
When these conditions hold, $I$ and $I^\perp$ are graded cup-ideals.
\end{prop}

\begin{proof}
For $C=C_F$, graded symmetry of $\eta$ and $|Cy|\equiv|y|+\epsilon\pmod 2$ convert \eqref{eq:function-endpoint-exchange} into
\begin{equation}
  \eta(Cx,y)=(-1)^{\epsilon|y|}\eta(x,Cy).
  \label{eq:function-transpose}
\end{equation}
Since $\eta$ pairs only complementary degrees, $I^\perp$ is graded. Suppose $I$ is $\mc F$-invariant. For homogeneous $b\in I^\perp$, $a\in I$, and $C\in\mc C$ of parity $\epsilon$, \eqref{eq:function-transpose} gives
\[
  \eta(Cb,a)=(-1)^{\epsilon|a|}\eta(b,Ca)=0.
\]
Thus $Cb\in I^\perp$, proving \textup{(i)}$\Rightarrow$\textup{(ii)}. Applying this implication to $I^\perp$ and using $(I^\perp)^\perp=I$ proves the converse.

For every $F\in\mc F$ and $a\in I$, the identity $F(a,b)=\eta(C_Fa,b)$ shows that vanishing for all $b\in I^\perp$ is equivalent to $C_Fa\in I$. This proves \textup{(i)}$\Leftrightarrow$\textup{(iii)}. The presence of all cup multiplication operators in $\mc C$ gives the cup-ideal assertion.
\end{proof}

\begin{remark}
\label{rem:basis-dual-basis}
Let $U\subseteq V$ be a graded subspace, and extend a homogeneous basis of $U$ to a homogeneous basis of $V$. Write the basis of $V$ and its $\eta$-dual as
\[
 (u_1,\ldots,u_s,v_1,\ldots,v_t)
 \qquad\text{and}\qquad
 (\check u_1,\ldots,\check u_s,\check v_1,\ldots,\check v_t),
\]
respectively. Here $u_1,\ldots,u_s$ form the chosen basis of $U$, and $\check v_1,\ldots,\check v_t$ form a basis of $U^\perp$.
\end{remark}

A graded subspace $U\subseteq V$ is called {\bf isotropic} if $U\subseteq U^\perp$. For a graded cup-ideal $I$, write
\[
  I^2=\operatorname{span}_{\ration}   \{a\smile b\mid a,b\in I\}.
\]

\begin{coro}
\label{cor:ideal-isotropy-square-zero}
For a graded cup-ideal $I\subseteq V$,
\begin{equation}
  I\text{ is isotropic}
  \qq\Longleftrightarrow\qq
  I\subseteq I^\perp
  \qq\Longleftrightarrow\qq
  I^2=0.
  \label{eq:ideal-isotropy-square-zero}
\end{equation}
\end{coro}

\begin{proof}
The first equivalence is the definition of isotropy. By Lemma~\ref{lem:ideal-annihilator}, the middle condition is $I\subseteq\operatorname{Ann}(I)$, which means that every product of two elements of $I$ is zero.
\end{proof}

\subsubsection{Genus-zero GW-invariants and GW-operators}
\label{sec:gw-operators}

We recall the genus-zero Gromov--Witten invariants. Fix an $\omega$-compatible almost complex structure $J$ on $M$. Let
$\Eff_J(M)\subseteq H_2(M;\mathbb Z)$ be the additive monoid generated by classes of $J$-holomorphic spheres:
\[
\Eff_J(M)
=
\left\{
\sum_{i=1}^{r}m_iA_i
\;\middle|\;
\begin{array}{l}
 r\ge0,\quad m_i\in\mathbb Z_{\ge0},\\
 A_i\text{ is represented by a }J\text{-holomorphic sphere}
\end{array}
\right\}.
\]
All sums are finite, and the empty sum is $0$. We write $\Eff(M)$ when $J$ is fixed. A nonzero class in $\Eff(M)$ has positive symplectic area, since every nonconstant $J$-holomorphic sphere has positive area.

Given $k\ge 0$ and $A\in \Eff(M)$, we call $(0,k,A)$ a {\bf stable datum} of $M$ if $k\ge 3$ when $A=0$. Given a stable datum $(0,k,A)$, let $\M_{0,k}(M,A)$ denote the moduli space of connected genus-zero stable maps in class $A$ with $k$ ordered marked points. Evaluation at the $i$-th marking, for $1\le i\le k$, gives a map
\[
  \ev_i\co   \M_{0,k}(M,A)\rto M.
\]
The moduli space $\M_{0,k}(M,A)$ has a virtual fundamental class (cf. \cite{Ruan-Tian1995,Behrend-Fantechi1997,Li-Tian1997,Li-Tian1998-SymGW,Ruan1999b,Hirschi-Swaminathan2024-Selecta}) of complex dimension
\begin{equation}  \label{eq:gw-virtual-dimension}
\vdimc \M_{0,k}(M,A)=\langle c_1(TM),A\rangle+n-3+k.
\end{equation}

\paragraph{Primary Gromov--Witten invariants.}
For cohomology insertions $\gamma_1,\ldots,\gamma_k\in V$, a genus-zero primary GW-invariant is
\begin{equation}
\left\langle\gamma_1,\ldots,\gamma_k\right\rangle^M_{0,A}
=
  \int_{[\M_{0,k}(M,A)]^{\vir}}
  \ev_1^*\gamma_1\smile\cdots\smile
  \ev_k^*\gamma_k.
  \label{eq:primary-gw-invariant}
\end{equation}
Although $\Eff_J(M)$ may depend on $J$, the resulting GW-invariants are independent of the auxiliary compatible almost complex structure; see, for example, \cite{Ruan-Tian1995,Li-Tian1998-SymGW,Ruan1999b}.

\paragraph{Descendant Gromov--Witten invariants.}
Let $\psi_i$ be the first Chern class of the cotangent line at the $i$-th marking. We write $\tau_d(\gamma)$ for $\psi_i^d\ev_i^*\gamma$, with $\tau_0(\gamma)=\gamma$ and terms involving $\tau_{-1}$ interpreted as zero. A genus-zero descendant GW-invariant is
\begin{equation}\label{eq:gw-descendant-invariant}
 \left\langle\tau_{d_1}(\gamma_1),\ldots,\tau_{d_k}(\gamma_k)\right\rangle^M_{0,A}
 =\int_{[\M_{0,k}(M,A)]^{\vir}}
       \prod_{i=1}^k\psi_i^{d_i}\ev_i^*\gamma_i.
\end{equation}

\paragraph{Twisted Gromov--Witten invariants.}
Let $E\rto M$ be a complex vector bundle. 
Write
\[
 \pi\co\mathscr C\rto\M_{0,k}(M,A),\qquad
 u\co\mathscr C\rto M
\]
for the universal curve and universal map. We denote by $\mathscr E_{A,k}$ the virtual index bundle of the family of Cauchy--Riemann operators on $u^*E$, with the matching conditions at the nodes. This is the family index used in the symplectic construction of twisted GW-theory. Its pullback and gluing properties, as well as the Grothendieck--Riemann--Roch formula, are described in \cite[Appendix~B]{Coates2003-thesis}. For a detailed genus-zero implementation of Coates's argument using global Kuranishi charts, including the construction of twisted invariants and the symplectic quantum Riemann--Roch theorem, see Cai \cite[Appendix~A, especially Section~A.2]{Cai2026-quartic}. Cai also recalls Hirschi's symplectic virtual localization formula in \cite[Section~3.3, Theorem~3.8]{Cai2026-quartic}. When $M$ is a complex projective manifold and $E$ is holomorphic, the index class $\mathscr E_{A,k}$ agrees with the familiar class
\[
 \mathscr E_{A,k}=R^\bullet\pi_*u^*E
 =R^0\pi_*u^*E-R^1\pi_*u^*E.
\]
Its virtual rank is the genus-zero index
\begin{equation}
 \chi_A(E)=\operatorname{rank}_{\mathbb C}E+\langle c_1(E),A\rangle.
 \label{eq:twisting-index-rank}
\end{equation}

Given the invertible multiplicative characteristic class
\[
 \mathbf c_{\mathbf s}(F)
 =\exp\!\left(\sum_{\ell\ge0}s_\ell\operatorname{ch}_\ell(F)\right),
\]
a genus-zero twisted GW-invariant is
\begin{equation}\label{eq:twisted-local-invariant}
 \left\langle\tau_{d_1}(\gamma_1),\ldots,\tau_{d_k}(\gamma_k)\right\rangle^{M,E}_{0,A}
 :=\int_{[\M_{0,k}(M,A)]^{\vir}}
       \mathbf c_{\mathbf s}(\mathscr E_{A,k})
       \prod_{i=1}^k\psi_i^{d_i}\ev_i^*\gamma_i.
\end{equation}
The characteristic class is evaluated on virtual bundles by multiplicativity, so subtraction in $K$-theory corresponds to inversion of the characteristic class. Formal parameters are interpreted coefficientwise. The auxiliary bundle is denoted by $E$ throughout, whereas $V$ continues to denote the cohomology space $H^*(M;\ration)$.

The three kinds of invariants in \eqref{eq:primary-gw-invariant}, \eqref{eq:gw-descendant-invariant} and \eqref{eq:twisted-local-invariant} are all defined to be zero when the degree of the integrand does not match the real virtual dimension of $\M_{0,k}(M,A)$.

\begin{defn}[Primary GW-functions and operators]
\label{def:primary-gw-operator}
Let $m\ge0$ and let $\ual=(\al_1,\ldots,\al_m)$ be an ordered list of classes in $V$. For every stable datum $(0,m+2,A)$ of $M$, define a {\bf (primary) GW-function}
\begin{equation}
  F^M_{A;\ual}(x,y)
  =\left\langle x,\al_1,\ldots,\al_m,y
   \right\rangle^M_{0,A}.
  \label{eq:gw-coefficient-function}
\end{equation}
Its corresponding {\bf (primary) GW-operator}
\[
  C^M_{A;\ual}\co V\rto V
\]
is the unique linear map satisfying
\begin{equation}
  \eta\!\left(C^M_{A;\ual}(a),b\right)
  =\left\langle a,\al_1,\ldots,\al_m,b
   \right\rangle^M_{0,A}
  \qquad(a,b\in V).
  \label{eq:gw-coefficient-operator}
\end{equation}
The first marking is the input marking, the last marking tests the output, and the other markings are auxiliary. For $m=0$, the list is empty and we write $C^M_{A;\varnothing}$; stability then requires $A\ne0$.
\end{defn}

The following lemma is well known.

\begin{lemma}
\label{lem:gw-degree-zero}
The degree-zero, three-point GW-functions are precisely the cup-product functions of \eqref{eq:cup-product-function}. More explicitly, $F^M_{0;\al}=F_\al$. Consequently, for $a,\al\in V$,
\begin{equation}
  C^M_{0;\al}(a)=a\smile\al,
  \qquad C^M_{0;1_M}=\operatorname{id}_{V}.
  \label{eq:gw-cup-operation}
\end{equation}
For $m\ge2$, the GW-operator $C^M_{0;\al_1,\ldots,\al_m}$ is zero.
\end{lemma}

Suppose the auxiliary insertions are homogeneous. Set
\begin{equation}
  s=
  \sum_{j=1}^m|\al_j|
  -2\langle c_1(TM),A\rangle-2m+2.
  \label{eq:gw-operator-degree}
\end{equation}
Then by dimension constraint we have
\[
  C^M_{A;\ual}
  \bigl(V^d\bigr)
  \subseteq V^{d+s}.
\]
In particular, the parity of the operator is $\epsilon=\sum_{j=1}^m|\al_j|\pmod2$.

\begin{remark}[Input--output symmetry]
\label{lem:gw-input-output-symmetry}
Suppose the auxiliary insertions are homogeneous. Put $C=C^M_{A;\ual}$ and let $\epsilon=\sum_j|\al_j|\pmod2$. For homogeneous $a,b\in V$,
\begin{equation}
  \eta(Ca,b)
  =(-1)^{|a||b|+\epsilon(|a|+|b|)}
   \eta(Cb,a).
  \label{eq:gw-endpoint-exchange}
\end{equation}
Equivalently,
\begin{equation}
  \eta(Ca,b)
  =(-1)^{\epsilon|b|}\eta(a,Cb).
  \label{eq:gw-transpose}
\end{equation}
\end{remark}

\subsubsection{GW-ideals and the minimal GW-ideal}
Let $\mc F_M$ be the collection of all primary GW-functions $F^M_{A;\ual}$ for stable data with homogeneous auxiliary insertions, including the empty list when $A\ne0$, and let $\mc C_M$ be the corresponding collection of GW-operators. By the degree formula \eqref{eq:gw-operator-degree}, each operator in $\mc C_M$ is homogeneous. Multilinearity shows that invariance under $\mc C_M$ is equivalent to invariance under all primary GW-operators. By Lemma~\ref{lem:gw-degree-zero}, $\mc F_M$ contains the cup-product function associated to each homogeneous class. This leads to the following definition.

\begin{defn}[GW-ideals]
\label{def:gw-stable-ideal}
A graded cup-ideal $I\subseteq V$ is called a {\bf GW-stable ideal} or simply a {\bf GW-ideal} if it is $\mc C_M$-stable, that is,
\begin{equation}
  C^M_{A;\ual}(I)\subseteq I
  \label{eq:gw-ideal-stability}
\end{equation}
for every primary GW-operator of Definition~\ref{def:primary-gw-operator}.
\end{defn}

Since $\mc C_M$ contains all cup multiplications, Lemma~\ref{lem:invariant-subspace-cup-ideal} shows that a graded subspace is a GW-ideal if and only if it is $\mc F_M$-invariant. Thus the terminology agrees with the general notion of a $\mc C$-stable ideal introduced above.

The input--output symmetry \eqref{eq:gw-endpoint-exchange} verifies \eqref{eq:function-endpoint-exchange} for $\mc F_M$. Proposition~\ref{prop:gw-duality-vanishing} now gives the following criterion.

\begin{coro}[Mixed vanishing of primary invariants]\label{cor:stable=vanishing}
A graded subspace $I\subseteq V$ is a GW-ideal if and only if $I^\perp$ is a GW-ideal, or equivalently, if and only if
\begin{equation}
  \left\langle a,\al_1,\ldots,\al_m,b
  \right\rangle^M_{0,A}=0
  \qquad(a\in I,\ b\in I^\perp)
  \label{eq:gw-mixed-vanishing}
\end{equation}
for every stable datum and every choice of auxiliary insertions.
\end{coro}
We call \eqref{eq:gw-mixed-vanishing} the {\bf mixed vanishing property} for primary invariants. The term \textbf{mixed} refers to the two distinguished insertions, one from $I$ and the other from $I^\perp$.

\begin{remark}
\label{rem:gw-two-point-operations}
When $A$ has positive symplectic area, the operator $C^M_{A;\varnothing}$ is defined by the stable two-point invariant. Choose $D\in H^2(M;\ration)$ with $\langle D,A\rangle\neq0$. Such a class exists because $\omega(A)>0$ implies that $A$ is nonzero in $H_2(M;\mathbb Q)$, and the rational cohomology--homology pairing is nondegenerate. The divisor equation for primary GW-invariants gives
\[
  \left\langle a,D,b\right\rangle^M_{0,A}
  =\langle D,A\rangle
   \left\langle a,b\right\rangle^M_{0,A},
\]
and hence
\begin{equation}
  C^M_{A;\varnothing}
  =\frac{1}{\langle D,A\rangle}C^M_{A;D}.
  \label{eq:gw-two-point-divisor}
\end{equation}
Thus two-point operations are scalar multiples of operations with one auxiliary insertion.
\end{remark}

Both $0$ and $V$ are GW-ideals. The sums and intersections of GW-ideals are again GW-ideals by Proposition~\ref{prop:gw-sums-intersections}.  We may define their minimal nonzero member as follows.

\begin{defn}[Minimal GW-ideal]
\label{def:point-ideal}
The {\bf minimal GW-ideal} of $M$ is
\begin{equation}
  I_M:=\bigcap_{\substack{0\ne J\subseteq V\\
                         J\ \mathrm{GW\text{-}ideal}}}J.
  \label{eq:point-ideal}
\end{equation}
\end{defn}

\begin{prop}
\label{prop:minimal-point-ideal}
The GW-ideal $I_M$ is nonzero and is contained in every nonzero GW-ideal of $V$. Hence it is the unique minimal nonzero GW-ideal, and it is also the smallest GW-ideal containing $[\pt_M]$. Moreover,
\begin{equation}
  I_M=V\qquad\text{or}\qquad I_M^2=0.
  \label{eq:point-ideal-dichotomy}
\end{equation}
\end{prop}

\begin{proof}
Every nonzero graded cup-ideal $J\subseteq V$ contains $\ration[\pt_M]$. Indeed, choose a nonzero homogeneous class $a\in J$ and, by Poincar\'e duality, a homogeneous class $b$ of complementary degree with $\eta(a,b)\ne0$. Rescaling $b$, we may arrange $\eta(a,b)=1$. The cup-ideal property then gives
\[
  a\smile b=[\pt_M]\in J.
\]
Thus $[\pt_M]$ lies in every ideal in \eqref{eq:point-ideal}, so $I_M\ne0$. Its defining intersection gives the minimality assertion.

If $I_M\ne V$, then $I_M^\perp\ne0$. The orthogonal $I_M^\perp$ is a GW-ideal by Corollary~\ref{cor:stable=vanishing}, so minimality gives $I_M\subseteq I_M^\perp$. By Corollary~\ref{cor:ideal-isotropy-square-zero}, this is equivalent to $I_M^2=0$.
\end{proof}

The minimal GW-ideal also has a direct description in terms of successive GW-operations applied to the point class.

\begin{prop}
\label{prop:point-ideal-word-span}
The minimal GW-ideal is
\begin{equation}
  I_M=\operatorname{span}_{\ration}
  \{C_r\cdots C_1([\pt_M])\mid r\ge0,\ C_j\in\mc C_M\}.
  \label{eq:point-ideal-word-span}
\end{equation}
Here $r=0$ denotes the empty composition, whose value is $[\pt_M]$.
\end{prop}

\begin{proof}
Let $W$ denote the subspace on the right-hand side of \eqref{eq:point-ideal-word-span}. Each $C_j$ is homogeneous, so every nonzero generator of $W$ is homogeneous. Thus $W$ is graded. The empty composition shows that $[\pt_M]\in W$, hence $W\ne0$. For every $C\in\mc C_M$ and every generating word,
\[
 C\bigl(C_r\cdots C_1([\pt_M])\bigr)
 =(CC_r\cdots C_1)([\pt_M])\in W.
\]
By linearity, $C(W)\subseteq W$. Therefore $W$ is a nonzero GW-ideal, and the minimality of $I_M$ gives $I_M\subseteq W$.

Conversely, $[\pt_M]\in I_M$ by Proposition~\ref{prop:minimal-point-ideal}. Since $I_M$ is preserved by every $C\in\mc C_M$, induction on the length of a word gives
\[
 C_r\cdots C_1([\pt_M])\in I_M
 \qquad\text{for every }r\ge0.
\]
Taking their linear span yields $W\subseteq I_M$, which proves the equality.
\end{proof}

\subsection{Symplectic rational connectedness via the minimal GW-ideal}
\label{sec:minimal-ideal-rational-connectedness}

In this subsection, we propose a formulation of symplectic rational connectedness in terms of the minimal GW-ideal. The point-generated description in \eqref{eq:point-ideal-word-span} records the cohomology classes obtained by applying finite sequences of primary GW-operators to the point class. The size of $I_M$ therefore measures how this family of genus-zero operations propagates a point insertion through cohomology.

\begin{defn}[$\SUR$ and $\SRC$]
\label{def:sur-src}
We say
\begin{enumerate}
\item $M$ is
{\bf symplectically uniruled} ($\SUR$) if $I_M\ne \ration[\pt_M]$.
\item $M$ is
 {\bf symplectically rationally connected} ($\SRC$) if $I_M=V$.
 \end{enumerate}
\end{defn}
Since $\dim_\rone M=2n>0$, the point line $\ration[\pt_M]$ is a proper subspace of $V=H^*(M;\ration)$, so $\SRC$ implies $\SUR$. The minimality and dichotomy of $I_M$ also give the following useful characterization of the failure of $\SRC$.

\begin{coro}\label{cor:point-ideal-not-src}
The following conditions are equivalent:
\begin{enumerate}
\item $M$ is not $\SRC$;
\item $I_M^2=0$;
\item $I_M\subseteq I_M^\perp$.
\end{enumerate}
\end{coro}

\begin{proof}
If $M$ is not $\SRC$, then $I_M\ne V$, and Proposition~\ref{prop:minimal-point-ideal} gives $I_M^2=0$. Conversely, if $I_M^2=0$, then $I_M$ cannot equal $V$, since $1_M\smile1_M=1_M\ne0$. The equivalence of the last two conditions follows from the identity $I_M^\perp=\Ann(I_M)$ for the cup-ideal $I_M$, proved in Lemma~\ref{lem:ideal-annihilator}.
\end{proof}

\subsubsection{The GW-invariant criterion for SUR}
\label{sec:sur-criterion}

The minimality of $I_M$ gives a criterion for $\SUR$ in terms of Gromov--Witten invariants with a point insertion.

\begin{prop}
\label{prop:sur-point-insertion}
A connected closed symplectic manifold $M$ is $\SUR$ if and only if there exist a nonzero effective class $A$, an integer $k\ge1$, and classes $\gamma_2,\ldots,\gamma_k\in V$ for which the primary GW-invariant satisfies
\begin{equation}
  \left\langle[\pt_M],\gamma_2,\ldots,\gamma_k \right\rangle^M_{0,A}\ne0.
  \label{eq:sur-point-invariant}
\end{equation}
\end{prop}

\begin{proof}
A nonzero one-marked invariant gives a nonzero two-marked invariant by inserting a divisor $D\in H^2(M;\ration)$ with $\langle D,A\rangle\ne0$ and applying the divisor axiom for primary GW-invariants.  It therefore suffices to consider $k\ge2$ in \eqref{eq:sur-point-invariant}.

\textbf{Forward implication.} Suppose, to the contrary, that every primary GW-invariant in a nonzero effective class with a point insertion vanishes. By nondegeneracy of $\eta$ and \eqref{eq:gw-coefficient-operator},
\[
  C^M_{A;\ual}([\pt_M])=0
  \qquad\text{whenever } A\neq 0.
\]
The degree-zero operators preserve $\ration[\pt_M]$ by Lemma~\ref{lem:gw-degree-zero}. Thus $\ration[\pt_M]$ is a GW-ideal. Minimality gives $I_M=\ration[\pt_M]$, contradicting $\SUR$.

\textbf{Reverse implication.} As noted, we may take $k\ge2$ in \eqref{eq:sur-point-invariant}. This invariant determines a primary GW-operator $C^M_{A;\underline \alpha}$ with $C^M_{A;\underline \alpha}([\pt_M])\ne 0$. This class satisfies $\eta(C^M_{A;\underline \alpha}([\pt_M]),1_M)=0$ by the unit axiom for primary GW-invariants. So the nonzero class $C^M_{A;\underline \alpha}([\pt_M])$ does not belong to $\ration[\pt_M]$, and $I_M\ne \ration[\pt_M]$, proving $\SUR$.
\end{proof}

Proposition~\ref{prop:sur-point-insertion} shows that the definition of $\SUR$ agrees with the usual definition of symplectic uniruledness in \cite[Definition 4.4 and Definition 4.5]{Hu-Li-Ruan2008}. Thus {\em the smallest possible point-generated ideal, $\ration[\pt_M]$, corresponds precisely to the vanishing of all positive-degree primary genus-zero invariants with a point insertion.}

\subsubsection{The GW-invariant criterion for SRC}
\label{sec:src-criterion}

To give a geometric interpretation of $\SRC$, we contract primary genus-zero GW-invariants along the diagonal class $\Delta_M$.

\begin{defn}[Primary tree invariant]\label{def:primary-tree-invariant}
A decorated primary tree on $M$ consists of a finite nonempty connected tree $\T=(\V(\T),\E(\T))$, a fixed effective class $A_v\in H_2(M,\mathbb Z)$ at each vertex $v\in\V(\T)$, and a primary insertion $\gamma_i\in V$ at each external leg $i\in\{1,\ldots,k\}$. Every internal edge has two incident half-edges. If $k_v$ is the number of external legs and half-edges incident to $v$, the triple $(0,k_v,A_v)$ is required to be a stable datum for $M$. In particular, $k_v\ge3$ when $A_v=0$. The markings at a vertex are labeled by its incident flags.

For each vertex $v$, let $\mathcal M_v=\overline{\mathcal M}_{0,k_v}(M,A_v)$. The product $\mathcal P_\T=\prod_{v\in\V(\T)}\mathcal M_v$ carries the product virtual fundamental class $[\mathcal P_\T]^{\mathrm{vir}}$. Each internal edge $e$ gives an evaluation map $\operatorname{ev}_e\co\mathcal P_\T\rto M\times M$, hence a cohomology class $\operatorname{ev}_e^*\Delta_M$. Put
\[
A=(A_v)_{v\in \V(\T)},\qquad
\gamma=(\gamma_1,\ldots, \gamma_k).
\]
Define the associated {\bf primary tree invariant} by
\begin{equation}\label{eq:primary-tree-invariant}
\begin{aligned}
\langle\gamma\rangle^M_{\T,A}
=&  \int_{[\mc P_\T]^{\vir}}
    \left(\ev_1^*\gamma_1\smile\cdots\smile
          \ev_k^*\gamma_k\right)
    \smile\prod_{e\in \E(\T)}\ev_e^*\Delta_M.
\end{aligned}
\end{equation}
\end{defn}

\begin{remark}
\label{rem:matching-tuples}
In fact, we can glue tuples of vertex stable maps whose evaluations agree at every edge to get a $k$-marked stable map from a connected nodal genus-zero curve to $M$ of degree $A_{\mathrm{tot}}=\sum_vA_v$. Denote the diagonal by $D_M=\{(z,z)\mid z\in M\}\subseteq M\times M$. Then such tuples of vertex stable maps form the matching space
\[
  \mathcal Z_\T=\left(\prod_{e\in\E(\T)}\ev_e\right)^{-1}
          \!\left(D_M^{\E(\T)}\right)\subseteq\mathcal P_\T.
\]
It has a virtual fundamental class. The gluing of tuples of vertex stable maps gives a map
\[
\operatorname{gl}_\T\co \mathcal Z_\T\rto \M_{0,k}(M,A_{\mathrm{tot}})
\]
and
\[
\langle\gamma\rangle^M_{\T,A}=\int_{(\operatorname{gl}_\T)_*[\mathcal Z_\T]^{\mathrm{vir}}}\prod_{i=1}^k\operatorname{ev}_i^*\gamma_i.
\]

If the underlying marked tree $\T$ is stable, pulling back its boundary class under stabilization map to Deligne--Mumford space $\M_{0,k}$ sums the glued virtual classes over all assignments of vertex classes with total class $A_{\mathrm{tot}}$, whereas the tree invariant above fixes each $A_v$. So our tree invariant is different from primary GW-invariant with integrand containing pullbacks of classes in $H^*(\M_{0,k})$.
\end{remark}

Suppose $k\ge1$ and choose the last marking as an output leg. For $\gamma'=(\gamma_1,\ldots,\gamma_{k-1})$, the primary tree invariant defines a linear functional of the last insertion. Nondegeneracy of $\eta$ determines a unique class $O_{\T,A,\gamma'}\in V$ by
\begin{equation}
  \eta\bigl(O_{\T,A,\gamma'},x\bigr)
  =\left\langle\gamma',x\right\rangle^M_{\T,A}
  \qquad(x\in V).
  \label{eq:tree-output}
\end{equation}
For homogeneous insertions, this output is homogeneous.

We now describe how a tree invariant with two distinguished legs reduces to an invariant of a path-shaped tree. Let $\mc T=(\T,A,\gamma)$ have homogeneous external insertions, and distinguish two legs $\iota_1,\iota_k$ carrying insertions $a,b$. Orient the unique path $\sP$ in $\T$ from $\iota_1$ to $\iota_k$, and write $v_1,\ldots,v_r$ for its vertices in this order.

\begin{enumerate}
\item \textbf{The path-shaped tree.}
Let $\sP$ have vertices $v_1,\ldots,v_r$ and internal edges $v_jv_{j+1}$, $1\le j<r$. Every other flag of $\T$ incident to one of these vertices becomes an external leg of $\sP$. Denote its external legs by
\[
\F_\sP=\{\iota_1,\iota_k\}\cup \{\iota^\sP_1,\ldots, \iota^\sP_\ell\}.
\]
Retain the vertex classes $A_\sP=(A_v)_{v\in \V(\sP)}$. Each vertex retains its original stable-map datum.

\item \textbf{The induced insertions on external legs of $\sP$.}
\begin{itemize}
\item
An external leg in $\F_\sP$ inherited from an original external leg of $\T$ retains its insertion, denoted by $\beta_h$. In particular, $\beta_{\iota_1}=a$ and $\beta_{\iota_k}=b$.
\item For any other leg $h$ of $\sP$, cut the corresponding edge of $\T$. Its component away from the path is a tree, denoted by $\B_h$, with the opposite half-edge $\check h$ now regarded as the last marking of $\B_h$.
Let $A_{\B_h}$ be its vertex-class list and $\gamma_{\B_h}$ its original external insertions, in their inherited order. At the leg $h$ we use the output class $\beta_h=O_{\B_h,A_{\B_h},\gamma_{\B_h}}$ defined by \eqref{eq:tree-output}.
\end{itemize}

\item \textbf{The path invariant.} Set
\[
\beta=(\beta_h)_{h\in\F_\sP}.
\]
Contracting each branch first and then its attaching diagonal inserts its output at the corresponding leg of $\sP$. Hence
\begin{equation}
  \left\langle\gamma\right\rangle^M_{\T,A}
  =\pm\left\langle\beta\right\rangle^M_{\sP,A_\sP}.
  \label{eq:tree-path-reduction}
\end{equation}
\end{enumerate}

On $\sP$, take the incoming and outgoing path flags at $v_j$ as its two distinguished markings. At the endpoints, these include the original legs carrying $a,b$. The other flags, with the insertions just constructed, give an ordered list $\ual_j$. The vertex invariant therefore corresponds to a primary GW-operator $C_j=C^M_{A_{v_j};\ual_j}$. Contracting the remaining path edges composes these operators, so \eqref{eq:tree-path-reduction} becomes
\begin{equation}
  \left\langle\gamma\right\rangle^M_{\T,A}
  =\pm\left\langle\beta\right\rangle^M_{\sP,A_\sP}
  =\pm\eta\!\left(C_r\cdots C_1(a),b\right).
  \label{eq:tree-path-description}
\end{equation}
Here each sign is fixed by the chosen flag orderings. Conversely, given any finite list of primary GW-operators $C_1,\ldots,C_r$, $r\ge1$, place their defining vertex invariants along a path, join successive output and input flags, and insert $a,b$ at its endpoints. This gives a decorated primary tree whose invariant is the displayed pairing, with the sign determined by the same flag-ordering convention.

\begin{prop}[Tree criterion for $\SRC$]
\label{prop:src-tree-criterion}
The following conditions are equivalent:
\begin{enumerate}
\renewcommand{\theenumi}{\roman{enumi}}
\item $M$ is $\SRC$.
\item There is a decorated path-shaped tree $\mc T_2=(\T_2,A^{(2)},\gamma^{(2)})$ with two distinguished external legs carrying $[\pt_M]$ and $\langle\gamma^{(2)}\rangle^M_{\T_2,A^{(2)}}\ne0$.
\item For each $k\ge 2$, there is a decorated primary tree $\mc T_k=(\T^{(k)},A^{(k)},\gamma^{(k)})$ with $k$ distinguished external legs carrying $[\pt_M]$ and
\[
  \langle\gamma^{(k)}\rangle^M_{\T^{(k)},A^{(k)}}\ne0.
\]
\end{enumerate}
Every tree occurring in \textup{(ii)} or \textup{(iii)} necessarily has positive total symplectic area:
\begin{equation}
  \sum_{v\in \V(\T)}\omega(A_v)>0.
  \label{eq:src-tree-criterion}
\end{equation}
\end{prop}

\begin{proof}
We first prove the equivalence of \textup{(i)} and \textup{(ii)}. For \textup{(ii)}$\Longrightarrow$\textup{(i)}, suppose a tree as in \textup{(ii)} exists. By multilinearity we may take all its external insertions to be homogeneous. By \eqref{eq:tree-path-description}, the class
\[
  u=C_r\cdots C_1([\pt_M])\in I_M
\]
satisfies $\eta(u,[\pt_M])\ne0$. Since $I_M$ is graded, its degree-zero component $u_0=\eta(u,[\pt_M])\,1_M$ also belongs to $I_M$. Thus $1_M\in I_M$, and the cup-ideal property gives $I_M=V$.
Conversely, suppose $M$ is $\SRC$. Then $1_M\in I_M$. By \eqref{eq:point-ideal-word-span}, there are finitely many operator words and coefficients $c_1,\ldots,c_N\in\ration$ such that
\[
  1_M=\sum_{q=1}^{N}c_q\,
  C_{q,r_q}\cdots C_{q,1}([\pt_M]),
  \qquad C_{q,j}\in\mc C_M.
\]
Pairing with $[\pt_M]$ gives
\[
  1=\eta(1_M,[\pt_M])
   =\sum_{q=1}^{N}c_q\,
     \eta\!\left(C_{q,r_q}\cdots C_{q,1}([\pt_M]),[\pt_M]\right).
\]
Consequently, at least one word, which we denote by $C_r\cdots C_1$, satisfies
\[
  \eta\!\left(C_r\cdots C_1([\pt_M]),[\pt_M]\right)\ne0.
\]
This word has $r\ge1$, since the empty word gives $[\pt_M]$, whose pairing with itself is zero when $2n>0$. By the converse construction following \eqref{eq:tree-path-description}, the selected word gives a decorated path-shaped tree with two point insertions and nonzero invariant. Its scalar invariant agrees, up to the ordering sign, with the nonzero pairing obtained by successive diagonal contractions, so \textup{(ii)} follows.

For \textup{(iii)}$\Longrightarrow$\textup{(ii)}, take $k=2$ and apply \eqref{eq:tree-path-reduction} to its two point legs. The resulting path-shaped tree retains these insertions and has nonzero invariant, proving \textup{(ii)}.

It remains to prove \textup{(ii)}$\Longrightarrow$\textup{(iii)}. Choose a tree $\mc T_2$ as in \textup{(ii)}, with homogeneous external insertions, and put $\lambda=\langle\gamma^{(2)}\rangle^M_{\T_2,A^{(2)}}\ne0$. Replace the insertion at one distinguished point leg by a variable class $x$ and denote the resulting functional by $F_2(x)$. The degree constraint in \eqref{eq:primary-tree-invariant} implies that $F_2$ is supported on $H^{2n}(M;\ration)$, since $F_2([\pt_M])=\lambda\ne0$. Hence
\begin{equation}
  F_2(x)=\lambda\int_M x=\eta(\lambda\,1_M,x).
  \label{eq:point-rooted-tree-output}
\end{equation}
Thus the cohomology class represented by the tree at its open leg is $\lambda\,1_M$.

Inductively, suppose $\mc T_j=(\T^{(j)},A^{(j)},\gamma^{(j)})$ has $j$ distinguished point legs, homogeneous external insertions, and nonzero value $\lambda_j$. Open one of its distinguished point legs. The same degree argument gives the class $\lambda_j\,1_M$ at that leg. Join the open legs of $\mc T_j$ and a copy of $\mc T_2$ to two markings of a new degree-zero, three-marked vertex, and put $[\pt_M]$ at its third marking. The result is a decorated primary tree $\mc T_{j+1}$ with $(j-1)+(2-1)+1=j+1$ distinguished point legs. With the remaining external legs of $\mc T_j$ ordered first, those of the copy of $\mc T_2$ next, and the new point leg last, its full diagonal contraction is
\begin{equation}
  \left\langle\gamma^{(j+1)}\right\rangle^M_{\T^{(j+1)},A^{(j+1)}}
  =\left\langle\lambda_j\,1_M,\lambda\,1_M,[\pt_M]
    \right\rangle^M_{0,0}
  =\lambda_j\lambda.
  \label{eq:more-point-tree-gluing}
\end{equation}
Starting with $\lambda_2=\lambda$, this constructs, for every $k\ge2$, a tree satisfying
\[
  \left\langle\gamma^{(k)}\right\rangle^M_{\T^{(k)},A^{(k)}}=\lambda^{k-1}\ne0.
\]
Since $k\ge2$ is arbitrary, this proves \textup{(iii)}.

Finally, every vertex class of a tree with nonzero invariant is zero or has positive symplectic area. If all were zero, reduce the tree along a path between two point legs. By Lemma~\ref{lem:gw-degree-zero}, each path operator is a cup product or zero, hence preserves $\ration[\pt_M]$. The resulting class therefore pairs to zero with $[\pt_M]$ for $2n>0$, contradicting the nonzero invariant. Thus the total area is positive.
\end{proof}

\begin{remark}\label{rem:src-projective-implies-rc}
The tree criterion of $\SRC$ has a direct geometric consequence when the symplectic manifold comes from a smooth projective variety. Let $M$ be a connected smooth complex projective variety of positive dimension, equipped with a K\"ahler form $\omega$. Then we have
\[
\SRC(M)\quad \Longrightarrow \quad M \text{  is rationally connected}.
\]
In fact, by Proposition~\ref{prop:src-tree-criterion}, there is a nonzero primary tree invariant with two distinguished point insertions. Deformation invariance of GW-invariants allows us to compute this invariant using the integrable complex structure of $M$. Without loss of generality, suppose the first two external legs carrying $[\pt_M]$. Then the two-point evaluation map $(\operatorname{ev}_1,\operatorname{ev}_2)\co \mathcal Z_T\rto M\times M$ has dense image. Otherwise, we could represent the two point classes in neighborhoods whose product is disjoint from the image, and the virtual integral would vanish. A matching tuple over a general pair glues to a connected nodal genus-zero curve, whose image contains a chain of rational curves between the two points. Thus $M$ is rationally chain connected and, since it is smooth and projective over $\C$, is rationally connected. 
\end{remark}

\subsection{Vanishing of descendant GW-invariants}
\label{sec:gw-descendants}

Let $I\subseteq V$ be a GW-ideal. Corollary~\ref{cor:stable=vanishing} characterizes its stability by the mixed primary vanishing \eqref{eq:gw-mixed-vanishing}. We now extend this vanishing to all genus-zero descendants, including descendants at both distinguished markings. Thus the primary operators used to define a GW-ideal already control this larger family of invariants.

\begin{theorem}[Mixed descendant vanishing]
\label{coro:gw-all-descendant-vanishing}
Let $I\subseteq V$ be a GW-ideal. For every stable datum $(0,m+2,A)$, every $a\in I$ and $b\in I^\perp$, arbitrary auxiliary classes $\al_1,\ldots,\al_m\in V$, and all nonnegative integers $p,q,d_1,\ldots,d_m$, one has
\begin{equation}
  \left\langle
    \tau_p(a),\tau_{d_1}(\al_1),\ldots,
    \tau_{d_m}(\al_m),\tau_q(b)
  \right\rangle^M_{0,A}=0.
  \label{eq:gw-all-descendant-mixed-vanishing}
\end{equation}
\end{theorem}

The main tool proving this theorem is the genus-zero topological recursion relation (TRR) for descendant GW-invariants. We first record its form and then prove stability for operators whose output marking has no descendant. The full theorem follows by applying TRR once more at the second distinguished marking.

\begin{remark}[TRR]
\label{rem:gw-trr}
Suppose a marking $i$ has positive descendant degree, and let $j,k$ be two other distinct markings. The recursion splits the domain so that $i$ lies on one component and $j,k$ lie on the other. Writing $L$ for the remaining markings, one has
\begin{align}
 &\left\langle\tau_{d_i}(\gamma_i),
       \tau_{d_j}(\gamma_j),\tau_{d_k}(\gamma_k),
       \tau_{\mathbf d_L}(\underline{\gamma}_L)
  \right\rangle^M_{0,A}
  \notag\\
 &\quad=
  \sum_{\substack{A_1+A_2=A\\S\sqcup T=L}}
  \operatorname{Contr}_{\Delta_M}\!\Bigl(
    \left\langle\tau_{d_i-1}(\gamma_i),
      \tau_{\mathbf d_S}(\underline{\gamma}_S),\bullet
    \right\rangle^M_{0,A_1},
  \label{eq:gw-trr-contraction}\\
 &\hspace{10em}
    \left\langle\bullet,\tau_{d_j}(\gamma_j),
      \tau_{d_k}(\gamma_k),
      \tau_{\mathbf d_T}(\underline{\gamma}_T)
    \right\rangle^M_{0,A_2}\Bigr). \notag
\end{align}
Here $S\sqcup T=L$ is a partition of the remaining labeled markings, and the order within each factor is inherited from the original list. The notation $\tau_{\mathbf d_S}(\underline\gamma_S)$ denotes the ordered list of the corresponding descendant insertions. The symbol $\operatorname{Contr}_{\Delta_M}$ denotes contraction with the full Poincar\'e diagonal, including the Koszul signs from permuting homogeneous insertions. Terms with an unstable degree-zero factor are omitted. Formula~\eqref{eq:gw-trr-contraction} applies whenever there are at least three markings, including the three-marked positive-degree case. We use the usual descendant divisor equation to handle two-marked invariants.
\end{remark}

For $p,d_1,\ldots,d_m\ge0$, write
$\mathbf d=(d_1,\ldots,d_m)$. Nondegeneracy of the Poincar\'e pairing defines a {\bf descendant GW-operator} $T^M_{A;p,\mathbf d;\ual}\co V\rto V$ by
\begin{equation}
  \eta\!\left(T^M_{A;p,\mathbf d;\ual}(a),b\right)
  =\left\langle
    \tau_p(a),\tau_{d_1}(\al_1),\ldots,
    \tau_{d_m}(\al_m),b
  \right\rangle^M_{0,A}.
  \label{eq:gw-descendant-coefficient-operator}
\end{equation}
The last marking has no descendant. When $p=d_1=\cdots=d_m=0$, this is the primary GW-operator $C^M_{A;\ual}$.

\begin{prop}
\label{prop:gw-one-sided-descendants}
If $I\subseteq V$ is a GW-ideal, then
\begin{equation}
  T^M_{A;p,\mathbf d;\ual}(I)\subseteq I
  \label{eq:gw-one-sided-stability}
\end{equation}
for every operator defined by \eqref{eq:gw-descendant-coefficient-operator}. Equivalently,
\begin{equation}
  \left\langle\tau_p(a),
    \tau_{d_1}(\al_1),\ldots,
    \tau_{d_m}(\al_m),b
  \right\rangle^M_{0,A}=0
  \qquad(a\in I,\ b\in I^\perp).
  \label{eq:gw-one-sided-mixed-vanishing}
\end{equation}
\end{prop}

\begin{proof}
It suffices to prove \eqref{eq:gw-one-sided-mixed-vanishing}, since its equivalence to \eqref{eq:gw-one-sided-stability} follows from $(I^\perp)^\perp=I$. By multilinearity we may assume that all insertions are homogeneous.

For $A=0$, stability requires $m+2\ge3$, and $\M_{0,m+2}(M,0)=M\times\M_{0,m+2}$. The descendant invariant factors into an intersection number of $\psi$-classes on $\M_{0,m+2}$ and the cup-product integral
\[
  \int_M a\smile\al_1\smile\cdots\smile\al_m\smile b.
\]
This integral is zero because $I$ is a cup-ideal and $b\in I^\perp=\operatorname{Ann}(I)$.

We may therefore assume $\omega(A)>0$. We induct on the total descendant degree
\[
  \delta=p+\sum_{j=1}^m d_j,
\]
simultaneously for all effective classes, all numbers of auxiliary markings, and all insertions. The case $\delta=0$ is the mixed primary vanishing in Corollary~\ref{cor:stable=vanishing}. Suppose the assertion holds whenever $\delta<\ell$, and consider $\delta=\ell>0$.

\begin{enumerate}
\item Suppose $m\ge1$ and some auxiliary descendant degree $d_j$ is positive. Put $R_j=\{1,\ldots,m\}\setminus\{j\}$. Apply TRR at the marking carrying $\al_j$, using the markings carrying $a,b$ as the other two distinguished markings. This gives
\begin{align*}
 &\left\langle\tau_p(a),
   \tau_{d_1}(\al_1),\ldots,\tau_{d_m}(\al_m),b
  \right\rangle^M_{0,A}\\
 &\quad=
 \sum_{\substack{A_1+A_2=A\\S\sqcup T=R_j}}
 \operatorname{Contr}_{\Delta_M}\!\Bigl(
   \left\langle\tau_{d_j-1}(\al_j),
     \tau_{\mathbf d_S}(\ual_S),\bullet
   \right\rangle^M_{0,A_1},\\
 &\hspace{12em}
   \left\langle\bullet,\tau_p(a),b,
     \tau_{\mathbf d_T}(\ual_T)
   \right\rangle^M_{0,A_2}\Bigr).
\end{align*}
For every splitting, the second factor contains both distinguished insertions, and its total descendant degree is
\[
  p+\sum_{i\in T}d_i
  \le p+\sum_{i\ne j}d_i
  =\ell-d_j<\ell.
\]
For each possible cohomology insertion at the node, this factor vanishes by the induction hypothesis. Consequently the entire diagonal contraction is zero for every splitting.

\item Suppose $m\ge1$ and $d_1=\cdots=d_m=0$. Since $\delta>0$, we have $p>0$. Put $R=\{2,\ldots,m\}$ and apply TRR at the marking carrying $a$, using the markings carrying $\al_1,b$ as the other distinguished markings:
\begin{align*}
 &\left\langle\tau_p(a),\al_1,\ldots,\al_m,b
  \right\rangle^M_{0,A}\\
 &\quad=
 \sum_{\substack{A_1+A_2=A\\S\sqcup T=R}}
 \operatorname{Contr}_{\Delta_M}\!\Bigl(
   \left\langle\tau_{p-1}(a),\ual_S,\bullet
   \right\rangle^M_{0,A_1},
   \left\langle\bullet,\al_1,b,\ual_T
   \right\rangle^M_{0,A_2}\Bigr).
\end{align*}
Choose a homogeneous basis $\{u_1,\ldots,u_s,v_1,\ldots,v_t\}$ extending a basis of $I$, and its Poincar\'e-dual basis as in Remark~\ref{rem:basis-dual-basis}. Thus $u_i\in I$ and $\check v_j\in I^\perp$. Orient the contraction so that the dual basis elements occur in the first factor. For a fixed splitting, the full contraction is a sum of terms of the two forms
\[
 \pm\left\langle\tau_{p-1}(a),\ual_S,\check u_i
     \right\rangle^M_{0,A_1}
     \left\langle u_i,\al_1,b,\ual_T
     \right\rangle^M_{0,A_2}
\]
and
\[
 \pm\left\langle\tau_{p-1}(a),\ual_S,\check v_j
     \right\rangle^M_{0,A_1}
     \left\langle v_j,\al_1,b,\ual_T
     \right\rangle^M_{0,A_2}.
\]
In the first expression the second factor vanishes by mixed primary vanishing, because $u_i\in I$ and $b\in I^\perp$. In the second expression the first factor vanishes by induction, because $a\in I$, $\check v_j\in I^\perp$, and its descendant degree is $p-1=\ell-1$. Thus every summand of the diagonal contraction is zero, independently of its Koszul sign.

\item Finally, suppose $m=0$. Here $p=\ell>0$. Choose $D\in H^2(M;\ration)$ with $\langle D,A\rangle\ne0$. Such a class exists because $\omega(A)>0$, so $A$ has nonzero image in $H_2(M;\ration)$. The descendant divisor equation gives
\begin{align*}
  \left\langle D,\tau_p(a),b\right\rangle^M_{0,A}
  ={}&\langle D,A\rangle
       \left\langle\tau_p(a),b\right\rangle^M_{0,A}
       +\left\langle\tau_{p-1}(D\smile a),b
       \right\rangle^M_{0,A}.
\end{align*}
The left side vanishes by the already established case with one auxiliary marking at the same total descendant degree. The last term vanishes by induction, since $D\smile a\in I$ and its descendant degree is $p-1$. Dividing by $\langle D,A\rangle$ proves the two-point case.
\end{enumerate}
These cases prove the induction step for $\delta=\ell$, and hence the proposition.
\end{proof}

\begin{remark}[Propagation along a path]
\label{rem:path-adapted-basis}
The adapted-basis argument also applies to a tree with two distinguished legs carrying classes in a graded subspace $U$ and its orthogonal $U^\perp$, provided every vertex functional vanishes whenever one of its insertions lies in $U$ and another in $U^\perp$. Follow the unique path between the distinguished legs and orient each diagonal contraction as above. Either a dual element in $U^\perp$ meets the incoming $U$-class, causing that vertex factor to vanish, or the corresponding basis element propagates a $U$-class to the next vertex. At the terminal vertex it meets the distinguished $U^\perp$-insertion. Thus every term of the full contraction has a mixed vertex and vanishes. The branches off the path provide auxiliary insertions. This argument uses the entire diagonal expansion and does not require selecting an individual summand of a nonzero contraction.
\end{remark}

\begin{proof}[Proof of Theorem~\ref{coro:gw-all-descendant-vanishing}]
The case $q=0$ is Proposition~\ref{prop:gw-one-sided-descendants}. By Corollary~\ref{cor:stable=vanishing}, $I^\perp$ is also a GW-ideal, so that proposition applies to both $I$ and $I^\perp$.

Suppose $q>0$ and $m\ge1$. Apply TRR at the last marking, using the markings carrying $a$ and $\al_1$ as the other two distinguished markings. Put $R=\{2,\ldots,m\}$. The invariant in \eqref{eq:gw-all-descendant-mixed-vanishing} becomes a sum over $A_1+A_2=A$ and $S\sqcup T=R$ of diagonal contractions of
\[
\left\langle\tau_{q-1}(b),
  \tau_{\mathbf d_S}(\ual_S),\bullet\right\rangle^M_{0,A_1}
\quad\text{and}\quad
\left\langle\bullet,\tau_p(a),\tau_{d_1}(\al_1),
  \tau_{\mathbf d_T}(\ual_T)\right\rangle^M_{0,A_2}.
\]
After ordering each factor so that its open marking is the output, Proposition~\ref{prop:gw-one-sided-descendants} shows that the represented classes belong to $I^\perp$ and $I$, respectively. Their contraction is their Poincar\'e pairing, up to the Koszul sign determined by these orderings, and is therefore zero. This proves the theorem whenever an auxiliary marking is present.

It remains to consider $m=0$ and $q>0$. There is no stable two-marked degree-zero datum, so we have $\omega(A)>0$. Choose $D\in H^2(M;\ration)$ with $\langle D,A\rangle\ne0$ and induct on $p+q$, with the cases $q=0$ already established. The descendant divisor equation gives
\begin{align*}
\left\langle D,\tau_p(a),\tau_q(b)\right\rangle^M_{0,A}
={}&\langle D,A\rangle
  \left\langle\tau_p(a),\tau_q(b)\right\rangle^M_{0,A}\\
&+\left\langle\tau_{p-1}(D\smile a),\tau_q(b)
  \right\rangle^M_{0,A}\\
&+\left\langle\tau_p(a),\tau_{q-1}(D\smile b)
  \right\rangle^M_{0,A},
\end{align*}
where the term with $p-1$ is omitted when $p=0$. The left side vanishes by the preceding case $m=1$. Both correction terms have smaller total descendant degree and vanish by induction, because $D\smile a\in I$ and $D\smile b\in I^\perp$. Division by $\langle D,A\rangle$ proves the remaining two-marked case.
\end{proof}

\begin{remark}[$\SRC$ by descendant tree invariant]
Proposition \ref{prop:gw-one-sided-descendants} implies that, the GW-stability (in Definition \ref{def:gw-stable-ideal}) with respect to all primary GW-operators is equivalent to the stability with respect to all descendant GW-operators in \eqref{eq:gw-descendant-coefficient-operator}. In particular, we can add descendants to the tree invariant in Definition \ref{def:primary-tree-invariant} to get descendant tree invariant; and then the $\SRC$ can be also characterized by a nonzero descendant tree invariant with two descendant point insertions.
\end{remark}

\subsection[Comparison with connected GW-invariant criteria]{Comparison with GW-invariant formulations of symplectic uniruledness and rational connectedness}
\label{sec:src-comparisons}

We now compare Definition~\ref{def:sur-src} with the formulations of symplectic uniruledness and rational connectedness based on a single connected GW-invariant in \cite{Lit-Ruan2009,Hu-Ruan2013,Tian2012,Hu-Li-Ruan-Zhang2024SSM}. Theorem~\ref{coro:gw-all-descendant-vanishing} allows the comparison to include descendants at the distinguished point markings as well as at auxiliary markings.

Hu--Li--Ruan \cite[Definitions 4.4--4.5]{Hu-Li-Ruan2008} define symplectic uniruledness by a nonzero connected genus-zero primary invariant in a nonzero class with one point insertion. Proposition~\ref{prop:sur-point-insertion} shows that this is precisely our $\SUR$ condition. Their Theorem 4.10 and Remark 4.11 in \cite{Hu-Li-Ruan2008} also give an equivalent criterion using descendants, including a descendant at the point marking. In the possibly disconnected formulation, the component carrying the point insertion must have nonzero effective class.

We now turn to symplectic rational connectedness. The 2008 preprint version of Hu--Ruan \cite[Definitions 5.3--5.4]{Hu-Ruan2013} requires a nonzero \textbf{connected} genus-zero descendant invariant in a nonzero effective class with $k\ge2$ point insertions. Li--Ruan \cite[\S3.4]{Lit-Ruan2009} use the two-point descendant condition, whereas Tian \cite[Definition 1.9]{Tian2012} uses the two-point \textbf{primary} condition. In the Hu--Ruan preprint, ``strongly $k$-point'' requires every insertion, including the auxiliary ones, to be primary. The later survey \cite[Definitions 3.4--3.5]{Hu-Li-Ruan-Zhang2024SSM} uses ``strongly'' when the $k$ point insertions are primary, while descendants at auxiliary markings are permitted. We use ``primary'' only when \textbf{all} insertions are primary. {\bf Each connected-invariant $\SRC$ criterion just listed differs in form from our $\SRC$ condition, which is characterized by the primary tree invariant of Proposition~\ref{prop:src-tree-criterion}.}

\begin{prop}
\label{prop:connected-invariants-imply-src}
Suppose $k\ge2$ and there is a nonzero connected genus-zero invariant in a nonzero class $A$ of the form
\begin{equation}\label{eq:connected-src-comparison}
\left\langle\tau_{d_1}([\pt_M]),\ldots,\tau_{d_k}([\pt_M]),
\tau_{d_{k+1}}(\alpha_{k+1}),\ldots,\tau_{d_l}(\alpha_l)
\right\rangle^M_{0,A}\ne0.
\end{equation}
Then $M$ is $\SRC$ in the sense of Definition~\ref{def:sur-src}. This includes both the primary and the descendant conditions above.
\end{prop}

\begin{proof}
If $M$ were not $\SRC$, Corollary~\ref{cor:point-ideal-not-src} would give $I_M^2=0$, hence $I_M\subseteq I_M^\perp$ under the Poincar\'e pairing. Since $[\pt_M]\in I_M$, two of the point insertions in \eqref{eq:connected-src-comparison} would lie respectively in $I_M$ and $I_M^\perp$. Theorem~\ref{coro:gw-all-descendant-vanishing} would force the invariant to vanish, a contradiction.
\end{proof}

The converse leads to the following questions about a \textbf{single connected} two-point invariant.
\begin{question}\label{ques:tree-versus-connected-src}
Does $I_M=H^*(M;\ration)$ imply a nonzero connected genus-zero descendant invariant with two point insertions? Does it imply one with only primary insertions?
\end{question}

For smooth projective surfaces, both questions have affirmative answers. For such a surface, the tree criterion implies algebraic rational connectedness by Remark~\ref{rem:src-projective-implies-rc}. The existence of a connected primary invariant with two point insertions then follows from the geometry of rational surfaces.

\begin{prop}
\label{prop:src-projective-surfaces}
Let $M$ be a smooth complex projective surface equipped with a K\"ahler form. The following conditions are equivalent:
\begin{enumerate}
\item $M$ is $\SRC$ in the sense of Definition~\ref{def:sur-src}.
\item There is a nonzero connected genus-zero \textbf{primary} GW-invariant in a nonzero effective class with two distinguished point insertions.
\item There is a nonzero connected genus-zero \textbf{descendant} GW-invariant in a nonzero effective class with two distinguished point insertions.
\end{enumerate}
Additional insertions, including further point insertions, are allowed in \textup{(ii)} and \textup{(iii)}.
\end{prop}

\begin{proof}
The implication \textup{(ii)}$\Longrightarrow$\textup{(iii)} follows by setting all descendant exponents equal to zero. The implication \textup{(iii)}$\Longrightarrow$\textup{(i)} is Proposition~\ref{prop:connected-invariants-imply-src}.

We next consider \textup{(i)}$\Longrightarrow$\textup{(ii)}. By Remark~\ref{rem:src-projective-implies-rc} $M$ is rationally connected. Tian \cite[Proposition 5.2]{Tian2012} proves that a rationally connected projective surface admits a nonzero connected genus-zero primary GW-invariant with at least two point insertions. Choose two of its point markings as the distinguished ones and regard any remaining point markings as additional insertions. The resulting invariant satisfies \textup{(ii)} and completes the proof.
\end{proof}

The same conclusion extends to symplectic four-manifolds by the classification of rational and ruled symplectic four-manifolds.

\begin{coro}
\label{cor:src-symplectic-four}
Let $(M,\omega)$ be a connected closed symplectic four-manifold. Conditions \textup{(i)}--\textup{(iii)} of Proposition~\ref{prop:src-projective-surfaces} are equivalent for $M$. They hold precisely when $(M,\omega)$ is a symplectic rational surface.
\end{coro}

\begin{proof}
Again \textup{(ii)} implies \textup{(iii)}, and \textup{(iii)} implies \textup{(i)} by Proposition~\ref{prop:connected-invariants-imply-src}. If $M$ satisfies \textup{(i)}, then it is $\SUR$ by Definition~\ref{def:sur-src}. The classification of uniruled symplectic four-manifolds \cite[Theorem 7.3]{Wendl2018LowDimensions} says that $M$ is a symplectic rational surface or a blowup of an $S^2$-bundle over a surface $\Sigma_g$ of positive genus. The deformation results for rational and ruled symplectic four-manifolds \cite{McDuff1991RationalRuled,LalondeMcDuff1996}, together with deformation of their symplectic blowups, identify $(M,\omega)$ up to symplectic deformation with a projective K\"ahler model. More explicitly, the minimal rational or ruled surface can be deformed to a projective K\"ahler surface. After shrinking the finitely many blowup sizes, the blowups can be carried along this deformation and realized at its endpoint as small K\"ahler blowups at points. The deformation property of symplectic blowups is described in \cite[Theorem 3.8]{Wendl2018LowDimensions}. The resulting projective model is connected to $(M,\omega)$ through symplectic forms, so its GW-invariants, under the induced identification of homology and cohomology, compute those of $(M,\omega)$. In particular, this step uses symplectic deformation equivalence and hence preserves the GW-operators and $I_M$.

In the latter case, the projective model has a holomorphic projection $\pi\co M\rto\Sigma_g$. Every holomorphic map $\mathbb P^1\rto\Sigma_g$ is constant. This applies to every irreducible component of each vertex stable map, including the nonconstant components mapping to $M$. The constants agree across nodes within a vertex curve and, by the matching conditions, across the edges of the decorated tree. Consequently the image of each matching space $\mathcal Z_\T$ under the two distinguished evaluations lies in
\[
  M\times_{\Sigma_g}M
  =\{(x,y)\in M\times M\mid\pi(x)=\pi(y)\}.
\]
Taking representatives of the two point insertions near points in distinct fibers, with disjoint images in $\Sigma_g$, makes every such tree invariant zero. This contradicts Proposition~\ref{prop:src-tree-criterion}. Therefore $M$ is symplectically rational. Its projective K\"ahler model is a rational surface, so Proposition~\ref{prop:src-projective-surfaces} gives a nonzero connected primary invariant with at least two point insertions. Deformation invariance of GW-invariants transfers this invariant back to $(M,\omega)$, proving \textup{(ii)}. The same argument proves \textup{(ii)} for any symplectic rational surface.
\end{proof}

\subsection{Vanishing of twisted Gromov--Witten invariants}
\label{sec:gw-characteristic-twists}

We now extend mixed descendant vanishing to the multiplicatively twisted invariants defined in \eqref{eq:twisted-local-invariant}.

\begin{theorem}[Mixed twisted vanishing]
\label{lem:twisted-mixed-vanishing}
Let $I\subseteq V$ be a GW-ideal and let $E\rto M$ be a complex vector bundle.  For every stable datum $(0,m+2,A)$, every $a\in I$ and $b\in I^\perp$, arbitrary auxiliary classes $\gamma_1,\ldots,\gamma_m\in V$, and nonnegative integers $p,q,d_1,\ldots,d_m$, one has
\[
  \left\langle
    \tau_p(a),\tau_{d_1}(\gamma_1),\ldots,
    \tau_{d_m}(\gamma_m),\tau_q(b)
  \right\rangle^{M,E}_{0,A}=0.
\]
The equality holds coefficientwise for every characteristic class $\mathbf c_{\mathbf s}$ of the form used in \eqref{eq:twisted-local-invariant}.
\end{theorem}

\begin{proof}
By multilinearity, it suffices to take homogeneous insertions.  Our standing assumptions give $\dim M>0$.  If one also allows a connected zero-dimensional target, its cohomology is $\ration$, and either $I=0$ or $I^\perp=0$; the assertion then holds as well.

Fix a stable datum $(0,k,B)$ with $k\ge2$, descendant powers $d_1,\ldots,d_k$, and homogeneous insertions $\gamma_1,\ldots,\gamma_k$ such that
\[
  \gamma_1\in I,\qquad \gamma_k\in I^\perp.
\]
Write
\[
  \Omega=\prod_{i=1}^{k}\psi_i^{d_i}\ev_i^*\gamma_i,
  \qquad
  \chi_B(E)=\operatorname{rank}_{\cplane}(E)
              +\langle c_1(E),B\rangle.
\]
The virtual rank of $\mathscr E_{B,k}$ is $\chi_B(E)$, independently of the number of markings.  Separate the rank term in the characteristic class by putting
\[
  \mathbf c_{\mathbf s}(\mathscr E_{B,k})
  =e^{s_0\chi_B(E)}
       \widehat{\mathbf c}_{\mathbf s}(\mathscr E_{B,k}),
  \qquad
  \widehat{\mathbf c}_{\mathbf s}(F)
  :=\exp\!\left(\sum_{\ell\ge1}s_\ell
                            \operatorname{ch}_\ell(F)\right).
\]
Thus
\begin{align*}
  \widehat{\mathbf c}_{\mathbf s}(\mathscr E_{B,k})
  ={}&1+\sum_{\ell\ge1}s_\ell
                    \operatorname{ch}_\ell(\mathscr E_{B,k})
                    +\frac12\sum_{\ell,j\ge1}s_\ell s_j
       \operatorname{ch}_\ell(\mathscr E_{B,k})
       \operatorname{ch}_j(\mathscr E_{B,k})+\cdots.
\end{align*}
The twisted invariant is $e^{s_0\chi_B(E)}F(B,k,\Omega,\mathbf s)$, where
\[
  F(B,k,\Omega,\mathbf s)
  :=\int_{[\M_{0,k}(M,B)]^{\vir}}
       \widehat{\mathbf c}_{\mathbf s}(\mathscr E_{B,k})\,\Omega,
  \qquad \mathbf s=(s_1,s_2,\ldots).
\]
The scalar factor $e^{s_0\chi_B(E)}$ is invertible.  It therefore suffices to prove $F(B,k,\Omega,\mathbf s)=0$ for every such datum and every $\Omega$ whose first and last insertions belong to $I$ and $I^\perp$, respectively.  By graded symmetry, the same assertion then holds with the two distinguished insertions at any two distinct markings.

For a multi-index $\nu=(\nu_1,\nu_2,\ldots)$ of nonnegative integers with finite support, put
\[
  |\nu|=\sum_{\ell\ge1}\nu_\ell,\qquad
  \nu!=\prod_{\ell\ge1}\nu_\ell!,\qquad
  \mathbf s^\nu=\prod_{\ell\ge1}s_\ell^{\nu_\ell}.
\]
Expanding the exponential gives
\[
  F(B,k,\Omega,\mathbf s)
   =\sum_\nu F_\nu(B,k,\Omega)\,\mathbf s^\nu,
\]
where
\[
  F_\nu(B,k,\Omega)
  =\frac{1}{\nu!}
    \int_{[\M_{0,k}(M,B)]^{\vir}}
      \left(\prod_{\ell\ge1}
          \operatorname{ch}_\ell(\mathscr E_{B,k})^{\nu_\ell}
      \right)\Omega.
\]
In particular, $|\nu|$ counts the number of Chern-character factors; it is not their total cohomological degree.  All formal series and coefficient extractions below are understood coefficientwise.

We prove the following assertion simultaneously for all stable data, all descendant powers, and all auxiliary insertions, by induction on $N$:
\begin{equation}\label{eq:inductionhypo}
  \begin{gathered}
    F_\nu(B,k,\Omega)=0\quad\text{whenever }|\nu|=N,\quad
    \gamma_1\in I,\quad\gamma_k\in I^\perp.
  \end{gathered}
\end{equation}
For $N=0$ this is precisely the untwisted mixed descendant vanishing:
\[
  F_0(B,k,\Omega)
   =\left\langle
       \tau_{d_1}(\gamma_1),\ldots,\tau_{d_k}(\gamma_k)
     \right\rangle^M_{0,B}=0
\]
by Theorem~\ref{coro:gw-all-descendant-vanishing}.

Suppose the assertion is known in every parameter degree less than $N$, and let $|\nu|=N>0$.  For a formal series $G$, denote its $\mathbf s^\mu$-coefficient by $[\mathbf s^\mu]G$.  Choose an index $\ell$ with $\nu_\ell>0$, and let $\mathbf e_\ell$ be the multi-index with a single nonzero entry, equal to $1$, in position $\ell$. Differentiating the formal series gives
\[
  \nu_\ell F_\nu(B,k,\Omega)
   =[\mathbf s^{\nu-\mathbf e_\ell}]
      \frac{\partial F}{\partial s_\ell}(B,k,\Omega,\mathbf s).
\]
Consequently,
\begin{equation}\label{eq:coeff}
  \nu_\ell F_\nu(B,k,\Omega)
  =[\mathbf s^{\nu-\mathbf e_\ell}]
    \int_{[\M_{0,k}(M,B)]^{\vir}}
       \operatorname{ch}_\ell(\mathscr E_{B,k})
       \widehat{\mathbf c}_{\mathbf s}(\mathscr E_{B,k})\,\Omega.
\end{equation}
The remaining twist on the right-hand side is evaluated in parameter degree $N-1$.  We use Grothendieck--Riemann--Roch to replace the additional Chern-character factor $\operatorname{ch}_\ell(\mathscr E_{B,k})$ by insertions at ordinary markings, at a new marking, or at the branches of a node.  The induction hypothesis will then apply to each resulting term.

Let
\[
  f\co\M_{0,k+1}(M,B)\rto\M_{0,k}(M,B)
\]
be the map forgetting the last marking and stabilizing. For a splitting $B=B_1+B_2$ and a partition $S\sqcup T=\{1,\ldots,k\}$, set
\[
  \mathfrak D_{B_1,S;B_2,T}
  :=\M_{0,S\cup\{+\}}(M,B_1)
        \mathop{\times}_{M}
     \M_{0,T\cup\{-\}}(M,B_2),
\]
and let
\[
  \jmath\co\mathfrak D_{B_1,S;B_2,T}
                 \rto\M_{0,k}(M,B)
\]
glue the two indicated markings.  The fiber product is taken using the evaluations at $+$ and $-$, and its virtual class is given by the diagonal Gysin pullback of the product virtual class.  Write $\ev_\bullet$ for the common evaluation at the node.  We sum only over stable splittings; an unstable degree-zero factor is omitted.

The genus-zero universal-curve GRR formula, after capping with the virtual class, takes the form
\begin{equation}\label{eq:twisted-grr-virtual}
  \operatorname{ch}_\ell(\mathscr E_{B,k})
       \cap[\M_{0,k}(M,B)]^{\vir}
    =\mathcal R_1+\mathcal R_2+\mathcal R_3,
\end{equation}
where
\begin{align*}
  \mathcal R_1
  ={}&\sum_{\substack{m+j=\ell+1\\m,j\ge0}}
        \frac{\msf B_m}{m!}\,
        f_*\!\left(
          \psi_{k+1}^{m}\ev_{k+1}^*\operatorname{ch}_j(E)
             \cap[\M_{0,k+1}(M,B)]^{\vir}
        \right),\\
  \mathcal R_2
  ={}&-\sum_{\substack{m+j=\ell+1\\m\ge1,\ j\ge0}}
         \frac{\msf B_m}{m!}
         \sum_{i=1}^{k}
          \psi_i^{m-1}\ev_i^*\operatorname{ch}_j(E)
             \cap[\M_{0,k}(M,B)]^{\vir},\\
  \mathcal R_3
  ={}&\frac12
       \sum_{\substack{m+j=\ell+1\\m\ge2,\ j\ge0}}
         \frac{\msf B_m}{m!}
         \sum_{\mathrm{spl}}
          \jmath_*\!\left(
            \ev_\bullet^*\operatorname{ch}_j(E)
             \sum_{u+v=m-2}(-1)^u\psi_+^u\psi_-^v
             \cap[\mathfrak D_{B_1,S;B_2,T}]^{\vir}
          \right).
\end{align*}
Here $\msf B_m$ are the Bernoulli numbers, with $\msf B_0=1$ and $\msf B_1=-\tfrac12$.  The last sum is over ordered stable splittings, which accounts for the factor $\tfrac12$. This is the genus-zero form of \cite[Appendix~1, equation~(24)]{Coates-Givental2007}; the corresponding formula for a symplectic target is described in \cite[Appendix~B]{Coates2003-thesis}.  The equality after capping with the virtual class is exactly what is needed for \eqref{eq:coeff}.

After substituting \eqref{eq:twisted-grr-virtual} into \eqref{eq:coeff}, define
\[
  L_i=[\mathbf s^{\nu-\mathbf e_\ell}]
       \int_{\mathcal R_i}
          \widehat{\mathbf c}_{\mathbf s}(\mathscr E_{B,k})\,\Omega,
  \qquad i=1,2,3.
\]
Then $\nu_\ell F_\nu=L_1+L_2+L_3$.  We prove that each term is zero.

\medskip
\noindent\textbf{The terms at the existing markings.}
We first consider $L_2$.  Apart from its numerical coefficient, each summand has the form
\begin{align*}
  &[\mathbf s^{\nu-\mathbf e_\ell}]
    \int_{[\M_{0,k}(M,B)]^{\vir}}
       \psi_i^{m-1}\ev_i^*\operatorname{ch}_j(E)
       \widehat{\mathbf c}_{\mathbf s}(\mathscr E_{B,k})\,\Omega
       =F_{\nu-\mathbf e_\ell}(B,k,\Omega'),
\end{align*}
where $\Omega'$ is obtained by replacing $d_i$ by $d_i+m-1$ and $\gamma_i$ by $\gamma_i\smile\operatorname{ch}_j(E)$.  If $i=1$, the new first insertion remains in $I$ because $I$ is a cup-product ideal.  If $i=k$, the new last insertion remains in $I^\perp$ because $I^\perp$ is also a cup-ideal.  Otherwise the two distinguished insertions are unchanged.  Since the coefficient has parameter degree $N-1$, every summand vanishes by the induction hypothesis.  Therefore $L_2=0$.

\medskip
\noindent\textbf{The terms obtained by adding a marking.}
Next consider $L_1$.  Naturality of the family index under forgetting a marking gives
\[
  \begin{aligned}
    f^*\operatorname{ch}(\mathscr E_{B,k})
       &=\operatorname{ch}(\mathscr E_{B,k+1}),\qquad
    f^*\widehat{\mathbf c}_{\mathbf s}(\mathscr E_{B,k})
       =\widehat{\mathbf c}_{\mathbf s}(\mathscr E_{B,k+1});
  \end{aligned}
\]
see \cite[Lemma~B.3.1]{Coates2003-thesis}. The projection formula therefore expresses each summand of $L_1$, up to its numerical coefficient, as the $\mathbf s^{\nu-\mathbf e_\ell}$-coefficient of
\begin{equation}\label{eq:Lone}
  \int_{[\M_{0,k+1}(M,B)]^{\vir}}
    \widehat{\mathbf c}_{\mathbf s}(\mathscr E_{B,k+1})
      f^*\Omega\smile
      \psi_{k+1}^{m}\ev_{k+1}^*\gamma,
  \qquad \gamma=\operatorname{ch}_j(E).
\end{equation}
We describe explicitly the change in the descendant insertions. For $1\le i\le k$, the cotangent-line comparison formula is
\[
  f^*\psi_i=\psi_i-D_{i,k+1},
\]
where $D_{i,k+1}$ is the divisor on which $i$ and $k+1$ lie on a degree-zero component having precisely three special points: these two markings and the attaching node.  The class $\psi_i$ on the left belongs to the $k$-marked moduli space, while the one on the right belongs to the $(k+1)$-marked moduli space.  On this divisor both cotangent-line classes associated with the two markings on the three-pointed contracted component are zero.  In particular,
\[
  \psi_i|_{D_{i,k+1}}=0,
  \qquad \psi_{k+1}|_{D_{i,k+1}}=0.
\]
For $d_i\ge1$ it follows, by induction on $d_i$, that
\begin{equation}\label{eq:twisted-forget-psi-power}
  f^*(\psi_i^{d_i})
    =\psi_i^{d_i}
       -D_{i,k+1}\,f^*(\psi_i^{d_i-1}).
\end{equation}
The divisors $D_{i,k+1}$ for different $i$ are disjoint.  Thus, in expanding the product $f^*\Omega$, at most one such divisor occurs in a nonzero correction term.

On $D_{i,k+1}$ the new evaluation coincides with $\ev_i$, and forgetting the degree-zero tail identifies the divisor with the original $k$-marked moduli space.  The index twist pulls back from that moduli space.  Therefore the correction terms contribute only when $m=0$, and \eqref{eq:Lone} equals
\begin{align*}
  &\left\langle
      \tau_{d_1}(\gamma_1),\ldots,\tau_{d_k}(\gamma_k),
      \tau_m(\gamma)
    \right\rangle^{M,E;\widehat{\mathbf c}}_{0,B}\\
  &\quad-\delta_{m0}
    \sum_{\substack{1\le i\le k\\d_i>0}}
     \left\langle
       \tau_{d_1}(\gamma_1),\ldots,
       \tau_{d_i-1}(\gamma_i\smile\gamma),\ldots,
       \tau_{d_k}(\gamma_k)
     \right\rangle^{M,E;\widehat{\mathbf c}}_{0,B}.
\end{align*}
The superscript $\widehat{\mathbf c}$ indicates that the rank factor has been removed from the twist.  This calculation retains the full descendant correction to the forgetting map; in particular, $f^*\Omega$ is not replaced directly by the product of the $(k+1)$-point cotangent-line classes.

Each invariant in the first line still has the two distinguished insertions in $I$ and $I^\perp$.  In a correction term, multiplication by the even class $\gamma$ preserves their ideals if the modified marking is distinguished, and otherwise leaves the distinguished insertions unchanged.  All coefficients being extracted have parameter degree $N-1$.  The induction hypothesis therefore annihilates both the main term and every correction term, and $L_1=0$.

\medskip
\noindent\textbf{The boundary terms.}
Finally, consider $L_3$.  On a boundary fiber product, the normalization sequence for the domain gives, at the level of Chern characters,
\[
  \begin{aligned}
    \jmath^*\operatorname{ch}(\mathscr E_{B,k})
      ={}&\operatorname{pr}_1^*
             \operatorname{ch}(\mathscr E_{B_1,|S|+1})
             +\operatorname{pr}_2^*
             \operatorname{ch}(\mathscr E_{B_2,|T|+1})
          -\ev_\bullet^*\operatorname{ch}(E).
  \end{aligned}
\]
The subtraction is the contribution of the common fiber of $E$ at the node.  In the holomorphic setting this is the Chern character of the corresponding identity in $K$-theory. For the symplectic version used here, see \cite[Lemma~B.3.2]{Coates2003-thesis}.  Multiplicativity consequently gives
\begin{equation}\label{eq:twisted-boundary-factorization}
  \begin{aligned}
    \jmath^*\widehat{\mathbf c}_{\mathbf s}(\mathscr E_{B,k})
      ={}&\operatorname{pr}_1^*
           \widehat{\mathbf c}_{\mathbf s}(\mathscr E_{B_1,|S|+1})
           \cdot\operatorname{pr}_2^*
           \widehat{\mathbf c}_{\mathbf s}(\mathscr E_{B_2,|T|+1})
          \cdot\ev_\bullet^*
           \widehat{\mathbf c}_{\mathbf s}(E)^{-1}.
  \end{aligned}
\end{equation}
Fix one GRR summand, including its powers $\psi_+^u\psi_-^v$ and its class $\operatorname{ch}_j(E)$ at the node.  To extract the $\mathbf s^{\nu-\mathbf e_\ell}$-coefficient of \eqref{eq:twisted-boundary-factorization}, distribute the multi-index among its three factors:
\[
  \mu_1+\mu_2+\mu_0=\nu-\mathbf e_\ell.
\]
Writing $q_1=|\mu_1|$, $q_2=|\mu_2|$, and $q_{\mathrm{node}}=|\mu_0|$, we have
\[
  q_1+q_2+q_{\mathrm{node}}=N-1,
  \qquad q_1<N,\qquad q_2<N.
\]
The node contributes the ordinary even cohomology class
\begin{equation}\label{eq:twisted-node-class}
  \delta
    :=\operatorname{ch}_j(E)\smile
        [\mathbf s^{\mu_0}]
          \widehat{\mathbf c}_{\mathbf s}(E)^{-1}
      \in H^{\mathrm{even}}(M;\ration).
\end{equation}
The powers $\psi_+^u$ and $\psi_-^v$ become descendant powers at the two attaching markings.  All original descendant powers remain at their corresponding markings on the two components.  We must consider the positions of the two distinguished insertions.

\begin{enumerate}
\item Suppose that the two distinguished markings lie on different components. Since $q_1,q_2<N$, the induction hypothesis gives the mixed vanishing required in Remark~\ref{rem:path-adapted-basis}, including descendants at the nodes. The node class $\delta$ can be absorbed into either attaching insertion. Since multiplication by $\delta$ preserves both $I$ and $I^\perp$, the adapted-basis argument in that remark shows that the contraction vanishes.

\item Suppose that the two distinguished markings lie on the same component. The coefficient on that component has parameter degree $q_i<N$ and contains both distinguished insertions. For every attaching insertion it vanishes by the induction hypothesis, so the contraction at the node vanishes.
\end{enumerate}

In both cases the contraction vanishes for every stable splitting and every distribution of the coefficient among the two components and the node.  Hence $L_3=0$.  We have proved
\[
  \nu_\ell F_\nu(B,k,\Omega)=L_1+L_2+L_3=0.
\]
Because $\nu_\ell>0$ and the coefficients have characteristic zero, $F_\nu(B,k,\Omega)=0$.  This completes the induction and proves the theorem after reinstating the invertible rank factor.
\end{proof}

\begin{remark}[Symplectic twists and inverse Euler classes]
\label{rem:symplectic-twists}
Theorem~\ref{lem:twisted-mixed-vanishing} is stated directly for a closed symplectic target and a complex vector bundle.  A symplectic vector bundle equipped with a compatible complex structure is a special case.  For the family index and its GRR formula in this generality, see \cite[Appendix~B]{Coates2003-thesis}.

For later localization arguments, let $E$ carry a scalar $\cplane^\times$-action of a nonzero weight $w$, and let $t$ be the equivariant parameter.  After inverting $t$, the splitting principle gives
\begin{equation}\label{eq:inverse-euler}
  \frac{1}{e_{\cplane^\times}(\mathscr E_{B,k})}
    =(wt)^{-\chi_B(E)}
       \exp\!\left(
          \sum_{s\ge1}
             \frac{(-1)^s(s-1)!}{(wt)^s}
                  \operatorname{ch}_s(\mathscr E_{B,k})
       \right).
\end{equation}
Consequently, mixed vanishing also holds for these inverse-Euler-twisted descendant invariants. The same vanishing holds for a finite product of multiplicative twists associated to complex vector bundles, with independent parameters for the different bundles. The proof of Theorem \ref{lem:twisted-mixed-vanishing} applies by induction on the total number of Chern character factors across all the bundles. This fact will be used in the localization calculation in Section \ref{sec:blowup-ideals} and Section \ref{sec:projective-bundles}.
\end{remark}

\section{The blowup correspondence for GW-ideals}
\label{sec:blowup-ideals}

Let $Y$ be the symplectic blowup of $X$ along $S$. We first recall the decomposition of $H(Y)$ in terms of $H(X)$ and $H(S)$ in Proposition~\ref{prop:blowup-classical-formulas} in Section~\ref{sec:blowup-cohomology}, then prove Theorem~\ref{thm:intro-blowup-correspondence} in two steps. Starting with a GW-ideal of $H(Y)$, we give its decomposition into an ambient ideal and a center ideal in Theorem~\ref{thm:blowup-ideal-decomposition}, then establish the stability of the center ideal on $S$ and the ambient ideal on $X$ in Theorem~\ref{thm:K-stable} and Theorem~\ref{thm:J-stable} respectively. Finally, we characterize the pairs that determine a cup-ideal in $H(Y)$ in Proposition~\ref{prop:blowup-compatible-cup-ideals}, and prove GW-stability of the resulting ideal in Theorem~\ref{thm:converse-main}. We complete the proof of Theorem~\ref{thm:intro-blowup-correspondence} at the end of the section.

\subsection{Blowup cohomology and Poincar\'e pairings}
\label{sec:blowup-cohomology}

Let $(X,\omega)$ be a closed, connected symplectic manifold, and let $i\co S\rto X$ be a closed, connected symplectic submanifold of real codimension $2r\ge4$. Denote its complex normal bundle by $N=N_{S/X}$. Let
\[
  p\co Y=\Bl_SX\rto X
\]
be the symplectic blowup along $S$.  Its exceptional divisor is $E=\P_S(N)$, the projectivization of $N$, with inclusion $j\co E\rto Y$ and projection $q\co E\rto S$. The $\mathcal O_E(-1)$ is the tautological line subbundle of $q^*N$.  The four maps form the Cartesian square
\[
\xymatrix{
E=\P_S(N) \ar[rr]^-j \ar[d]_-q && Y\ar[d]^-p\\
S \ar[rr]^-i && X.}
\]
All cohomology groups have rational coefficients, and Gysin maps use the symplectic orientations and the induced orientations of the normal bundles. Define
\begin{equation}
  h:=c_1(\mathcal O_E(1)),
  \qquad
  e_a(\theta):=
  j_*\!\left(h^{a-1}\smile q^*\theta\right)
  \quad(a\ge1,\ \theta\in H(S)).
  \label{eq:blowup-exceptional-classes}
\end{equation}
With this notation, $[E]=e_1(1)$ is the class Poincar\'e dual to $E$, and $N_{E/Y}=\mathcal O_E(-1)$.

We recall the classical blowup formulas for the cohomology ring of $Y$ (see for example \cite{Voisin2002-Hodge-CAG-I,McDuff1984}).
\begin{prop}[Classical blowup formulas]
\label{prop:blowup-classical-formulas}
There is a graded direct-sum decomposition
\begin{equation}
  H(Y)=p^*H(X)\oplus\bigoplus_{a=1}^{r-1}e_aH(S),
  \qquad |e_a(\theta)|=|\theta|+2a.
  \label{eq:blowup-cohomology-splitting}
\end{equation}
Write
\[
  \mathcal A:=p^*H(X),
  \qquad
  \mathcal V:=\bigoplus_{a=1}^{r-1}e_aH(S).
\]
The presentation of $\mathcal V$ in \eqref{eq:blowup-cohomology-splitting} gives it a right $H(S)$-module structure with action
\begin{equation}
  \left(\sum_{b=1}^{r-1}e_b(\gamma_b)\right)\cdot\theta
  :=
  \sum_{b=1}^{r-1}e_b(\gamma_b\smile\theta).
  \label{eq:blowup-exceptional-base-action}
\end{equation}
For $x\in H(X)$ and $\theta,\beta\in H(S)$, restriction to $E$ and cup product in $H(Y)$ satisfy
\begin{align}
  j^*p^*x&=q^*i^*x,
  &
  j^*e_a(\theta)&=-h^a\smile q^*\theta,
  \label{eq:blowup-restrictions}\\
  p^*x\smile e_a(\theta)
    &=e_a(i^*x\smile\theta),
  \label{eq:blowup-mixed-product}\\
  e_a(\theta)\smile e_b(\beta)
    &=-j_*\!\left(
        h^{a+b-1}\smile q^*(\theta\smile\beta)\right).
  \label{eq:blowup-exceptional-product}
\end{align}
The product identities hold for all positive indices $a,b$, with the convention \eqref{eq:blowup-exceptional-classes}. The Gysin pushforwards satisfy
\begin{equation}
  p_*p^*x=x,\qquad
  p_*e_a(\theta)=0\quad(1\le a<r),\qquad
  p_*e_r(\theta)=i_*\theta.
  \label{eq:blowup-pushforwards}
\end{equation}
In particular, $p^*[\pt_X]=[\pt_Y]$, $p^*1_X=1_Y$.
\end{prop}

\begin{prop}
\label{prop:blowup-pairings}
The summands $\mathcal A$ and $\mathcal V$ are orthogonal for the Poincar\'e pairing, and
\begin{align}
  \eta_Y(p^*x,p^*y)&=\eta_X(x,y),\notag\\
  \eta_Y(p^*x,e_a(\theta))&=0
       \qquad(1\le a<r),
  \label{eq:blowup-ambient-pairings}\\
  \eta_Y(e_a(\theta),e_b(\beta))
    &=-\int_S\theta\smile\beta\smile q_*h^{a+b-1}.
  \label{eq:blowup-exceptional-pairings}
\end{align}
In particular, for $1\le a,b\le r-1$,
\begin{equation}
  \begin{split}
  \eta_Y(e_a(\theta),e_b(\beta))&=0
       \quad(a+b<r),\\
  \eta_Y(e_a(\theta),e_{r-a}(\beta))
       &=-\eta_S(\theta,\beta).
  \end{split}
  \label{eq:blowup-antidiagonal-pairing}
\end{equation}
The pairing on each of $\mathcal A$ and $\mathcal V$ is nondegenerate.  The class $e_r(\theta)$ satisfies the reduction formula
\begin{equation}
  e_r(\theta)=p^*i_*\theta
       -\sum_{a=1}^{r-1}
           e_a\!\left(c_{r-a}(N)\smile\theta\right).
  \label{eq:blowup-highest-power-reduction}
\end{equation}
\end{prop}

\subsection{Exceptional fiber operators}
\label{sec:exceptional-fiber-operations}

We use GW-operators in the class of an exceptional line to separate the ambient and exceptional summands and to recover the coefficients of the individual exceptional classes.

Choose almost complex structures $J_X$ on $X$ and $J_Y$ on $Y$ adapted to the blowup along $S$, so that $p$ and $q$ are pseudoholomorphic and each fiber of $q$ carries its standard complex structure. Let $\f_E\in H_2(E;\Z)$ denote the class of a line in such a fiber, and put $\f=j_*\f_E\in H_2(Y;\Z)$. Both classes are effective for these choices.

Let $\operatorname{Fr}_U(N)\rto S$ be the principal $U(r)$-bundle of unitary frames of $N$.  Both $E$ and the moduli space of three-pointed stable maps in class $\f_E$ are bundles associated with $\operatorname{Fr}_U(N)$, namely
\[
\begin{split}
  E&=\operatorname{Fr}_U(N)\times_{U(r)}\P^{r-1},\\
  \M_{0,3}(E,\f_E)
    &=\operatorname{Fr}_U(N)\times_{U(r)}
          \M_{0,3}(\P^{r-1},1).
\end{split}
\]
Write
\[
  \rho\co\M_{0,3}(E,\f_E)\rto S
\]
for the projection, whose fiber is
$\M_{0,3}(\P^{r-1},1)$.

\begin{lemma}
\label{lem:exceptional-fiber-moduli}
For the adapted almost complex structures, composition with $j\co E\rto Y$ identifies the moduli spaces
\[
  j_\#\co\M_{0,3}(E,\f_E)
     \overset{\cong}{\rto}
     \M_{0,3}(Y,\f)=:\mathcal M_{\f}.
\]
Under this identification, both virtual fundamental classes coincide with the ordinary fundamental class of the associated bundle over $S$. Let $h_i=\ev_i^*h$, with the evaluation maps regarded as maps to $E$.  For nonnegative integers $a_1,a_2,a_3$,
\begin{equation}
  \rho_*(h_1^{a_1}h_2^{a_2}h_3^{a_3})
  \in H^{2(a_1+a_2+a_3-(2r-1))}(S;\Q).
  \label{eq:fiber-integration-degree}
\end{equation}
This class vanishes if $a_1+a_2+a_3<2r-1$.  If equality holds, it is the corresponding degree-one three-point invariant of $\P^{r-1}$ multiplied by $1_S$.  In particular, \begin{equation}
  \rho_*(h_1^a h_2^{r-1}h_3^{r-a})=1_S
  \qquad(1\le a\le r-1).
  \label{eq:degree-one-projective-count}
\end{equation}
\end{lemma}

\begin{proof}
Let $u\co C\rto Y$ be a stable map in class $\f$. Since $p_*\f=0$, the pseudoholomorphic map $p\circ u$ has total $\omega$-area zero. Its restriction to every component is therefore constant. As $C$ is connected, $u$ takes values in a single fiber of $p$. Its nonzero class forces this fiber to lie over $S$, and $u$ has degree one in that projective fiber. Thus $u$ factors uniquely through $j$ as a stable map in class $\f_E$. Conversely, composition with $j$ takes each stable map in class $\f_E$ to a stable map in class $\f$, with the same marked domain and automorphisms. This gives the identification $j_\#$.

In the normal-bundle model the normal linearized Cauchy--Riemann operator is the Dolbeault operator on $u^*\mathcal O_E(-1)$. This bundle has degree $-1$ on the unique nonconstant component and is trivial on every contracted component. A section must vanish on the nonconstant component, and matching at the nodes forces it to vanish on the entire tree. Since the Euler characteristic is zero, we have
\[
  H^i(C,u^*\mathcal O_E(-1))=0,\qquad i=0,1.
\]
The normal direction therefore contributes neither deformations nor obstructions, and $j_\#$ identifies the two virtual classes. The projective fibers are convex, and the obstruction space in the base directions is $H^1(C,\mathcal O_C)\otimes T_{\rho(u)}S=0$. Thus the virtual class of the associated bundle is its ordinary fundamental class.

The relative complex dimension of $\M_{0,3}(E,\f_E)$ over $S$ is
\[
  \dim_{\C}\M_{0,3}(\P^{r-1},1)
  =(r-1)-3+r+3=2r-1.
\]
This proves \eqref{eq:fiber-integration-degree} and the vanishing in negative degree.  When the exponents sum to $2r-1$, integration along a fiber gives the ordinary degree-one invariant of projective space. For \eqref{eq:degree-one-projective-count}, impose a general point at the second marking and general linear spaces of codimensions $a$ and $r-a$ at the first and third markings. Lines through the point form $\P^{r-2}$. Meeting the two linear spaces imposes general linear conditions of codimensions $a-1$ and $r-a-1$ on this parameter space. They determine a unique line, counted with multiplicity one.
\end{proof}

The evaluation maps on $\mathcal M_{\f}$ satisfy
\begin{equation}
  \ev_i^*j^*p^*x=\rho^*i^*x,\qquad
  \ev_i^*j^*[E]=-h_i,\qquad
  \ev_i^*j^*e_a(\theta)=-h_i^a\rho^*\theta.
  \label{eq:fiber-evaluation-restrictions}
\end{equation}
Along an exceptional line, the tangent bundle of the projective fiber has first Chern number $r$, the pullback of $TS$ has degree zero, and the normal line $\mathcal O_E(-1)$ has degree $-1$. Consequently,
\begin{equation}
  \langle c_1(TY),\f\rangle=r-1.
  \label{eq:exceptional-line-chern-number}
\end{equation}
By \eqref{eq:gw-operator-degree},
\[
  \deg C^Y_{\f;e_{r-1}(1)}=0,
  \qquad
  \deg C^Y_{\f;[E]}=4-2r.
\]

\begin{prop}[Projection operators]
\label{prop:fiber-operator-t}
Let $T:=C^Y_{\f;e_{r-1}(1)}$. Then the following statements hold.
\begin{enumerate}
\item The operator $T$ has degree zero.
\item For every $x\in H(X)$, we have $T(p^*x)=0$.
\item The operator $T$ preserves the decomposition \eqref{eq:blowup-cohomology-splitting}. On the exceptional summand, $T$ fixes $e_1H(S)$ pointwise and is right $H(S)$-linear. Explicitly, for $\theta\in H(S)$ and $1\le a\le r-1$,
\begin{equation}\label{eq:Tofe1}
  T(e_1(\theta))=e_1(\theta),
\end{equation}
\begin{equation}
  T(e_a(\theta))=T(e_a(1))\cdot\theta.
  \label{eq:blowup-fiber-base-linearity}
\end{equation}
More precisely, there are classes $\kappa_{ab}\in H^{2(a-b)}(S;\Q)$ such that
\begin{equation}
  T(e_a(\theta))
  =e_a(\theta)+
      \sum_{b<a}e_b(\kappa_{ab}\smile\theta)
  \qquad(1\le a\le r-1).
  \label{eq:blowup-fiber-triangularity}
\end{equation}
\item The operators
\begin{equation}
  P=(\operatorname{id}-T)^{r-1},
  \qquad P^c=\operatorname{id}-P
  \label{eq:blowup-exact-projections}
\end{equation}
are the projections onto $\mathcal A$ and $\mathcal V$, respectively, for the decomposition \eqref{eq:blowup-cohomology-splitting}.  Both preserve every GW-ideal of $H(Y)$.
\end{enumerate}
\end{prop}

\begin{proof}
The preceding degree calculation proves (i). For (ii), let $x\in H(X)$. Pairing $T(p^*x)$ with the two types of classes in \eqref{eq:blowup-cohomology-splitting} and using \eqref{eq:fiber-evaluation-restrictions}, we obtain
\begin{align*}
  \eta_Y(T(p^*x),p^*y)
    &=-\int_S i^*x\smile i^*y\smile
                    \rho_*(h_2^{r-1})=0,\\
  \eta_Y(T(p^*x),e_b(\beta))
    &=\int_S i^*x\smile\beta\smile
                    \rho_*(h_2^{r-1}h_3^b)=0.
\end{align*}
Here $1\le b\le r-1$, so both sums of fiber exponents are strictly less than $2r-1$.  These classes span $H(Y)$, so nondegeneracy of $\eta_Y$ gives $T(p^*x)=0$.

For (iii), observe that the auxiliary insertion $e_{r-1}(1)$ is even. Thus the transpose identity \eqref{eq:gw-transpose} gives
\[
  \eta_Y(T(e_a(\theta)),p^*x)
  =\eta_Y(e_a(\theta),T(p^*x))=0.
\]
Since $\mathcal V=\mathcal A^\perp$, we have $T(\mathcal V)\subseteq\mathcal V$.  Together with the vanishing on $\mathcal A$, this shows that $T$ preserves the splitting.

For an input $e_1(\theta)$, the pairings with exceptional classes are
\[
  \eta_Y(T(e_1(\theta)),e_b(\beta))
  =-\int_S\theta\smile\beta\smile
       \rho_*(h_1h_2^{r-1}h_3^b).
\]
Lemma~\ref{lem:exceptional-fiber-moduli} shows that the pairing vanishes for $b<r-1$ and equals $-\eta_S(\theta,\beta)$ for $b=r-1$.  By \eqref{eq:blowup-antidiagonal-pairing}, these are exactly the pairings of $e_1(\theta)$. Nondegeneracy on $\mathcal V$ proves \eqref{eq:Tofe1}.

For general $a$, keeping the base classes in their indicated order in the evaluation formulas gives
\begin{align*}
  \eta_Y(T(e_a(\theta)),e_c(\beta))
  &=-\int_{\mathcal M_{\f}}
       h_1^a h_2^{r-1}h_3^c\smile
                     \rho^*(\theta\smile\beta)\\
  &=\eta_Y(T(e_a(1)),e_c(\theta\smile\beta)).
\end{align*}
By \eqref{eq:blowup-exceptional-pairings} and the definition of the right $H(S)$-action,
\[
  \eta_Y(z\cdot\theta,e_c(\beta))
  =\eta_Y(z,e_c(\theta\smile\beta))
  \qquad(z\in\mathcal V).
\]
Taking $z=T(e_a(1))$ and using nondegeneracy proves \eqref{eq:blowup-fiber-base-linearity}.

Since $T$ preserves $\mathcal V$ and has degree zero, we can write
\[
  T(e_a(1))=
     \sum_{b=1}^{r-1}e_b(\kappa_{ab}),
  \qquad
  \kappa_{ab}\in H^{2(a-b)}(S;\Q).
\]
In particular, $\kappa_{ab}=0$ for $b>a$, and $\kappa_{aa}\in H^0(S;\Q)=\Q\,1_S$. Pairing with $e_{r-a}(\beta)$ eliminates every term with $b<a$, giving
\[
  \eta_Y(T(e_a(1)),e_{r-a}(\beta))
  =-\int_S\kappa_{aa}\smile\beta.
\]
The definition of $T$ and the degree-one projective count also give
\begin{align*}
  \eta_Y(T(e_a(1)),e_{r-a}(\beta))
  &=-\int_S\beta\smile
         \rho_*(h_1^a h_2^{r-1}h_3^{r-a})\\
  &=-\int_S\beta.
\end{align*}
Choose $\beta$ with $\int_S\beta=1$.  We obtain $\kappa_{aa}=1_S$.  The right $H(S)$-linearity then proves \eqref{eq:blowup-fiber-triangularity}.

For (iv), observe that on $\mathcal V$ the operator $T-\operatorname{id}$ strictly lowers the exceptional index. Since the available indices are $1,\ldots,r-1$,
\[
  (T-\operatorname{id})^{r-1}|_{\mathcal V}=0.
\]
Since $T$ vanishes on $\mathcal A$, it follows that $P$ restricts to the identity on $\mathcal A$ and vanishes on $\mathcal V$. Its complement $P^c$ therefore projects onto $\mathcal V$. Every GW-ideal is stable under $T$ and hence under both polynomials in $T$.
\end{proof}

\begin{prop}
\label{prop:fiber-operator-l}
Let $L:=C^Y_{\f;[E]}$. This operator has degree $4-2r$ and satisfies
\begin{equation}
  L(p^*x)=0
  \qquad(x\in H(X)).
  \label{eq:fiber-l-kills-ambient}
\end{equation}
For $\theta\in H(S)$ and $1\le a\le r-1$,
\begin{equation}
  L(e_a(\theta))=
  \begin{cases}
    e_1(\theta),&a=r-1,\\
    0,&a<r-1.
  \end{cases}
  \label{eq:fiber-operator-lowering}
\end{equation}
\end{prop}

\begin{proof}
The degree follows from \eqref{eq:exceptional-line-chern-number} and \eqref{eq:gw-operator-degree}. Pairing $L(p^*x)$ with ambient and exceptional classes gives
\begin{align*}
  \eta_Y(L(p^*x),p^*y)
    &=-\int_S i^*x\smile i^*y\smile\rho_*(h_2)=0,\\
  \eta_Y(L(p^*x),e_b(\beta))
    &=\int_S i^*x\smile\beta\smile
                     \rho_*(h_2h_3^b)=0.
\end{align*}
For $1\le b\le r-1$, each sum of fiber exponents is strictly less than $2r-1$.  Nondegeneracy proves \eqref{eq:fiber-l-kills-ambient}. Since $[E]$ is even, \eqref{eq:gw-transpose} gives
\[
  \eta_Y(L(e_a(\theta)),p^*y)
  =\eta_Y(e_a(\theta),L(p^*y))=0.
\]
Thus $L(e_a(\theta))$ belongs to $\mathcal V$.

For $1\le a,b\le r-1$, pairing with an exceptional class gives
\[
  \eta_Y(L(e_a(\theta)),e_b(\beta))
  =-\int_S\theta\smile\beta\smile
                    \rho_*(h_1^a h_2h_3^b).
\]
The exponent sum $a+1+b$ is at most $2r-1$, with equality exactly when $a=b=r-1$.  In that case the fiber integral equals one by \eqref{eq:degree-one-projective-count} and symmetry of the even projective-space insertions. Thus all these pairings vanish for $a<r-1$. When $a=r-1$, they agree with the corresponding pairings of $e_1(\theta)$ by \eqref{eq:blowup-antidiagonal-pairing}. Nondegeneracy on $\mathcal V$ proves \eqref{eq:fiber-operator-lowering}.
\end{proof}

Multiplication by the negative of the exceptional divisor class defines the degree-two operator
\begin{equation}
  R:=-[E]\smile(-),
  \qquad\deg R=2.
  \label{eq:exceptional-fiber-operator-r}
\end{equation}

\begin{lemma}
\label{lem:fiber-operator-r}
For $\theta\in H(S)$ and $1\le a<r-1$,
\begin{equation}
  R(e_a(\theta))=e_{a+1}(\theta).
  \label{eq:fiber-operator-raising}
\end{equation}
With the convention \eqref{eq:blowup-exceptional-classes}, this identity holds for every $a\ge1$. When $a=r-1$, formula \eqref{eq:blowup-highest-power-reduction} expresses the result in the direct-sum decomposition.
\end{lemma}

\begin{proof}
By the projection formula and $j^*[E]=-h$,
\[
  -[E]\smile e_a(\theta)
  =j_*\!\left(h^a\smile q^*\theta\right)
  =e_{a+1}(\theta).
\]
This proves the assertion for every $a\ge1$.
\end{proof}

\subsection{Decomposition of GW-ideals}
\label{sec:blowup-ideal-decomposition}

The exceptional fiber operators $T$ and $L$ preserve every GW-ideal $I\subseteq H(Y)$ by definition. Multiplication by $-[E]$, denoted by $R$, also preserves $I$ because $I$ is a graded cup-ideal. We use these three operators to recover the components of $I$ in the cohomology decomposition \eqref{eq:blowup-cohomology-splitting}.

\begin{theorem}[Decomposition of a GW-ideal on a blowup]
\label{thm:blowup-ideal-decomposition}
Every GW-ideal $I\subseteq H(Y)$ has a unique decomposition
\begin{equation}
  I=p^*J\oplus\bigoplus_{a=1}^{r-1}e_aK,
  \label{eq:blowup-ideal-decomposition}
\end{equation}
where $J\subseteq H(X)$ and $K\subseteq H(S)$ are graded cup-ideals. They are determined by the formulas
\begin{equation}
  J=p_*I=\{x\in H(X)\mid p^*x\in I\},
  \qquad
  K=\{\theta\in H(S)\mid e_1(\theta)\in I\}.
  \label{eq:blowup-coefficient-ideals}
\end{equation}
Moreover, they satisfy
\begin{equation}
  i^*J\subseteq K,
  \qquad i_*K\subseteq J.
  \label{eq:blowup-ideal-compatibility}
\end{equation}
In particular, the same ideal $K$ occurs in all $r-1$ exceptional summands.
\end{theorem}

\begin{proof}
Set $J=p_*I$ and $K=\{\theta\in H(S)\mid e_1(\theta)\in I\}$. Write an arbitrary element of $I$ as
\[
  v=p^*x+\sum_{a=1}^{r-1}e_a(\theta_a).
\]
Both projections $P$ and $P^c$ preserve $I$, so
\[
  p^*x=Pv\in I,
  \qquad
  w=P^cv=\sum_{a=1}^{r-1}e_a(\theta_a)\in I.
\]
The pushforward formulas give $p_*v=x$. Thus every element of $J=p_*I$ has its pullback in $I$. Conversely, $p^*x\in I$ implies $x=p_*p^*x\in p_*I$. This proves both descriptions of $J$ in \eqref{eq:blowup-coefficient-ideals}.

We recover the exceptional coefficients of $w$ in descending order. By \eqref{eq:fiber-operator-lowering},
\[
  L(w)=e_1(\theta_{r-1})\in I,
\]
so $\theta_{r-1}\in K$. Repeated use of \eqref{eq:fiber-operator-raising} gives
\[
  e_{r-1}(\theta_{r-1}) =R^{r-2}e_1(\theta_{r-1})\in I.
\]
Subtract this term and write
\[
  w_1=w-e_{r-1}(\theta_{r-1})     =\sum_{a=1}^{r-2}e_a(\theta_a)\in I.
\]
If $r\ge3$, then
\[
  LR(w_1)=e_1(\theta_{r-2})\in I,
\]
so $\theta_{r-2}\in K$, and the corresponding term $e_{r-2}(\theta_{r-2})$ can also be subtracted inside $I$. More generally, suppose that the remaining sum has largest exceptional index $a$. Applying $R^{r-1-a}$ moves that term to exceptional index $r-1$ and every lower term to an index less than $r-1$. Applying $L$ therefore gives exactly $e_1(\theta_a)$. Every intermediate index is at most $r-1$, so the raising formula applies at each step without invoking any reduction of higher exceptional powers. Induction proves $\theta_a\in K$ for all $1\le a\le r-1$. When $r=2$, there is just one exceptional coefficient, and the first application of $L$ completes the argument.

Conversely, for $\theta\in K$ the defining inclusion $e_1(\theta)\in I$ and stability under $R$ give
\[
  e_a(\theta)=R^{a-1}e_1(\theta)\in I \qquad(1\le a\le r-1).
\]
We have already proved $p^*J\subseteq I$. Consequently both inclusions in \eqref{eq:blowup-ideal-decomposition} hold. The direct-sum decomposition \eqref{eq:blowup-cohomology-splitting} and the recovery formulas imply uniqueness.

Since $I$ is graded, $p_*$ has degree zero, and $e_1$ raises degree by two, $J$ and $K$ are graded subspaces. To prove the cup-ideal property for $J$, let $x\in J$ and $y\in H(X)$. Since $I$ is a cup-ideal,
\[
  p^*(x\smile y)=p^*x\smile p^*y\in I.
\]
The recovery formula for $J$ therefore gives $x\smile y\in J$.

To prove that $K$ is a cup-ideal, we claim that the fiber operators satisfy
\begin{equation}
  C^Y_{\f;e_{r-1}(\mu)}\bigl(e_1(\theta)\bigr)
  =e_1(\theta\smile\mu)
  \qquad(\theta,\mu\in H(S)).
  \label{eq:fiber-operator-base-multiplication}
\end{equation}
We verify the identity by pairing with both parts of \eqref{eq:blowup-cohomology-splitting}. Pairings of the left-hand side with ambient classes vanish by \eqref{eq:fiber-integration-degree}, since the sum of the fiber exponents is $r<2r-1$. For an exceptional test class $e_b(\beta)$, the pairing is
\[
  -\int_S\theta\smile\mu\smile\beta\smile
       \rho_*(h_1h_2^{r-1}h_3^b).
\]
For $b<r-1$ the fiber exponent sum is less than $2r-1$, so the integral is zero. For $b=r-1$, the degree-one projective-space calculation \eqref{eq:degree-one-projective-count} gives
\[
  \rho_*(h_1h_2^{r-1}h_3^{r-1})=1_S,
\]
and hence the pairing is $-\eta_S(\theta\smile\mu,\beta)$. By \eqref{eq:blowup-ambient-pairings} and \eqref{eq:blowup-antidiagonal-pairing}, these are precisely the pairings of $e_1(\theta\smile\mu)$. Nondegeneracy proves \eqref{eq:fiber-operator-base-multiplication}. The order $\theta,\mu,\beta$ agrees with the order of the marked insertions, so the calculation also applies when some of these classes have odd degree. If $\theta\in K$, GW-stability puts the left-hand side of \eqref{eq:fiber-operator-base-multiplication} in $I$. Therefore $\theta\smile\mu\in K$ for every $\mu\in H(S)$, proving that $K$ is a cup-ideal.

Finally, for $x\in J$ the projection formula gives
\[
  e_1(i^*x)=[E]\smile p^*x\in I,
\]
so $i^*x\in K$. For $\theta\in K$, the decomposition already gives $e_{r-1}(\theta)\in I$, and the classical product formula gives
\[
  e_r(\theta)=-[E]\smile e_{r-1}(\theta)\in I.
\]
Pushing forward yields $i_*\theta=p_*e_r(\theta)\in J$. These are the two compatibility conditions in \eqref{eq:blowup-ideal-compatibility}.
\end{proof}

By \eqref{eq:blowup-ideal-decomposition} and \eqref{eq:blowup-coefficient-ideals}, the correspondence $I\longleftrightarrow (J,K)$ preserves the inclusion partial order.

\begin{definition}
In the decomposition \eqref{eq:blowup-ideal-decomposition}, we call $J$ the \textbf{ambient ideal} (or \textbf{$X$-component ideal}) of $I$ and $K$ the \textbf{center ideal} (or \textbf{$S$-component ideal}) of $I$.
\end{definition}

The following consequence of the decomposition will be used in the two stability proofs. The maps in the lemma arise at the two ends of an orbit edge joining the exceptional divisor to the fixed copy of $S$.

\begin{lemma}[Edge transfers]
\label{lem:forward-edge-transfer}
Let $I$ be a GW-ideal of $H(Y)$, with ambient ideal $J$ and center ideal $K$. For $g\in H(E)$, set
\[
 A_g(u)=j_*(g\smile q^*u),\qquad
 B_g(v)=q_*(g\smile j^*v)
\]
for $u\in H(S)$ and $v\in H(Y)$. Then
\[
 \begin{aligned}
  A_g(K)&\subseteq I,           & B_g(I)&\subseteq K,\\
  A_g(K^\perp)&\subseteq I^\perp, & B_g(I^\perp)&\subseteq K^\perp .
 \end{aligned}
\]
The same inclusions hold after extension of scalars to $\Q(t)$.
\end{lemma}

\begin{proof}
Write $g=\sum_{b=0}^{r-1}h^b q^*g_b$ by the projective bundle formula. For $u\in K$, each $g_b\smile u$ belongs to $K$. Since $e_1(K)\subseteq I$ and $R$ preserves $I$,
\[
  A_g(u)=\sum_{b=0}^{r-1}e_{b+1}(g_b\smile u)\in I.
\]
This includes the term with $b=r-1$, since $e_r=R^{r-1}e_1$. In the other direction, \eqref{eq:blowup-restrictions} and $i^*J\subseteq K$ give $j^*I\subseteq H(E)\smile q^*K$. The projection formula for $q$ and the cup-ideal property of $K$ then give $B_g(I)\subseteq K$.

For homogeneous $g,u,v$, the projection formulas for $j$ and $q$ give the adjunction identity
\[
   \eta_Y(A_g(u),v)=(-1)^{|g||u|}\eta_S(u,B_g(v)).
\]
Pairing with $I$ or $K$ yields the two orthogonal inclusions. Linearity gives the assertion for general $g$ and for coefficients in $\Q(t)$.
\end{proof}

This Lemma is a key in the computation of contributions of graph with edges in virtual localization in the proof of Theorem \ref{thm:K-stable}, Theorem \ref{thm:J-stable} and Theorem \ref{thm:converse-main} in this section and Theorem \ref{thm:projective-stability} in next section.

\subsection{Stability of the center ideal}\label{sec:5.2}

Let $I\subseteq H(Y)$ be a GW-ideal, and let $J\subseteq H(X)$ and $K\subseteq H(S)$ be its ambient and center ideals. The decomposition theorem identifies both components as graded cup-ideals. We now determine which GW-operators preserve them. For $K$, the operators are sums of GW-operators of $S$ over effective classes with prescribed pushforward to $X$ and prescribed normal Chern degree. The next subsection treats the ordinary GW-operators of $X$ acting on $J$.

Define the additive map
\begin{equation}\label{eq:label}
 \lambda\co\Eff(S)\rto\Eff(X)\times\Z,
 \qquad
 \lambda(B)=\bigl(i_*B,\langle c_1(N),B\rangle\bigr).
\end{equation}
We call each pair $(A,c)$ in the image of $\lambda$ an
\textbf{$S|X$-label}.

\begin{defn}\label{def:partial-order-on-labels}
For two $S|X$-labels $(A,c)$ and $(A',c')$, write $(A,c)\prec(A',c')$ if one of the following conditions holds:
\begin{enumerate}
 \item $A'-A\in\Eff(X)$ is a nonzero effective class of $X$.
 \item $A'=A$ and $c<c'$.
\end{enumerate}
\end{defn}
This is a strict partial order over the set of $S|X$-labels.

Recall that, a partially order set is called {\bf well-founded}  \cite[p.~25]{Jech2003} if every nonempty subset has a minimal element, and {\bf lower-bounded} \cite[p.~256]{Hu-Li-Ruan2008} if for a given element there are only finite many elements are strictly lower than it. Obviously, a lower-bounded partially order set is well-founded.

\begin{lemma}\label{lem:finite-lower-center-labels}
With the partial order in Definition \ref{def:partial-order-on-labels}, the set of $S|X$-labels is lower-bounded, and the least label is $(0,0)$.
\end{lemma}
\begin{proof}
Choose an integral cohomology class $H$ represented by a closed form taming the fixed almost complex structure on $X$, by rational approximation and scaling. Write $H(A)=\langle H,A\rangle$. If $\lambda(B')=(A',c')\prec(A,c)$, then $\langle i^*H,B'\rangle=H(A')\le H(A)$. The absolute value of the integral of any fixed two-form over a pseudoholomorphic sphere is bounded by a constant times its area. The same bound holds for sums of effective classes. Applying this bound to representatives of a basis of $H^2(S;\R)$ bounds the coordinates of all such $B'$ in $H_2(S;\R)$. Since the integral classes modulo torsion form a lattice and the torsion subgroup of $H_2(S;\Z)$ is finite, only finitely many $B'$ occur. Their labels therefore form a finite set. The same argument shows that each label has only finitely many effective classes in its fiber.

If $i_*B=0$, then $\langle i^*H,B\rangle=0$, so $B=0$ for an effective class $B$. Every other label has nonzero effective projected class. Thus $(0,0)$ is the least label.
\end{proof}

For an $S|X$-label $(A,c)$ and primary insertions $\gamma_1,\ldots,\gamma_k\in H(S)$, define the primary $S|X$-GW invariant by
\begin{equation}
 \langle\gamma_1,\ldots,\gamma_k\rangle^S_{0,(A,c)}
 =\sum_{\lambda(B)=(A,c)}\langle\gamma_1,\ldots,\gamma_k\rangle^S_{0,B}.
\end{equation}
For a list $\underline\theta$ of auxiliary insertions, the corresponding $S|X$-GW operator is
\begin{equation}\label{eq:center-averaged-operator}
 C^{S|X}_{(A,c);\underline\theta}
 :=\sum_{\lambda(B)=(A,c)}C^S_{B;\underline\theta}.
\end{equation}

\begin{defn}\label{def:class-averaged GW-stability}
A graded cup-ideal $K\subseteq H(S)$ is \textbf{$(A,c)$-stable} if every operator $C^{S|X}_{(A,c);\underline\theta}$ preserves $K$. Equivalently, for every stable primary datum and every choice of auxiliary insertions,
\[
  \langle a,\underline\theta,b\rangle^S_{0,(A,c)}=0
 \qquad(a\in K,\ b\in K^\perp).
\]
We call this the \textbf{mixed $(A,c)$-primary vanishing property}. We call $K$ a \textbf{$\operatorname{\bf GW}_{S|X}$-stable ideal} or simply a \textbf{$\operatorname{\bf GW}_{S|X}$-ideal} if it is $(A,c)$-stable for every $S|X$-label. Equivalently, $K$ satisfies the mixed $S|X$-primary vanishing property for every $S|X$-label.
\end{defn}

\begin{remark}[Separating curve classes on the center]\label{rem:center}
Let $K$ be a $\operatorname{GW}_{S|X}$-ideal and fix a nonzero label $\lambda_0$. By Lemma~\ref{lem:finite-lower-center-labels}, only finitely many effective classes $B$ have label $\lambda_0$. Let $\beta_1,\ldots,\beta_t$ be their distinct images in $H_2(S;\Q)$. For each $j<k$, consider the linear functional
\[
  \ell_{jk}\co H^2(S;\Q)\rto\Q,\qquad
  D\mapsto\langle D,\beta_j-\beta_k\rangle .
\]
Since $\beta_j-\beta_k\ne0$ and the rational cohomology--homology pairing is nondegenerate, $\ell_{jk}$ is nonzero. Its kernel is therefore a proper hyperplane in $H^2(S;\Q)$, consisting precisely of the classes $D$ for which $\langle D,\beta_j\rangle=\langle D,\beta_k\rangle$. There are only finitely many such pairs, and a vector space over the infinite field $\Q$ cannot be covered by finitely many proper hyperplanes. We may thus choose a single $D$ outside all these kernels, so that the numbers $d_j=\langle D,\beta_j\rangle$ are pairwise distinct. For $a\in K$, $b\in K^\perp$, and fixed auxiliary primary insertions $\underline\theta$, set
\[
 I_j=\sum_{\substack{\lambda(B)=\lambda_0\\ B\otimes 1=\beta_j}}
          \langle a,\underline\theta,b\rangle^S_{0,B}.
\]
Since $K$ is $\operatorname{GW}_{S|X}$-stable, adding $m$ copies of $D$ to the auxiliary insertions and applying the divisor axiom gives $\sum_{j=1}^t d_j^m I_j=0$ for $m=0,\ldots,t-1$. The Vandermonde matrix is invertible, so $I_j=0$ for each $j$. The zero label contains only $B=0$, for which stability follows from the cup-ideal property.

Two integral classes with the same label and the same rational image differ by a torsion class in $\ker i_*$. Thus, if $i_*\co H_2(S;\Z)\rto H_2(X;\Z)$ is injective on the torsion subgroup of $H_2(S;\Z)$, then $\operatorname{GW}_{S|X}$-stability is equivalent to ordinary GW-stability on $S$. In particular, this holds whenever $H_2(S;\Z)$ is torsion-free. The compatibility conditions $i^*J\subseteq K$ and $i_*K\subseteq J$ still depend on the embedding.

Even in the presence of torsion, grouping the summands by $\beta_j$ makes the genus-zero index rank $\operatorname{rk}_{\C}G+\langle c_1(G),B\rangle$ constant in each group for every complex bundle $G\rto S$, as needed for the twists in Lemma~\ref{lem:center-lower-twists}.
\end{remark}

The main result in this subsection is the following $\operatorname{GW}_{S|X}$-stability of the center ideal of a GW-ideal of $H(Y)$.
\begin{theorem}[Stability of the center ideal]\label{thm:K-stable}
The center ideal $K$ of a GW-ideal $I$ of $H(Y)$ is a $\operatorname{GW}_{S|X}$-ideal.
\end{theorem}

We prove this theorem by induction over the partially order set of all $S|X$-labels. The initial step concerns the least label $(0,0)$. This label corresponds to degree-zero GW-stability of $K$, which follows from the cup-ideal property of $K$. Then Theorem \ref{thm:K-stable} follows from the following proposition on the induction step. Throughout this subsection $m$ denotes the total number of markings, with $\theta_1=a$ and $\theta_m=b$.

\begin{proposition}[Induction step for stability]
\label{prop:center-label-induction}
Let $K$ be the center ideal of a GW-ideal $I\subseteq H(Y)$. Fix a nonzero $S|X$-label $(A,c)$ and suppose that $K$ is $(A',c')$-stable for every $(A',c')\prec(A,c)$. Then $K$ is $(A,c)$-stable. In other words, for all $a\in K$, $b\in K^\perp$ and all auxiliary insertions $\theta_2,\ldots,\theta_{m-1}\in H(S)$,
\begin{equation}\label{eq:vanishing-for-K-be-stable}
 \langle a,\theta_2,\ldots,\theta_{m-1},b\rangle^S_{0,(A,c)}=0 .
\end{equation}
\end{proposition}

Localization introduces descendants and inverse Euler classes at the fixed vertices. We record the corresponding consequence of the induction hypothesis.

\begin{lemma}[Mixed $S|X$-vanishing]\label{lem:center-lower-twists}
Let $\Lambda$ be a downward-closed set of $S|X$-labels. Thus, if $(A,c)\in\Lambda$ and $(A',c')\prec(A,c)$, then $(A',c')\in\Lambda$. Suppose that $K$ satisfies the mixed $(A,c)$-primary vanishing property for every $(A,c)\in\Lambda$. Then mixed vanishing holds at every such label for descendant invariants and for twisted descendant invariants.
\end{lemma}
\begin{proof}
Apply the proofs of Theorems~\ref{coro:gw-all-descendant-vanishing} and~\ref{lem:twisted-mixed-vanishing} after summing over the effective classes with each prescribed label. Additivity of $\lambda$ and downward closure of $\Lambda$ ensure that the labels arising from effective splittings remain in $\Lambda$. For the inverse Euler twists used below, the two index ranks are constant on each label fiber, so their scalar factors in \eqref{eq:inverse-euler} can be taken outside the sum.
\end{proof}

In the rest of this subsection, we prove Proposition~\ref{prop:center-label-induction} by applying virtual localization to an equivariant invariant on a master space. We first specify its effective class and insertions, then identify the contributions of the fixed loci.

\subsubsection{The master space and the equivariant invariant}
\label{sec:center-master-integral}

We use a modification of the master space of \cite{Chen-Du2023-Compositio}. Let $L\rto X$ be a complex line bundle. On $Z_L=\P_X(\mc O_X\oplus L)$, the circle acts with weight $+1$ on $L$ and trivially on $\mc O_X$. We use $T$ for the acting torus and $t\in H^2(BT;\Q)$ for the generator corresponding to weight $+1$. The section $X_\infty=\P_X(\mc O_X)$ has normal bundle $L$, and $X_0=\P_X(L)$ denotes the other section. Blow up $Z_L$ along the copy of $S$ in $X_\infty$ and denote the resulting space by $W_L$. Write $\rho_L\co W_L\rto X$ for the projection. The exceptional divisor, its projection, and its inclusion are
\[
 \pi_D\co D_L=\P_S(N\oplus L_S)\rto S,\qquad
 k_D\co D_L\rto W_L,\qquad L_S=i^*L .
\]
The proper transform of $X_\infty$ is $Y=\Bl_S X$. The fixed components in $D_L$ are $\P_S(N)=E\subseteq Y$ and $S_*=\P_S(L_S)$. Thus
\[
 W_L^T=X_0\sqcup Y\sqcup S_* .
\]
Write $\iota_0$, $\iota_Y$ and $s$ for the inclusions of $X_0$, $Y$ and $S_*\cong S$ in $W_L$, respectively.

Fix a compatible almost complex structure on $X$ adapted to $S$. Choose invariant tame almost complex structures for the bundle and blowup constructions so that $\rho_L$, the blowdown $p=\rho_L|_Y$, and $\pi_D$ are pseudoholomorphic. We use the symplectic bundle and blowup constructions of \cite{McDuff-Salamon1998,Chen-Du2023-Compositio}. In particular, projections of effective classes are effective.

The fixed targets carry the GW-theories of $X$, $Y$, and $S$ used above. To see this for each choice of $L$, let $\pi_Z\co Z_L\rto X$ be the projection and use a Hamiltonian coupling form in the class $R\pi_Z^*[\omega]+\kappa c_1(\cO_{Z_L}(1))$, with $\kappa>0$ and $R$ sufficiently large. Blow up equivariantly with size $0<\delta<\kappa$ sufficiently small. The restrictions to $X_0$, $Y$, and $S_*$ have classes
\[
 R[\omega]-\kappa c_1(L),\qquad
 Rp^*[\omega]-\delta[E],\qquad
 R[i^*\omega]-\delta c_1(L_S),
\]
respectively. After rescaling by $1/R$, the forms on $X_0$ and $S_*$ can be joined to the original forms through forms taming the chosen almost complex structures. On $Y$ one varies the admissible blowup size from $\delta/R$ to the chosen size. Deformation invariance therefore identifies the three fixed-target theories with the ones in the statement.

The projective bundle and blowup formulas give the integral homology decomposition
\[
 H_2(W_L;\Z)\cong H_2(Z_L;\Z)\oplus\Z f
 \cong (\iota_0)_*H_2(X;\Z)\oplus\Z F\oplus\Z f ,
\]
where $F$ is the class of a ruling fiber over $X\setminus S$ and $f$ is the class of a line in a fiber of $D_L\rto S$. Consider the map
\[
 \begin{aligned}
 \Phi_L\co H_2(W_L;\Z)&\rto H_2(X;\Z)\oplus\Z^2,\\
 \gamma&\mapsto
 \bigl((\rho_L)_*\gamma,[X_0]\cdot\gamma,[D_L]\cdot\gamma\bigr).
 \end{aligned}
\]
Direct intersection with the two divisors gives
\[
 \Phi_L\bigl((\iota_0)_*A+uF+vf\bigr)
 =\bigl(A,u-\langle c_1(L),A\rangle,-v\bigr).
\]
In particular, $\Phi_L$ is an isomorphism. Set $\ell=\langle c_1(L),A\rangle$. Since $S_*$ is disjoint from $X_0$ and $\cO_{W_L}(D_L)|_{S_*}=L_S$, if $i_*B=A$, then $\Phi_L(s_*B)=(A,0,\ell)$, and the class
\begin{equation}\label{eq:center-class-master}
 \beta_A:=s_*B=(\iota_0)_*A+\ell(F-f)
\end{equation}
depends only on $A$.

Fix the nonzero label $(A,c)$ of Proposition~\ref{prop:center-label-induction}. Set
\begin{equation}
 \M_{0,m}(S,(A,c)):=
 \bigsqcup_{\lambda(B)=(A,c)}\M_{0,m}(S,B).
\end{equation}
All components have the same virtual dimension. By multilinearity we may take all insertions to be homogeneous. By dimension constraint, it suffices to treat the case in which their total complex degree $\mathcal D=\tfrac12\sum_{i=1}^m\deg\theta_i$ equals
\[
 \vdimc\M_{0,m}(S,(A,c)) =\langle c_1(TX),A\rangle+\dimc S-3+m-c.
\]

Choose $L$ with $c_1(L)=-kH$. Since $H(A)>0$ and $r\ge2$, we may take $k$ large enough that
\begin{equation}\label{eq:L-for-delta-S>m}
 \delta_S:=r+1+c-(r-1)\ell>m .
\end{equation}
The normal bundle of $S_*$ in $W_L$ is $(N\otimes L_S^\vee)_{-1}\oplus(L_S)_{+1}$, with subscripts indicating the weights. Its genus-zero index has rank $\delta_S$ in every class $B$ of label $(A,c)$. Thus $\vdimc\M_{0,m}(W_L,\beta_A)=\mathcal D+\delta_S$. For each insertion $\theta\in H(S)$ use the equivariant class
\[
 \Theta_L^S(\theta):=(k_D)_*^T\pi_D^*\theta .
\]

\begin{lemma}\label{lem:invariant-I-A-L}
The equivariant GW-invariant
\begin{equation}\label{eq:invariant-I-A-L}
 \mc I_{A,L}:=
 \left\langle
 \Theta_L^S(a),\Theta_L^S(\theta_2),\ldots,
 \Theta_L^S(\theta_{m-1}),\Theta_L^S(b)
 \right\rangle^{W_L,T}_{0,\beta_A}
\end{equation}
vanishes.
\end{lemma}
\begin{proof}
The equivariant Gysin map for $k_D$ increases complex degree by one, so the lifted insertions have total complex degree $\mathcal D+m$. By~\eqref{eq:L-for-delta-S>m}, this is smaller than $\mathcal D+\delta_S$. The equivariant pushforward to a point therefore vanishes.
\end{proof}

Write $\M_L=\M_{0,m}(W_L,\beta_A)$. We next compute \eqref{eq:invariant-I-A-L} by virtual localization on $\M_L$.

\subsubsection{Fixed loci of \texorpdfstring{$\M_L$}{M(L)}}
\label{sec:center-fixed-loci-ML}

We describe the fixed stable maps in $\M_L$ following \cite[\S2.3]{Chen-Du2023-Compositio}. Three types of orbit closures join distinct components of $W_L^T$. Over $x\in X\setminus S$, the ruling fiber joins $X_0$ to $Y$. Over $x\in S$, its strict transform joins $X_0$ to $S_*$. The remaining orbit closures are the lines
\[
 \P(\xi\oplus L_x)\subseteq\P(N_x\oplus L_x)=(D_L)_x,
 \qquad [\xi]\in\P(N_x).
\]
Such a line joins $\P(L_x)\in S_*$ to $[\xi]\in E\subseteq Y$.

Let $u\co(C,x_1,\ldots,x_m)\rto W_L$ represent a fixed stable map. Each irreducible component of $C$ either maps to $X_0$, $Y$ or $S_*$, or covers one of the orbit closures. For a cover of an orbit closure, the projection to $X$ is constant, and the map on this component is a positive-degree cover totally ramified over the two fixed endpoints. Its markings and attaching points lie over these endpoints. The choice of $L$ above excludes all orbit covers meeting $X_0$.

\begin{lemma}\label{lem:full}
Every fixed stable map in $\M_L$ has image in $Y\cup D_L$. If a connected fixed subcurve mapping to $S_*$ has class $B'\in H_2(S;\Z)$ with $H(i_*B')=H(A)$, the entire image lies in $S_*$.
\end{lemma}
\begin{proof}
Since $\beta_A=s_*B$, we have $[X_0]\cdot\beta_A=0$. A component in $X_0$ of class $A_v$ contributes $-\langle c_1(L),A_v\rangle=kH(A_v)\ge0$ to this intersection. A cover of an orbit line meeting $X_0$ contributes its positive covering degree. All other components are disjoint from $X_0$. Thus no nonconstant component lies in $X_0$ and no orbit cover meets it. Connectedness and $H(A)>0$ also exclude constant components in $X_0$. The remaining curves lie in $Y\cup D_L$.

For the second assertion, a center subcurve of full projected energy leaves zero $H$-area for the projections of all remaining components. These projections are therefore constant, so $i_*B'=A$ and the calculation of $\Phi_L$ gives $s_*B'=\beta_A$. Every additional nonconstant component would have positive $W_L$-area, while the sum of their remaining classes is zero. All further components are thus constant, and connectedness forces their images to lie in $S_*$.
\end{proof}

We next associate a {\bf decorated tree} $\Gamma$ to a fixed stable map $[u]$ as follows. The vertices are the connected components of $u^{-1}(Y\sqcup S_*)$. Denote their two sets by $\V_Y$ and $\V_*$, and write $\E=\E(\Gamma)$ for the set of edges. Each vertex $v$ carries its fixed target $F_v$ and its set $\T(v)$ of labeled markings. At a vertex in $Y$ we record the effective class $A_v\in H_2(Y;\Z)$. At a vertex in $S_*\cong S$ we record the $S|X$-label $(A_v,c_v)=\lambda(B_v)$ of its effective class $B_v$. The sets $\T(v)$ partition $\{1,\ldots,m\}$. Write $\I(v)$ for the set of incident edges. Each edge $e$ joins one vertex in $\V_Y$ to one in $\V_*$ and carries its covering degree $d_e\ge1$. By Lemma~\ref{lem:full}, every orbit line that occurs has class $f$. At a center vertex, $s_*B_v=\beta_{A_v}$ by \eqref{eq:center-class-master}, so the total-class condition is
\begin{equation}\label{eq:center-fixed-tree-degree}
 \sum_{u\in\V_Y}(\iota_Y)_*A_u+\sum_{v\in\V_*}\beta_{A_v}
       +\sum_{e\in\E}d_e f=\beta_A .
\end{equation}
Every summand has zero intersection with $X_0$. Projection to $X$ and intersection with $D_L$ give the remaining two class conditions,
\[
\begin{aligned}
 \sum_{u\in\V_Y}p_*A_u+\sum_{v\in\V_*}A_v &= A,\\
 \sum_{u\in\V_Y}[E]\cdot A_u
 +\sum_{v\in\V_*}\langle c_1(L),A_v\rangle
 -\sum_{e\in\E}d_e &= \ell .
\end{aligned}
\]
Here $D_L|_Y=E$ and $[D_L]\cdot f=-1$. In every tree with an edge, Lemma~\ref{lem:full} gives $H(A_v)<H(A)$ at each center vertex. The first class condition then shows that $A-A_v$ is nonzero and effective. In particular, $(A_v,c_v)\prec(A,c)$.

A vertex $v$ is stable if $A_v\ne0$ or $|\I(v)|+|\T(v)|\ge3$. Its moduli space is
\[
 \M_v=
 \begin{cases}
    \M_{0,\T(v)\sqcup\I(v)}(Y,A_v),& v\in\V_Y,\\
    \M_{0,\T(v)\sqcup\I(v)}(S,(A_v,c_v)),& v\in\V_*,
 \end{cases}
\]
with each flag in $\I(v)$ labeling the extra marking at an attaching point. An unstable vertex has $A_v=0$ and records a point. The possibilities for $(|\I(v)|,|\T(v)|)$ are $(1,0)$ for a smooth unmarked end, $(1,1)$ for a marked end, and $(2,0)$ for a node joining two covers directly. At such a vertex set $\M_v=F_v$ and take each evaluation map to be the identity.

The fixed locus with a prescribed decorated tree is obtained by matching the following vertex and edge data.
\begin{itemize}
 \item At $u\in\V_Y$, impose incidence with $E$ at each edge flag by forming
 \begin{equation}\label{eq:fixed-Y-incidence}
 \M_u^E=\M_u\times_{Y^{\I(u)}}E^{\I(u)},\qquad
 \ev'_{u,e}=q\circ\operatorname{pr}_e\co\M_u^E\rto S
 \quad(e\in\I(u)).
 \end{equation}
 The maps to $Y^{\I(u)}$ are the flag evaluations and the product of the inclusions $j\co E\rto Y$.
 \item At $v\in\V_*$, retain $\M_v$ and its flag evaluations $\ev_{v,e}\co\M_v\rto S$.
 \item For an edge $e$ of degree $d_e$, let $\mc E_e\rto E$ be the family of degree-$d_e$ covers totally ramified over the two fixed endpoints of the corresponding line. This family is a $\mu_{d_e}$-gerbe over $E$.
\end{itemize}

By the symplectic virtual localization in \cite{Chen-Li2006,Hirschi2025} we have

\begin{prop}[Fixed locus of a decorated tree]\label{prop:fixed-locus-ML}
For a decorated tree $\Gamma$, with at least one edge, satisfying \eqref{eq:center-fixed-tree-degree}, form the fiber product
\begin{equation}\label{eq:center-fixed-label-product}
 \mc P_\Gamma=
  \left(\prod_{u\in\V_Y}\M_u^E\right)
  \mathop{\times}_{S^\E}
  \left(\prod_{v\in\V_*}\M_v\right)
\end{equation}
using $\ev'_{u,e}$ and $\ev_{v,e}$ in the factor indexed by $e$. Recording the point of $E$ on the $Y$-end of each edge gives a map $\mc P_\Gamma\rto E^\E$. The corresponding fixed locus is
\begin{equation}\label{eq:center-fixed-graph-quotient}
 \M_\Gamma\simeq[\mc F_\Gamma/\aut(\Gamma)],\qquad
 \mc F_\Gamma=\mc P_\Gamma\times_{E^\E}
                    \prod_{e\in\E}\mc E_e .
\end{equation}
Here $\aut(\Gamma)$ preserves the vertex targets, the classes on $Y$, the labels on $S_*$, the edge degrees, and every labeled marking. Put $d_\Gamma=\prod_{e\in\E}d_e$. If rational classes $\eta$ on $\M_\Gamma$ and $\bar\eta$ on $\mc P_\Gamma$ have the same pullback to $\mc F_\Gamma$, then
\begin{equation}\label{eq:fixed-graph-degree}
 \int_{[\M_\Gamma]^{\vir}}\eta
 =\frac{1}{|\aut(\Gamma)|\,d_\Gamma}
      \int_{[\mc P_\Gamma]^{\vir}}\bar\eta .
\end{equation}
The virtual class on $\mc P_\Gamma$ uses refined pullback for the incidence conditions in~\eqref{eq:fixed-Y-incidence} and the diagonals in~\eqref{eq:center-fixed-label-product}.
\end{prop}

\begin{proposition}\label{prop:center-pure-targets}
For a tree without edges, the fixed locus is $\M_{0,m}(Y,A_u)$ if its vertex lies in $Y$ and $(\iota_Y)_*A_u=\beta_A$. If its vertex lies in $S_*$ and has label $(A,d)$, the fixed locus is $\M_{0,m}(S,(A,d))$, the disjoint union over the effective classes $B$ with $\lambda(B)=(A,d)$.
\end{proposition}

\subsubsection{Virtual normal bundles and the localization formula}
\label{sec:center-virtual-normal-ML}

Fix a decorated tree from Section~\ref{sec:center-fixed-loci-ML}. We compute the pullback to $\mc F_\Gamma$ of the virtual normal bundle $N^\vir_\Gamma$ of $\M_\Gamma$ in $\M_L$. We use the vertex, edge, and node contributions of \cite[\S2.4.3, Proposition~2.18]{Chen-Du2023-Compositio} for the ordinary orbit lines in $D_L$.

\paragraph{The moving index.}
Write $N_F=N_{F/W_L}$ with its induced $T$-action. For a stable vertex $v$, let $\pi_v$ and $u_v$ denote the universal curve and universal map over $\M_v$. For a bundle $G$ put $\operatorname{Ind}_v(G)=R^\bullet(\pi_v)_*u_v^*G$, the family index of $G$, and use the same notation $\operatorname{Ind}_e$ on an edge family. Let $\mathcal N_\Gamma$ be the set of actual nodes with at least one edge branch, and let $\mathcal U_\Gamma$ be the set of smooth unmarked ends of edges. For a node $p$, write $F(p)$ for its fixed target and $\mathcal S_p=T_{p'}C'\otimes T_{p''}C''$ for the smoothing line of its two branches. In equivariant $K$-theory the moving class on $\mc F_\Gamma$ is
\begin{equation}\label{eq:center-ML-moving-index}
\begin{aligned}
 [N_\Gamma^{\vir}]
  ={}&\sum_{v\ {\rm stable}}\operatorname{Ind}_v(N_{F_v})
     +\sum_{e\in\E}\big(\operatorname{Ind}_e(TW_L)\big)^{\rm mov}\\
     &+\sum_{p\in\mathcal N_\Gamma}
        \big([\mathcal S_p]-[\ev_p^*N_{F(p)}]\big)
      -\sum_{p\in\mathcal U_\Gamma}[T_pC_e].
\end{aligned}
\end{equation}

\paragraph{Stable vertices.}
The inverse Euler factor of a stable vertex is
\begin{equation}\label{eq:center-ML-vertex-factor}
 B_v=
 \begin{cases}
 \displaystyle\frac{1}
 {e_t\big(\operatorname{Ind}_v(p^*L\otimes\mc O_Y(-E))\big)},
      &v\in\V_Y,\\[6pt]
 \displaystyle\frac{1}
 {e_{-t}\big(\operatorname{Ind}_v(N\otimes L_S^\vee)\big)
  e_t\big(\operatorname{Ind}_v(L_S)\big)},&v\in\V_* .
 \end{cases}
\end{equation}
An unstable vertex records an endpoint or a node and has no vertex index.

\paragraph{Edges.}
Put $l=c_1(L_S)$, $U=\mc O_E(-1)$, and $h=-c_1(U)$. For an edge of degree $d$ define
\[
 w_d=\frac{t+q^*l+h}{d},\qquad
 w_{e,v}=
 \begin{cases}
    w_{d_e},&v\in\V_Y,\\
   -w_{d_e},&v\in\V_* .
 \end{cases}
\]
With both endpoints distinguished, the inverse moving Euler factor of the covered line is the class on $E$ given by
\begin{equation}\label{eq:center-ML-edge-factor}
 B_d=
 \frac{\displaystyle\prod_{k=1}^{d-1}(k w_d-h)}
      {\displaystyle(-1)^d(d!)^2w_d^{2d}
       \prod_{k=1}^{d}e_{-k w_d}(T_{E/S})}.
\end{equation}
An empty product equals one.

\paragraph{Nodes and smooth ends.}
At a stable vertex $v$, let $\psi_{v,e}$ be the cotangent class at its edge marking on $\M_v$. At an unstable vertex of valence two, write $\ev_v$ for the common evaluation in $F_v$. The corresponding factor is
\begin{equation}\label{eq:center-ML-node-factors}
 J_v=
 \begin{cases}
 \displaystyle\prod_{e\in\I(v)}
       \frac{\ev_{v,e}^*e_T(N_{F_v})}{w_{e,v}-\psi_{v,e}},
                 &v\text{ stable},\\[7pt]
 w_{e,v},         &v\text{ of type }(1,0),\\
 1,               &v\text{ of type }(1,1),\\[2pt]
 \displaystyle\frac{\ev_v^*e_T(N_{F_v})}{w_{e,v}+w_{e',v}},
                 &v\text{ of type }(2,0).
 \end{cases}
\end{equation}
The endpoint Euler classes are
\[
 e_T(N_Y)=t+p^*c_1(L)-[E],\qquad
 e_T(N_{S_*})=(t+l)e_{-t}(N\otimes L_S^\vee).
\]
In particular, $e_T(N_Y)|_E=t+q^*l+h$.

\paragraph{The localization formula.}
For a tree without edges, set $\mc P_\Gamma=\M_v$ and $d_\Gamma=1$. For every tree the class
\[
 \mathcal W_\Gamma=
    \prod_{v\ {\rm stable}}B_v\,
    \prod_{e\in\E}B_{d_e}\,
    \prod_{v\in\V_Y\sqcup\V_*}J_v
\]
pulls back to $e_T(N_\Gamma^\vir)^{-1}$ by~\eqref{eq:center-ML-moving-index}. On the two possible fixed targets, the restrictions of $\Theta_L^S(\theta)$ are
\[
 \Theta_Y(\theta)=e_1(\theta),\qquad
 \Theta_{S_*}(\theta)=(t+l)\theta .
\]
Applying symplectic virtual localization \cite{Chen-Li2006,Hirschi2025} to~\eqref{eq:invariant-I-A-L} and using~\eqref{eq:fixed-graph-degree} gives
\begin{equation}\label{eq:center-ML-localization}
 0=\mc I_{A,L}
 =\sum_{[\Gamma]}\frac{1}{|\aut(\Gamma)|\,d_\Gamma}
   \int_{[\mc P_\Gamma]^{\vir}}
      \left(\prod_{i=1}^m\ev_i^*
          \Theta_{F_{v(i)}}(\theta_i)\right)\mathcal W_\Gamma
 =:\sum_{[\Gamma]}\Cont(\Gamma).
\end{equation}
Here $v(i)$ is the vertex carrying the $i$-th marking, with $\theta_1=a$ and $\theta_m=b$ as above.

\subsubsection{Contributions of one-vertex graphs}
\label{sec:center-pure-contributions}

By Proposition~\ref{prop:center-pure-targets}, a graph without edges has a single vertex in $Y$ or a single vertex in $S_*$. For a vertex in $Y$, its contribution is a twisted GW-invariant of $Y$ with insertions $e_1(\theta_i)$. The decomposition theorem gives $e_1(a)\in I$, and Lemma~\ref{lem:forward-edge-transfer} gives $e_1(b)\in I^\perp$. By GW-stability of $I$ and Theorem~\ref{lem:twisted-mixed-vanishing}, this contribution vanishes.

Write $\Cont(\Gamma_*)$ for the sum of the contributions of the one-vertex graphs in $S_*$. Since $s_*B=\beta_A$ for each effective $B$ with $i_*B=A$, we obtain
\begin{equation}\label{eq:cont-*}
 \Cont(\Gamma_*)=\sum_{d}\int_{[\M_{0,m}(S,(A,d))]^{\vir}}
 \frac{\displaystyle\prod_{i=1}^m(t+\ev_i^*l)\,\ev_i^*\theta_i}
      {e_{-t}\big((N\otimes L_S^\vee)_{B,m}\big)\,
       e_t\big((L_S)_{B,m}\big)} .
\end{equation}
The sum runs over the integers $d$ for which $(A,d)$ is a label. On the component $\M_{0,m}(S,B)$ of each disjoint union, the two family indices in the integrand are taken in the class $B$.

\begin{lemma}\label{lem:averaged-vanishing}
Under the induction hypothesis of Proposition~\ref{prop:center-label-induction},
\begin{equation}\label{eq:extraction}
 \Cont(\Gamma_*)=
 \frac{t^m}{(-t)^{r+c-r\ell}t^{1+\ell}}
       \langle a,\theta_2,\ldots,\theta_{m-1},b\rangle^S_{0,(A,c)}.
\end{equation}
\end{lemma}
\begin{proof}
At label $(A,d)$ the virtual dimension of the center moduli space is $\mathcal D+c-d$. If $d>c$, this dimension is strictly less than the total complex degree of the primary insertions. All terms in the expansion of the remaining factors have nonnegative ordinary degree, so this summand vanishes.

For $d<c$, the terms grouped at $(A,d)$ have label strictly lower than $(A,c)$. The indices of $N\otimes L_S^\vee$ and $L_S$ have respective ranks $r+d-r\ell$ and $1+\ell$, both constant in this group. The extra factors of $l$ in the numerator give ordinary insertions or cup products with existing insertions. In particular, the distinguished classes remain in $K$ and $K^\perp$, respectively. Lemma~\ref{lem:center-lower-twists} gives vanishing of each group.

Finally, for $d=c$, the primary insertions already have the full virtual dimension. Only the terms of ordinary degree zero in the numerator factors $t+\ev_i^*l$ and in the inverse Euler classes survive. These give the scalar $t^m/((-t)^{r+c-r\ell}t^{1+\ell})$ in~\eqref{eq:extraction}.
\end{proof}

\subsubsection{Contributions of graphs with edges}
\label{sec:center-edged-contributions}

Let $\Gamma$ be a decorated tree with at least one edge. Let $v_a$ and $v_b$ carry the two distinguished markings. We apply the adapted-basis contraction of Remark~\ref{rem:path-adapted-basis}  along the unique path from $v_a$ to $v_b$, allowing the path to consist of a single vertex. After expanding the node factors in descendants, the branches attached to this path contribute auxiliary insertions at its vertices. At a $Y$-endpoint, the two possible distinguished classes are $e_1(a)\in I$ and $e_1(b)\in I^\perp$. At an $S_*$-endpoint, they are $(t+l)a\in K[t]$ and $(t+l)b\in K^\perp[t]$.

Each edge in this graph has its two evaluations on the correspondence $Y\overset{j}{\leftarrow}E\overset{q}{\rto}S$. By the edge transfers Lemma~\ref{lem:forward-edge-transfer}, the two transfers of an edge with arbitrary edge decorations, preserve the indicated ideals and their orthogonals. In the contraction along the path, the mixed vertex factors thus have the following forms.
\begin{itemize}
 \item At a stable vertex $u$ in $Y$, the factor is a descendant invariant twisted by an inverse Euler class with two insertions $x\in I$ and $y\in I^\perp$. More explicitly, its terms contain an integral on $[\M_u]^\vir$ of
 \[
   \frac{\psi_i^{p}\ev_i^*x\;\psi_j^{q}\ev_j^*y}
   {e_t(\operatorname{Ind}_u(p^*L\otimes\mc O_Y(-E)))}\,\Omega ,
 \]
 where $\Omega$ denotes the remaining insertions and descendants. Theorem~\ref{lem:twisted-mixed-vanishing} gives zero.\item At a stable vertex $v$ in $S_*$, the corresponding factor has distinguished insertions $a'\in K$ and $b'\in K^\perp$ and takes the form
 \[
   \int_{[\M_v]^\vir}
   \frac{\psi_i^p\ev_i^*a'\;\psi_j^q\ev_j^*b'}
   {e_{-t}(\operatorname{Ind}_v(N\otimes L_S^\vee))\,
    e_t(\operatorname{Ind}_v(L_S))}\,\Omega .
 \]
 By \eqref{eq:center-fixed-tree-degree} and its projected class condition, $(A_v,c_v)\prec(A,c)$. The two index ranks are constant  on this label fiber. Lemma~\ref{lem:center-lower-twists} therefore gives the vanishing of the mixed factor after summation over the classes with label $(A_v,c_v)$.
\end{itemize}
An unstable vertex contributes a cup product, an identity, or an endpoint pairing. Cup products preserve the respective ideals and orthogonals, and the pairing of either ideal with its orthogonal vanishes. These observations include the excess class from a refined diagonal at $E$. Thus the adapted-basis argument gives zero for each numbered group of graphs with an edge, after the indicated sums over center classes. Restoring the graph automorphisms gives the same vanishing with the multiplicities in
\eqref{eq:center-ML-localization}.

\subsubsection{Completion of the induction step}

\begin{proof}[Proof of Proposition~\ref{prop:center-label-induction}]
In~\eqref{eq:center-ML-localization} the one-vertex contributions
on $Y$ vanish. Substituting~\eqref{eq:extraction} gives
\[
 \frac{t^m}{(-t)^{r+c-r\ell}t^{1+\ell}}
   \langle a,\theta_2,\ldots,\theta_{m-1},b\rangle^S_{0,(A,c)}
 =\Cont(\Gamma_*)
 =-\sum_{\substack{[\Gamma]\\ |\E(\Gamma)|>0}}\Cont(\Gamma).
\]
The right-hand side vanishes by the preceding path argument. The prefactor on the left is invertible in $\Q(t)$, which proves \eqref{eq:vanishing-for-K-be-stable}.
\end{proof}

This also finishes the induction proof of Theorem \ref{thm:K-stable}.

\subsection{Stability of the ambient ideal}
\label{sec:ambient-stability}

We now specialize the master space to the trivial line bundle on $X$. In this case the contribution from the fixed section $X_0$ recovers an individual primary invariant of $X$. The $\operatorname{GW}_{S|X}$-stability of the center ideal, proved in Section~\ref{sec:5.2}, suffices to eliminate the contributions supported over the center.

\begin{theorem}[Stability of the ambient ideal]\label{thm:J-stable}
Let $I\subseteq H(Y)$ be a GW-ideal. Its ambient ideal
$J=p_*I$ is a GW-ideal of $H(X)$.
\end{theorem}

\begin{proof}
In zero effective class, the assertion follows from the cup-ideal property of $J$ and Lemma~\ref{lem:gw-degree-zero}. Fix a nonzero $A\in\Eff(X)$, homogeneous classes $a\in J$ and $b\in J^\perp$, and a list $\underline\alpha$ of homogeneous auxiliary insertions. Let $m$ be the total number of markings, including the two distinguished markings. By Corollary~\ref{cor:stable=vanishing}, it suffices to prove
\[
  \langle a,\underline\alpha,b\rangle^X_{0,A}=0,\qquad a\in J,\quad b\in J^\perp.
\]
We may assume that the total cohomological degree of the insertions equals the real virtual dimension of $\M_{0,m}(X,A)$.

Take
\begin{equation}\label{eq:L=one}
 L=\cO_X,\qquad W=W_{\cO_X},\qquad
 \gamma_A=(\iota_0)_*A,
\end{equation}
and let $\rho\co W\rto X$ denote the projection. The normal bundle of $X_0$ is the trivial line of weight $-1$, so the complex virtual dimension of $\M_{0,m}(W,\gamma_A)$ exceeds that of $\M_{0,m}(X,A)$ by one. Equivariant integration therefore gives
\begin{equation}\label{eq:J-A-1}
 \mathcal J_{A,\cO_X}:=
 \langle\rho^*a,\rho^*\underline\alpha,\rho^*b
 \rangle^{W,T}_{0,\gamma_A}=0.
\end{equation}

We compute this invariant by localization. Since $L$ is trivial, a component contained in $X_0$ has zero intersection with $X_0$. Every orbit edge meeting $X_0$ contributes its positive covering degree to this intersection, whereas components disjoint from $X_0$ contribute zero. Thus $[X_0]\cdot\gamma_A=0$ excludes all such edges. By connectedness, a fixed map is either contained in $X_0$ or supported in $Y\cup D_{\cO_X}$. In the first case, the genus-zero index of the normal line is a trivial line of weight $-1$. The contribution is consequently
\begin{equation}\label{eq:ambient-pure-X0}
 \Cont(\Gamma_0)=-t^{-1}
    \langle a,\underline\alpha,b\rangle^X_{0,A}.
\end{equation}

For a map supported in $Y\cup D_{\cO_X}$, the restrictions of the two distinguished insertions to $Y$ are $p^*a\in I$ and $p^*b\in I^\perp$. The first inclusion follows from \eqref{eq:blowup-coefficient-ideals}; for the second inclusion, note that for $v\in I$ we have $\eta_Y(p^*b,v)=\eta_X(b,p_*v)=0$, since $p_*I=J$. Their restrictions to $S_*$ are $i^*a\in K$ and $i^*b\in K^\perp$. The first inclusion follows from \eqref{eq:blowup-ideal-compatibility}. For the second, if $\kappa\in K$, then $\eta_S(i^*b,\kappa)=\eta_X(b,i_*\kappa)=0$, since $i_*K\subseteq J$.

At a single $Y$-vertex, the contribution vanishes by Theorem~\ref{lem:twisted-mixed-vanishing} applied to $I$. At a single $S_*$-vertex, Theorem~\ref{thm:K-stable} gives primary vanishing at every center label, so Lemma~\ref{lem:center-lower-twists} applies. For a graph with edges, all edges join $Y$ to $S_*$. Their transfers preserve $I$ and $K$ and their orthogonals by the edge transfers Lemma~\ref{lem:forward-edge-transfer}. We can therefore apply the same path argument as in Section~\ref{sec:center-edged-contributions}. After summing the center classes at each fixed label, the mixed vertex contribution vanishes. These cases exhaust the fixed loci supported in $Y\cup D_{\cO_X}$.

Substitution into the localization formula for \eqref{eq:J-A-1} gives $0=-t^{-1}\langle a,\underline\alpha,b\rangle^X_{0,A}$. The mixed-vanishing criterion in Corollary \ref{cor:stable=vanishing} now proves that $J$ is a GW-ideal.
\end{proof}

\subsection{Reconstruction of GW-ideals}
\label{sec:converse-blowup-ideal}

The decomposition theorem recovers two graded cup-ideals from a GW-ideal of the blowup. We now start with ideals on $X$ and $S$ and ask when they arise in this way. We first determine when the corresponding direct sum in $H(Y)$ is a cup-ideal. We then prove GW-stability under the respective stability hypotheses on its two components.

\subsubsection{Cup-ideals associated to compatible pairs}
\label{sec:blowup-compatible-pairs}

\begin{prop}
\label{prop:blowup-compatible-cup-ideals}
Let $J\subseteq H(X)$ and $K\subseteq H(S)$ be graded cup-ideals. Set
\begin{equation}
  V_{J,K}:=p^*J\oplus\bigoplus_{a=1}^{r-1}e_aK.
  \label{eq:blowup-pair-space}
\end{equation}
Then $V_{J,K}$ is a graded cup-ideal of $H(Y)$ if and only if
\begin{equation}
  i^*J\subseteq K,
  \qquad i_*K\subseteq J.
  \label{eq:blowup-compatible-pair}
\end{equation}
A pair $(J,K)$ satisfying \eqref{eq:blowup-compatible-pair} is called \textbf{compatible}.
\end{prop}

\begin{proof}
Suppose first that $V_{J,K}$ is a cup-ideal. For $x\in J$,
\[
  [E]\smile p^*x=e_1(i^*x)\in V_{J,K}.
\]
By the direct-sum splitting, the exceptional coefficient $i^*x$ belongs to $K$. Hence $i^*J\subseteq K$. For $\theta\in K$, the identity
\[
  e_r(\theta)=-[E]\smile e_{r-1}(\theta)
\]
shows that $e_r(\theta)\in V_{J,K}$. Since $p_*V_{J,K}=J$ and $p_*e_r(\theta)=i_*\theta$, it follows that $i_*K\subseteq J$.

Conversely, suppose that $(J,K)$ is compatible. We claim that
\begin{equation}
  e_d(K)\subseteq V_{J,K}\qquad(d\ge1).
  \label{eq:blowup-all-exceptional-powers}
\end{equation}
For $1\le d<r$, the inclusion follows from the definition of $V_{J,K}$. For $d=r$, the reduction formula \eqref{eq:blowup-highest-power-reduction} gives
\[
  e_r(\xi)=p^*i_*\xi
       -\sum_{a=1}^{r-1}e_a\bigl(c_{r-a}(N)\smile\xi\bigr)
       \qquad(\xi\in K).
\]
The ambient term belongs to $p^*J$ because $i_*K\subseteq J$. Each exceptional term belongs to $e_aK$ because $K$ is a cup-ideal. Thus $e_r(K)\subseteq V_{J,K}$.

Now consider the operator $R=-[E]\smile(-)$ of Section~\ref{sec:exceptional-fiber-operations}. It acts on the summands of $V_{J,K}$ by
\begin{equation}
  R(p^*x)=-e_1(i^*x),\qquad
  R(e_a(\xi))=e_{a+1}(\xi)
  \quad (x\in J,\ \xi\in K,\ 1\le a<r).
  \label{eq:blowup-higher-power-recursion}
\end{equation}
The first image lies in $e_1K$ by compatibility. The second lies in $V_{J,K}$ by its definition for $a<r-1$ and by the preceding calculation for $a=r-1$. Hence $R$ preserves $V_{J,K}$ as a vector subspace. The product formula \eqref{eq:blowup-exceptional-product} gives $e_d(\xi)=R^{d-1}e_1(\xi)$ for every $d\ge1$, proving \eqref{eq:blowup-all-exceptional-powers}.

It remains to check products with the two types of summands in \eqref{eq:blowup-cohomology-splitting}. Products of $p^*J$ with $p^*H(X)$ lie in $p^*J$. For $x\in J$, $\theta\in K$, $y\in H(X)$, $\beta\in H(S)$, and $1\le a,b\le r-1$, the other products are
\begin{align*}
  p^*x\smile e_b(\beta)
     &=e_b(i^*x\smile\beta),\\
  e_a(\theta)\smile p^*y
     &=e_a(\theta\smile i^*y),\\
  e_a(\theta)\smile e_b(\beta)
     &=-e_{a+b}(\theta\smile\beta).
\end{align*}
The first lies in $e_bK$, using $i^*J\subseteq K$ and the ideal property of $K$. The second lies in $e_aK$ by the same ideal property. In the third product, $\theta\smile\beta\in K$, so \eqref{eq:blowup-all-exceptional-powers} puts the result in $V_{J,K}$, including when $a+b\ge r$. By linearity, these calculations prove that $V_{J,K}$ is a cup-ideal. The ideal is graded because $J$ and $K$ are graded and the maps $p^*$ and $e_a$ are homogeneous.
\end{proof}

\begin{prop}
\label{prop:blowup-compatible-orthogonals}
If $(J,K)$ is compatible, then $(J^\perp,K^\perp)$ is compatible and
\begin{equation}
  V_{J,K}^\perp
  =V_{J^\perp,K^\perp}
  =p^*J^\perp\oplus\bigoplus_{a=1}^{r-1}e_aK^\perp.
  \label{eq:blowup-compatible-orthogonal}
\end{equation}
Moreover,
\begin{equation}
  V_{J,K}^2=0
  \quad\Longleftrightarrow\quad
  J^2=0\ \text{and}\ K^2=0.
  \label{eq:blowup-compatible-square-zero}
\end{equation}
\end{prop}

\begin{proof}
Lemma~\ref{lem:ideal-annihilator} identifies the orthogonals of graded cup-ideals with their annihilators. In particular, $J^\perp$ and $K^\perp$ are graded cup-ideals. For $x\in J^\perp$, $k\in K$, $\theta\in K^\perp$, and $y\in J$, Gysin adjunction gives
\[
  \eta_S(i^*x,k)=\eta_X(x,i_*k)=0,
  \qquad
  \eta_X(i_*\theta,y)=\eta_S(\theta,i^*y)=0.
\]
Here the first vanishing uses $i_*k\in J$, and the second uses $i^*y\in K$. Consequently $i^*J^\perp\subseteq K^\perp$ and $i_*K^\perp\subseteq J^\perp$, proving compatibility.

We next identify the orthogonal of $V_{J,K}$. For $x\in J^\perp$ and $y\in J$, the pairing of $p^*x$ with $p^*y$ is $\eta_X(x,y)=0$. The two mixed ambient--exceptional pairings vanish by \eqref{eq:blowup-ambient-pairings}. It remains to pair $e_a(\theta)$ with $e_b(k)$, where $\theta\in K^\perp$ and $k\in K$. Since $K^\perp=\operatorname{Ann}(K)$, the product $\theta\smile k$ vanishes in $H(S)$. The exceptional pairing formula \eqref{eq:blowup-exceptional-pairings} therefore gives
\[
  \eta_Y(e_a(\theta),e_b(k))
    =-\int_S(\theta\smile k)\smile q_*h^{a+b-1}=0
    \qquad(1\le a,b\le r-1).
\]
We have proved $V_{J^\perp,K^\perp}\subseteq V_{J,K}^\perp$. The reverse inclusion follows by comparing dimensions. The direct-sum decomposition and the nondegeneracy of the Poincar\'e pairings give
\[
 \begin{aligned}
 \dim V_{J^\perp,K^\perp}
    &=\bigl(\dim H(X)-\dim J\bigr)
       +(r-1)\bigl(\dim H(S)-\dim K\bigr)\\
    &=\dim H(Y)-\dim V_{J,K}
      =\dim V_{J,K}^\perp.
 \end{aligned}
\]
This proves \eqref{eq:blowup-compatible-orthogonal}.

For any graded cup-ideal $U$, Corollary~\ref{cor:ideal-isotropy-square-zero} gives
\[
  U^2=0\quad\Longleftrightarrow\quad U\subseteq U^\perp.
\]
By \eqref{eq:blowup-compatible-orthogonal} and uniqueness of the blowup direct-sum decomposition,
\[
  V_{J,K}\subseteq V_{J,K}^\perp
  \quad\Longleftrightarrow\quad
  J\subseteq J^\perp\ \text{and}\ K\subseteq K^\perp.
\]
Applying the same square-zero criterion to $J$ and $K$ proves \eqref{eq:blowup-compatible-square-zero}.
\end{proof}

\begin{coro}
\label{cor:blowup-compatible-mixed-products}
For compatible pairs $(J,K)$ and $(J',K')$,
\begin{equation}
  V_{J,K}\smile V_{J',K'}=0
  \quad\Longleftrightarrow\quad
  J\smile J'=0\ \text{and}\ K\smile K'=0.
  \label{eq:blowup-compatible-mixed-products}
\end{equation}
\end{coro}

\begin{proof}
Since $V_{J',K'}$ is a cup-ideal, Lemma~\ref{lem:ideal-annihilator} and \eqref{eq:blowup-compatible-orthogonal} give
\[
  V_{J,K}\smile V_{J',K'}=0
  \quad\Longleftrightarrow\quad
  V_{J,K}\subseteq V_{J'^\perp,K'^\perp}.
\]
The latter inclusion is equivalent to $J\subseteq J'^\perp$ and $K\subseteq K'^\perp$. A second application of the annihilator identity gives precisely the two conditions on the right of \eqref{eq:blowup-compatible-mixed-products}.
\end{proof}

\subsubsection{GW-stability of the reconstructed ideal}
\label{sec:blowup-reconstructed-stability}

It remains to determine what the GW-stability of the two components implies for $V_{J,K}$. The main result of this subsection is the following theorem.

\begin{theorem}
\label{thm:converse-main}
Let $J\subseteq H(X)$ be a GW-ideal and let $K\subseteq H(S)$ be a $\operatorname{GW}_{S|X}$-ideal. If $(J,K)$ is compatible, then $V_{J,K}$ is a GW-ideal of $H(Y)$.
\end{theorem}

Fix the almost complex structures on $X$, $S$, and $Y$ adapted to the blowup construction. In particular, the maps $p\co Y\rto X$ and $q\co E\rto S$ are pseudoholomorphic. For an effective class $\beta$ of $Y$, the homology splitting gives
\[
  \beta=p^!A+d\f,
  \qquad\text{with}\qquad A=p_*\beta,
  \qquad d=-[E]\cdot\beta\in\integer,
\]
where $p^!A=\operatorname{PD}_Y^{-1}p^*\operatorname{PD}_X(A)$. If $\beta$ is effective, then $A$ is effective for the chosen almost complex structure on $X$. Classes with empty moduli space contribute zero. We label the effective classes of $Y$ by
\[
 \eta\co\Eff(Y)\rto\Eff(X)\times\mathbb Z,
 \qquad \beta=p^!A+d\f\mapsto(A,d).
\]
These labels define a partial order on $\Eff(Y)$ by
\begin{equation}
  \beta'\prec\beta
  \quad\Longleftrightarrow\quad
  \begin{cases}
    A-A'\in\Eff(X)\setminus\{0\},\quad\text{or}\\
    A'=A\text{ and }d'<d,
  \end{cases}
  \label{eq:partial-order-sec6}
\end{equation}
with least class $0$. Moreover,

\begin{lemma}
\label{lem:reconstruction-well-founded}
The cone $\Eff(Y)$ with the partial order \eqref{eq:partial-order-sec6} is well-founded.
\end{lemma}

\begin{proof}
Fix an integral taming class $H$ on $X$ as in Section~\ref{sec:5.2}. Whenever the projected class decreases strictly in \eqref{eq:partial-order-sec6}, the nonnegative integer $\langle H,A\rangle$ decreases by at least one. Thus in an infinite descending sequence the projected class would eventually be constant. Once $A$ is fixed, a strict decrease requires a strict decrease in $d$. For the fixed blowup size $\epsilon>0$, the blowup symplectic form gives
\[
  0\le\langle p^*\omega-\epsilon[E],\beta\rangle
     =\langle\omega,A\rangle+\epsilon d .
\]
It follows that $d$ is bounded below for fixed $A$. This rules out an infinite descending sequence and proves the  assertion.
\end{proof}

We will prove Theorem~\ref{thm:converse-main} by induction with respect to the well-founded partial order \eqref{eq:partial-order-sec6} over $\Eff(Y)$. In the rest of this subsection, write $V=V_{J,K}$. Propositions~\ref{prop:blowup-compatible-cup-ideals} and \ref{prop:blowup-compatible-orthogonals} show that $V$ is a graded cup-ideal and that
\[
  V^\perp=V_{J^\perp,K^\perp},
  \qquad V\smile V^\perp=0.
\]
By Corollary~\ref{cor:stable=vanishing}, it remains to prove
\begin{equation}
  \langle x,\underline\alpha,y\rangle^Y_{0,\beta}=0,
  \qquad x\in V,\quad y\in V^\perp,
  \label{eq:vanishing-sec6}
\end{equation}
for every stable datum with arbitrary auxiliary insertions $\underline\alpha$. We write $m$ for the total number of markings, including the two distinguished markings. By multilinearity we may take all insertions homogeneous. If their total cohomological degree differs from the real virtual dimension, the invariant vanishes. We may therefore assume that the two degrees agree.

\begin{lemma}
\label{lem:reconstruction-fiber-base}
The vanishing in \eqref{eq:vanishing-sec6} holds for every effective class $\beta$ with $p_*\beta=0$.
\end{lemma}

\begin{proof}
For $\beta=0$, the assertion follows from the cup-ideal property of $V$ and the degree-zero calculation in Lemma~\ref{lem:gw-degree-zero}.

Suppose $A=0$ and $\beta\ne0$. The projection to $X$ of every stable map in class $\beta$ has zero symplectic area, so it is constant. The map must then lie in a single exceptional projective fiber, and $\beta=d\f$ with $d>0$. This includes arbitrary multiple covers and reducible maps in that fiber. Compatibility and its orthogonal counterpart give
\[
  j^*V\subseteq H(E)\smile q^*K,
  \qquad
  j^*V^\perp\subseteq H(E)\smile q^*K^\perp.
\]
Indeed, an ambient class restricts to $q^*i^*a$, and an exceptional class restricts to $-h^bq^*\theta$. On the moduli space of maps to a single exceptional fiber, the composites of all evaluation maps with $q$ coincide. Hence the product of the two distinguished evaluation classes has a common base factor in $K\smile K^\perp=0$. The product itself is zero, proving \eqref{eq:vanishing-sec6} in every exceptional fiber class.
\end{proof}

For classes with nonzero projection, we use the following induction step.

\begin{proposition}[Induction step for reconstruction]
\label{prop:reconstruction-induction}
Fix an effective class $\beta=p^!A+d\f$ with $A\ne0$. If \eqref{eq:vanishing-sec6} holds for all stable data in each class $\beta'\prec\beta$, then it holds for all such data in class $\beta$.
\end{proposition}

\begin{proof}[Proof of Theorem~\ref{thm:converse-main}]
Lemma~\ref{lem:reconstruction-fiber-base} handles all classes with zero projection. Proposition~\ref{prop:reconstruction-induction} handles the remaining classes by well-founded induction, using Lemma~\ref{lem:reconstruction-well-founded}. Thus \eqref{eq:vanishing-sec6} holds for every class, and the mixed-vanishing criterion gives the GW-stability of $V$.
\end{proof}

\subsubsection{Proof of the induction step}
\label{sec:blowup-reconstruction-induction}

Fix $\beta=p^!A+d\f$ and insertions $x,\underline\alpha,y$ as in Proposition~\ref{prop:reconstruction-induction}. We apply virtual localization on $W_L$ with the line bundle $L$ chosen as follows.

\paragraph{The equivariant invariant.}
If $d\ge0$, take $L=\mathcal O_X$. If $d<0$, take a line bundle with $c_1(L)=kH$ for a positive integer $k$ large enough that $\langle c_1(L),A\rangle>-d$. Such a choice is possible because $\langle H,A\rangle>0$. In both cases write $\ell=\langle c_1(L),A\rangle$. Set
\[
  \beta_\infty=(\iota_Y)_*\beta,
  \qquad \delta_Y=1+\ell+d>0.
\]
The coordinates of this class in the master space give
\[
  \beta_\infty=(\iota_0)_*A+\ell F+d f,
  \qquad
  [X_0]\cdot\beta_\infty=0,
  \qquad [D_L]\cdot\beta_\infty=-d.
\]
Here $f=(\iota_Y)_*\f$, and $F$ is the ruling class. To lift arbitrary insertions from $Y$, put $h_T=c_1^T(\cO_{D_L}(1))$ and $l=c_1(L_S)$. Define the homogeneous map $\Theta_L\co H(Y)\rto H_T^*(W_L)$ on the blowup summands by
\[
 \Theta_L(p^*a)=\rho_L^*a,\qquad
 \Theta_L(e_b(\theta))=(k_D)_*^T
       \bigl(h_T^{b-1}\smile\pi_D^*\theta\bigr).
\]
For $b=1$ the second expression is the lift $\Theta_L^S(\theta)$ used in Section~\ref{sec:center-master-integral}. Its extension to all $b$ has the following restrictions over fixed components:
\[
\begin{array}{c|ccc}
 &Y&X_0&S_*\\ \hline
 \Theta_L(p^*a)&p^*a&a&i^*a\\
 \Theta_L(e_b(\theta))&e_b(\theta)&0&(-t-l)^{b-1}(t+l)\theta .
\end{array}
\]
Indeed, $D_L$ is disjoint from $X_0$ and intersects $Y$ along $E$, where $h_T$ restricts to $h$. On $S_*$ the tautological line in $D_L$ is $L_S$ of weight $+1$; hence $h_T|_{S_*}=-t-l$, and the normal Euler class for $D_L\subseteq W_L$ restricts to $t+l$. The normal line bundle
\[
  N_{Y/W_L}=p^*L\otimes\mathcal O_Y(-E)
\]
has degree $\ell+d$ on $\beta$. Consequently,
\[
\mathrm{vdim}_{\mathbb C}\M_{0,m}(W_L,\beta_\infty)
=\mathrm{vdim}_{\mathbb C}\M_{0,m}(Y,\beta)+\delta_Y
>\mathrm{vdim}_{\mathbb C}\M_{0,m}(Y,\beta).
\]
The lifts preserve degree. Since the insertions on $Y$ have total cohomological degrees equal to the virtual dimension, their equivariant integral on $\M_{0,m}(W_L,\beta_\infty)$ has negative degree. Hence
\begin{equation}
  \mathcal I_{\beta,L}:=
  \left\langle\Theta_L(x),\Theta_L(\underline\alpha),
                  \Theta_L(y)\right\rangle^{W_L,T}_{0,\beta_\infty}
  =0.
  \label{eq:I-A-L}
\end{equation}

The restrictions of $\Theta_L(x)$ belong, respectively, to
\[
  J\quad\text{at }X_0,
  \qquad V\quad\text{at }Y,
  \qquad K[t]\quad\text{at }S_*.
\]
For the center restriction, this follows from $i^*J\subseteq K$, the formula for $\Theta_L(e_b\theta)|_{S_*}$, and the cup-ideal property of $K$. Applying the same argument to the compatible pair $(J^\perp,K^\perp)$ shows that the restrictions of $\Theta_L(y)$ lie in the corresponding orthogonals. These statements also hold after passing to Laurent coefficients in $t$.

Virtual localization expresses this vanishing as
\[
0=\mathcal I_{\beta,L}=\sum_{[\Gamma]} \mathrm{Cont}(\Gamma).
\]
We first compute the contributions from graphs with a single vertex and then consider the graphs with edges.

\paragraph{Graphs with a single fixed-target vertex.}
For the graph $\Gamma_Y$ supported on $Y$, the lift restricts to the original insertion at each marking. Since the total degree of these insertions equals the virtual dimension for $Y$, only the ordinary degree-zero part of the inverse Euler class of the moving index contributes. This index has rank $1+\ell+d=\delta_Y$ and weight $+1$, so
\begin{equation}
  \Cont(\Gamma_Y)
   =t^{-\delta_Y}\langle x,\underline\alpha,y\rangle^Y_{0,\beta}.
  \label{eq:Cont-Y-negative}
\end{equation}

We consider the other pure fixed targets separately.
\begin{itemize}
 \item If $d>0$, then $L$ is trivial and both a pure $X_0$ class and a pure $S_*$ class have zero intersection with $D_L$. Neither can represent $\beta_\infty$, whose $D_L$-intersection is $-d<0$.
 \item If $d=0$, pure $X_0$ and pure $S_*$ maps can occur. The former have two distinguished insertions in $J$ and $J^\perp$, so their contribution vanishes by GW-stability of $J$ and Theorem~\ref{lem:twisted-mixed-vanishing}. For the latter, sum the center classes with fixed label as in Lemma~\ref{lem:center-lower-twists}. Their distinguished insertions lie in $K[t]$ and $K^\perp[t]$, so the summed contribution vanishes by $\operatorname{GW}_{S|X}$-stability of $K$.
 \item Finally, suppose $d<0$. A pure $X_0$ map with projected class $A$ has $X_0$-intersection $-\ell<0$, whereas $[X_0]\cdot\beta_\infty=0$, so it cannot occur. A pure $S_*$ map would have $D_L$-intersection $\ell$ by \eqref{eq:center-class-master}, and would therefore require $\ell=-d$. Our choice $\ell>-d$ excludes this possibility as well.
\end{itemize}
Thus the total contribution of the one-vertex graphs is precisely \eqref{eq:Cont-Y-negative}.

We next consider contributions of graphs with edges.

\paragraph{Orbit edges in reconstruction.}
When $d<0$, the positive choice of $c_1(L)$ allows a component in $X_0$ to have negative intersection with $X_0$. Edges meeting $X_0$ must therefore be included in localization. The orbit lines described in Section~\ref{sec:center-fixed-loci-ML} have classes $F$, $F'=F-f$, and $f$. Their intersection numbers with $([X_0],[D_L])$ are $(1,0)$, $(1,1)$, and $(0,-1)$, respectively.

For the $F$-edges we use the compact two-pointed family of orbit covers, with the convention of \cite[\S2.2--2.3]{Fan-Lee2020}. Over $X\setminus S$ a degree-$a$ edge is a cover of one ruling fiber. Over $S$ it can consist of a degree-$a$ cover of an $F'$-line joined to a degree-$a$ cover of an $f$-line at $S_*$. Indeed, in a fixed normal direction to $S$ the ruling family near this node has local equation $zv=\sigma$, with $z,v$ of weights $+1,-1$. The covers are given by $z=u^a$, $v=w^a$, $uw=b$, and $\sigma=b^a$. Their nodal member has the fixed smoothing parameter $b$. Such a bare node thus lies inside the compact $F$-family and is counted there once. For covers of unequal degrees $a,a'$ the smoothing character $t/a-t/a'$ is nonzero and the node is cut. At $X_0$ and $Y$ the two incident tangent characters at a bare node have the same sign. A stable fixed-target component always defines a vertex.

The endpoint evaluations of the three compact edge families factor through the following maps:
\[
 \begin{array}{c|c|c}
  \text{class} & \text{parameter space} & \text{endpoint maps} \\ \hline
  F  & Y & (p,\id_Y)\co Y\rto X_0\times Y\\
  F' & S & (i,\id_S)\co S\rto X_0\times S_*\\
  f  & E & (q,j)\co E\rto S_*\times Y .
 \end{array}
\]
For the first row, use the endpoint in $Y$ as the parameter map. The endpoint in $X_0$ is its image under $p$, also for a broken cover. The other two rows record the base point in $S$ and the exceptional direction in $E$, respectively.

Glue the endpoint evaluations by refined diagonal pullback as in Section~\ref{sec:center-fixed-loci-ML}. Expand the smoothing factors at the cut nodes in descendants and ordinary cohomology classes. The scalar characters at these nodes are nonzero. In each term, push the edge virtual class, capped with its decorations and its inverse moving Euler class and counted with its stack multiplicity, to the parameter space in its row. Its Poincar\'e dual is a class $g$ with coefficients in $\Q(t)$. The projection formula gives the transfers at the two ends:
\begin{align}\label{eq:3-edge-transfers}
 \begin{array}{c|c|c}
   & \text{forward} & \text{reverse} \\ \hline
  F  & u\mapsto g\,p^*u       & v\mapsto p_*(gv)\\
  F' & u\mapsto g\,i^*u       & v\mapsto i_*(gv)\\
  f  & u\mapsto j_*(gq^*u)    & v\mapsto q_*(gj^*v).
 \end{array}
\end{align}
The first row preserves $J$ and $V$ in the indicated directions because $p^*J\subseteq V$, $p_*V=J$, and $V$ is a cup-ideal. The second preserves $J$ and $K$ by compatibility and cup closure. For the third, $j^*V\subseteq H(E)\smile q^*K$ and $j_*(H(E)\smile q^*K)\subseteq V$ by \eqref{eq:blowup-all-exceptional-powers}. The projection formula for $q$ then gives $q_*(g\,j^*V)\subseteq K$. Applying the same calculation to the compatible pair $(J^\perp,K^\perp)$ and using \eqref{eq:blowup-compatible-orthogonal} proves preservation of the orthogonals. Thus the path contraction of Section~\ref{sec:center-edged-contributions} applies to all three types of edges once mixed vanishing is established at the path vertices.

\paragraph{Classes at the $Y$-vertices of an edged graph.}
Let $\Gamma$ be a fixed graph with at least one edge. Write $\beta_v=p^!A_v+d_v\f$ for the class at a $Y$-vertex, $A_v$ for the class at an $X_0$-vertex, and $(A_v,c_v)$ for the label at an $S_*$-vertex. Projecting the sum of the vertex and edge classes of $\Gamma$ to $X$ gives
\[
  A=\sum_{v\in\V_0}A_v+
       \sum_{v\in\V_Y}A_v+
       \sum_{v\in\V_*}A_v,
\]
because every orbit edge projects to a point. Intersecting the same relation with $X_0$ and $D_L$ gives
\begin{equation}
  \begin{aligned}
  0={}&-\sum_{v\in\V_0}\langle c_1(L),A_v\rangle
        +\sum_{\varepsilon\in\mathsf E_F}a_\varepsilon
        +\sum_{\varepsilon\in\mathsf E_{F'}}a_\varepsilon,\\
  -d={}&-\sum_{v\in\V_Y}d_v
        +\sum_{v\in\V_*}\langle c_1(L),A_v\rangle
        +\sum_{\varepsilon\in\mathsf E_{F'}}a_\varepsilon
        -\sum_{\varepsilon\in\mathsf E_f}a_\varepsilon.
  \end{aligned}
  \label{eq:master-converse-intersections}
\end{equation}
Here $a_\varepsilon$ is the positive covering degree of the edge, and $\mathsf E_f$ denotes the set of edges whose classes are positive multiples of $f$.

\begin{lemma}
\label{lem:reconstruction-lower-vertices}
If $u$ is a $Y$-vertex of a graph with at least one edge, then $\beta_u\prec\beta$.
\end{lemma}

\begin{proof}
If $A-A_u\ne0$, the projected class relation expresses this difference as the nonzero effective sum of all the other projected vertex classes. Consequently $\beta_u\prec\beta$.

Suppose instead that $A_u=A$. Pairing the projected class relation with the taming class $H$ shows that every other projected class is zero. In particular, all maps at $X_0$-vertices and at center vertices are constant, since a nonconstant center map would have positive $i^*H$-degree. The first identity in \eqref{eq:master-converse-intersections} becomes
\[
  0=\sum_{\varepsilon\in\mathsf E_F}a_\varepsilon
     +\sum_{\varepsilon\in\mathsf E_{F'}}a_\varepsilon.
\]
It excludes every $F$- and $F'$-edge, including an $F$-edge lying on the balanced broken boundary of its compact family. All remaining edges have type $f$. Every other $Y$-vertex has class $d_v\f$ with $d_v\ge0$, and the second intersection identity reduces to
\[
  d=d_u+
      \sum_{\substack{v\ne u\\v\in\V_Y}}d_v+
      \sum_{\varepsilon\in\mathsf E_f}a_\varepsilon>d_u.
\]
The last inequality is strict because the graph has an edge and each remaining edge has positive degree. Hence $\beta_u\prec\beta$ also in this case.
\end{proof}

\paragraph{Contributions of graphs with edges.}
Let $v_x$ and $v_y$ be the vertices carrying the distinguished markings. We apply the adapted-basis contraction of Remark~\ref{rem:path-adapted-basis} to the unique path from $v_x$ to $v_y$, as in Section~\ref{sec:center-edged-contributions}. As the edge transfers Lemma \ref{lem:forward-edge-transfer}, the three edge correspondences in \eqref{eq:3-edge-transfers} preserve $J,V,K$ and their orthogonals. Each branch off the path gives an auxiliary insertion. It remains to check mixed descendant and twisted vanishing at the stable vertices on the path.

\begin{itemize}
 \item At a $Y$-vertex $u$, Lemma~\ref{lem:reconstruction-lower-vertices} gives $\beta_u\prec\beta$. The primary vanishing for $V$ and $V^\perp$ in this class follows from the induction hypothesis. The classes strictly below $\beta$ are closed under taking effective summands. Indeed, a nonconstant complementary summand either has nonzero projection to $X$, or is a positive multiple of $\f$. Removing it in the first case decreases the projected class. In the second case, it decreases the exceptional coefficient at fixed projection. A zero complementary summand leaves the class unchanged. Thus the proofs of Theorems~\ref{coro:gw-all-descendant-vanishing} and~\ref{lem:twisted-mixed-vanishing} apply on this lower set and give the required mixed vanishing in class $\beta_u$.

 \item At an $X_0$-vertex, the GW-stability of $J$ gives the mixed primary vanishing for $J$ and $J^\perp$. The same two theorems give the corresponding descendant and twisted vanishing.

 \item At an $S_*$-vertex, the $\operatorname{GW}_{S|X}$-stability of $K$ gives mixed primary vanishing at the prescribed center label. Lemma~\ref{lem:center-lower-twists} then gives mixed descendant and twisted vanishing for $K$ and $K^\perp$. The ranks of the twisting indices are constant over this sum, since they depend only on the center label.
\end{itemize}

The contraction along the path therefore vanishes for each numbered graph after summing the center classes independently at their fixed labels. Including graph automorphisms gives zero for the total contribution of the graphs with edges. Combining this with \eqref{eq:I-A-L} and \eqref{eq:Cont-Y-negative} gives
\[
  0=\mathcal I_{\beta,L}
    =t^{-\delta_Y}\langle x,\underline\alpha,y\rangle^Y_{0,\beta}.
\]
This proves \eqref{eq:vanishing-sec6} in class $\beta$ and completes the proof of Proposition~\ref{prop:reconstruction-induction}.

\begin{proof}[Proof of Theorem~\ref{thm:intro-blowup-correspondence}]
Theorem~\ref{thm:blowup-ideal-decomposition} gives the decomposition and the uniqueness of its two components. By Theorem~\ref{thm:K-stable}, $K$ is a $\operatorname{GW}_{S|X}$-ideal, and Theorem~\ref{thm:J-stable} shows that $J$ is a GW-ideal. In the reverse direction, Theorem~\ref{thm:converse-main} gives the GW-stability of $V_{J,K}$. The direct-sum formula recovers its components as $J$ and $K$, proving that the two assignments are inverse. The inclusion partial order is obviously preserved by both assignments.
\end{proof}

\section{The projective bundle correspondence for GW-ideals}
\label{sec:projective-bundles}

Let $(S,\omega_S)$ be a connected closed symplectic manifold, and let $N\rto S$ be a complex vector bundle of rank $r\ge2$. We write
\[
  q\co E=\P_S(N)\rto S,\qquad
  h=c_1(\cO_E(1)),
\]
where $\P_S(N)$ is the projectivization of $N$ and $\cO_E(-1)\subseteq q^*N$ is the tautological line bundle. Equip $E$ with a projective bundle symplectic form in the class $\epsilon h+\kappa q^*[\omega_S]$. Here $\epsilon>0$ fixes the area of a fiber line, and $\kappa$ is sufficiently large for the coupling construction. We choose an adapted almost complex structure on $E$ for which $q$ is pseudoholomorphic and the fibers have their standard complex structure. Effective classes are understood with respect to these choices, as in Section~\ref{sec:gw-operators}.

For a graded cup-ideal $K\subseteq H(S)$, denote its extension to $H(E)$ by
\begin{equation}\label{eq:projective-extended-ideal}
  W(K):=H(E)\smile q^*K
       =\bigoplus_{a=0}^{r-1}h^a q^*K .
\end{equation}
The second equality follows from the projective bundle formula: $1,h,\ldots,h^{r-1}$ form a basis of $H(E)$ over $H(S)$, and $K$ is closed under multiplication by classes on $S$. We use $q_*$ for integration along the fiber in cohomology and for the induced map on effective classes in homology. The main result of this section is the following theorem.

\begin{theorem}[projective bundle correspondence]\label{thm:projective-stability}
The assignment
\[
K\mapsto W(K)
\]
is a bijection from the set of GW-ideals of $H(S)$ to the set of GW-ideals of $H(E)$, that preserves the partial order defined by inclusion. For a GW-ideal $I\subseteq H(E)$, its inverse is
\[
  K=q_*I=\{\theta\in H(S)\mid q^*\theta\in I\}.
\]
In particular, for every graded cup-ideal $K\subseteq H(S)$, $W(K)$ is GW-stable if and only if $K$ is GW-stable.
\end{theorem}

The class of a line in a fiber of $q$ gives a primary GW-operator on $E$ equaling to $q^*q_*$. This identity forces every GW-ideal of $H(E)$ to have the form \eqref{eq:projective-extended-ideal}. To compare stability on $E$ and on $S$, we place both manifolds in the projective completion $Z_L=\P_S(N\oplus L)$ for a line bundle $L\rto S$. The copy of $S$ is a section of the projective completion. Its effective classes can therefore be recovered individually in the localization formula. This accounts for the ordinary GW-stability of $K$ in Theorem~\ref{thm:projective-stability}.

\subsection{Graded cup-ideals and the fiber-class operator}
\label{sec:projective-cup-ideals}

We first determine which graded cup-ideals of $H(E)$ are extended from $S$. For a graded cup-ideal $I\subseteq H(E)$, put
\[
  K_-(I)=\{\theta\in H(S)\mid q^*\theta\in I\},
  \qquad K_+(I)=q_*I .
\]
The first ideal records which pullbacks lie in $I$. The second will allow us to recover the coefficients of every element of $I$ in the projective bundle basis.

\begin{proposition}[Extension and recovery of graded cup-ideals]
\label{prop:projective-cup-ideals}
For every graded cup-ideal $K\subseteq H(S)$,
\begin{equation}\label{eq:projective-cup-recovery}
  q_*W(K)=K=\{\theta\in H(S)\mid q^*\theta\in W(K)\}.
\end{equation}
For every graded cup-ideal $I\subseteq H(E)$, the spaces $K_-(I)$ and $K_+(I)$ are graded cup-ideals of $H(S)$ and satisfy
\begin{equation}\label{eq:projective-cup-sandwich}
  W(K_-(I))\subseteq I\subseteq W(K_+(I)).
\end{equation}
Consequently $I$ is extended from $S$ if and only if $(q^*q_*)(I)\subseteq I$. The extension also satisfies
\begin{equation}\label{eq:projective-orthogonal}
  W(K)^\perp=W(K^\perp),\qquad
  W(K)^2=0\ \Longleftrightarrow\ K^2=0 .
\end{equation}
\end{proposition}

\begin{proof}
Integration on the projective fiber gives $q_*h^{r-1}=1$ and $q_*h^a=0$ for $0\le a<r-1$. Thus the pushforward of $\sum_{a=0}^{r-1}h^a q^*\theta_a$ is $\theta_{r-1}$. Letting $\theta_{r-1}$ range over $K$ gives the first equality in \eqref{eq:projective-cup-recovery}. Uniqueness of the coefficient of $h^0$ gives the second.

Since $q^*$ is a graded ring map, $K_-(I)$ is a graded cup-ideal. The degree of $q_*$ is $-2(r-1)$, and the projection formula $q_*(z)\smile\gamma=q_*(z\smile q^*\gamma)$ shows that $K_+(I)$ is a graded cup-ideal as well. The first inclusion in \eqref{eq:projective-cup-sandwich} follows from cup closure of $I$. For the second, write $z=\sum_{b=0}^{r-1}h^bq^*\theta_b\in I$. For $0\le a\le r-1$, multiplication by $h^{r-1-a}$ followed by fiber integration gives
\[
  q_*\bigl(h^{r-1-a}z\bigr)
    =\theta_a+\sum_{b>a}q_*\bigl(h^{r-1+b-a}\bigr)\smile\theta_b
    \ \in K_+(I).
\]
Starting with $a=r-1$, descending induction puts every $\theta_a$ in $K_+(I)$, since each coefficient in the sum lies in $H(S)$. This proves $I\subseteq W(K_+(I))$. If $q^*q_*I\subseteq I$, then cup closure gives $W(K_+(I))\subseteq I$ as well. Conversely, \eqref{eq:projective-cup-recovery} shows that $q^*q_*$ preserves every extended ideal.

Finally, $K\smile K^\perp=0$ by Lemma~\ref{lem:ideal-annihilator}, so $W(K)\smile W(K^\perp)=0$. In particular, $W(K^\perp)\subseteq W(K)^\perp$. By the projective bundle basis, $\dim W(K)=r\dim K$ and $\dim W(K^\perp)=r(\dim H(S)-\dim K)$. Nondegeneracy of the Poincar\'e pairing gives equality of the two spaces. If $K^2=0$, products of any two classes extended from $K$ vanish. Conversely, if $W(K)^2=0$, then $q^*(u\smile v)=0$ for all $u,v\in K$, and injectivity of $q^*$ gives $K^2=0$.
\end{proof}

For example, if $S$ is a point, then $(h)\subseteq H(\P^{r-1})$ is a proper nonzero cup-ideal. It contains $h^{r-1}$, while $q^*q_*(h^{r-1})=1\notin (h)$. The next lemma shows how GW-stability rules out this behavior.

\begin{lemma}[The fiber-class operator]\label{lem:projective-fiber-extraction}
Let $\f\in H_2(E;\Z)$ be the class of a line in a fiber of $q\co E\rto S$. The three-point GW-operator with auxiliary insertion $h$ is
\begin{equation}\label{eq:projective-fiber-operator}
  C^E_{\f;h}=q^*q_*\co H(E)\rto H(E).
\end{equation}
Consequently, every GW-ideal $I\subseteq H(E)$ admits the unique decomposition
\begin{equation}\label{eq:projective-ideal-decomposition}
  I=W(K),\qquad K=q_*I=\{\theta\in H(S)\mid q^*\theta\in I\}.
\end{equation}
\end{lemma}

\begin{proof}
Since $q_*\f=0$, the projection to $S$ of a stable map in class $\f$ has zero symplectic area. The domain is connected, so its image lies in a single projective fiber. So the moduli space of three-point stable maps of class $\f$ is a fibration over $S$. As in Lemma~\ref{lem:exceptional-fiber-moduli}, the map
\[
  \rho\co\M_{0,3}(E,\f)\rto S
\]
that records this fiber is the bundle with fiber $\M_{0,3}(\P^{r-1},1)$ associated to the unitary frame bundle of $N$, and the virtual class of $\M_{0,3}(E,\f)$ is just the fundamental class of this fibration. The relative complex dimension is again $(r-1)-3+r+3=2r-1$.

We also have \eqref{eq:fiber-integration-degree} and \eqref{eq:degree-one-projective-count}. So as the proof of Proposition \ref{prop:fiber-operator-t} and Proposition \ref{prop:fiber-operator-l}, for the operator $D=C^E_{\f;h}$ we have
\[
  D(h^a q^*\theta)=0\quad(0\le a<r-1),\qquad
  D(h^{r-1}q^*\theta)=q^*\theta,
\]
which proves \eqref{eq:projective-fiber-operator}. A GW-ideal is preserved by $D$, so Proposition~\ref{prop:projective-cup-ideals} gives \eqref{eq:projective-ideal-decomposition} and its uniqueness.
\end{proof}

We next proceed to prove Theorem \ref{thm:projective-stability}. The \eqref{eq:projective-ideal-decomposition} shows that the assignment in Theorem \ref{thm:projective-stability} preserves the partial order defined by inclusion. We only need to concern the GW-stability. For this, the proof is similar to the proof of Theorem \ref{thm:intro-blowup-correspondence}. We will realize both $E$ and $S$ as fixed components in one projective bundle with a circle action and compare their GW-invariants by virtual localization.

\subsection{A master space for the projective bundle}
\label{sec:projective-model}

For a complex line bundle $L\rto S$, set
\[
 \pi\co Z_L=\P_S(N\oplus L)\rto S .
\]
The circle $T$ acts trivially on $N$ and with weight $+1$ on $L$. Write $\iota\co E\rto Z_L$ for the inclusion of $\P_S(N)$, and $s\co S\rto Z_L$ for the section $\P_S(L)$. These are the two fixed components. The projective completion of a vector bundle used in \cite{Fan2021-AJM} gives this model after tensoring $N\oplus L$ by $L^\vee$. We vary the line bundle $L$ as in the master-space constructions of \cite[\S2.1]{Fan-Lee2021}. This changes the virtual codimension of a fixed map while keeping its target equal to $E$ or $S$.

As before, put $l=c_1(L)$, let $t\in H^2(BT;\Q)$ correspond to weight $+1$. Write $\xi=c_1^T(\cO_{Z_L}(1))$, with underlying ordinary class $\xi_0=c_1(\cO_{Z_L}(1))$. The normal bundle of $E$ and $S$ in $Z_L$, and restriction of $\xi$ over them are as follows:
\begin{equation}\label{eq:projective-model-data}
 \begin{aligned}
  \iota^*\xi&=h,       &s^*\xi&=-t-l,\\
  N_{E/Z_L}&=(\cO_E(1)\otimes q^*L)_{+1},
                       &N_{s(S)/Z_L}&=(N\otimes L^\vee)_{-1},
 \end{aligned}
\end{equation}
where as before the subscripts indicate the weights.

Choose unitary connections on $N$ and $L$ and use their direct sum, together with the chosen almost complex structure on $S$, to define an invariant adapted almost complex structure on $Z_L$. The projection $\pi$ is then pseudoholomorphic, and the induced structure on $E$ uses the connection on $N$ alone. For each $L$ the coupling construction gives a Hamiltonian form in the class $\epsilon\xi_0+\kappa\pi^*[\omega_S]$ for sufficiently large $\kappa$. Its restrictions have classes $\epsilon h+\kappa q^*[\omega_S]$ on $E$ and $\kappa[\omega_S]-\epsilon l$ on $s(S)$. Increasing $\kappa$ varies the form on $E$ through projective bundle forms. On the section, the rescaled form interpolates with $\omega_S$ through forms taming the chosen structure once $\kappa$ is large. Deformation invariance of GW-invariants therefore identifies the fixed-target theories with those of $E$ and $S$ used in this section.

\paragraph{Effective classes.}
For either projective bundle $E$ and $Z_L$, the projection on integral second homology is surjective and its kernel is generated by a fiber line. Thus a class of $E$ is determined by its projection $B$ and its $h$-degree $d$, and a class of $Z_L$ by its projection and its $\xi_0$-degree. In these coordinates,
\begin{equation}\label{eq:projective-section-injective}
 \pi_*s_*=\id,\qquad
 s_*B\longleftrightarrow(B,-\langle l,B\rangle),\qquad
 \iota_*\beta\longleftrightarrow(q_*\beta,\langle h,\beta\rangle).
\end{equation}
In particular, $s_*$ and $\iota_*$ are both injective on integral second homology. They identify the class on each pure fixed component even when the base has torsion in second homology.

\paragraph{Fixed maps and their contributions.}
We also associate a decorated tree $\Gamma$ to a fixed stable map into $Z_L$. Such a graph is a bipartite tree with vertices decorated by $E$ and $S$. An edge corresponds to a family of degree $a$, for a certain $a\ge 1$, totally ramified cover of a line $\P(\zeta\oplus L_z)$ for some $[\zeta]\in E_z$ over a certain point $z\in S$. This family is a $\mu_a$-gerbe over $E$, with endpoint maps induced by $\id_E$ and $q$. A vertex in a fixed target $F$ carries a stable map to $F$ with its markings and incident flags, or records one of the unstable types of Section~\ref{sec:center-fixed-loci-ML}. The endpoint matching uses the refined diagonal pullback at each fixed target.

The moving index at a stable vertex is the family index of the corresponding normal bundle in \eqref{eq:projective-model-data}. Its contribution is the inverse equivariant Euler class, with the family-index convention of Remark~\ref{rem:symplectic-twists}. For a degree-$a$ cover put $w_a=(t+h+q^*l)/a$ on $E$. The tangent classes at the two ends of the cover are $w_a$ at $E$ and $-w_a$ at $s(S)$. With both ends distinguished the edge factor is
\begin{equation}\label{eq:projective-edge-factor}
  B_a^{\mathrm{pr}}=
  \frac{1}{(-1)^a(a!)^2w_a^{2a}
                \displaystyle\prod_{k=1}^a e_{-kw_a}(T_{E/S})}.
\end{equation}

The node and free-end factors are given by \eqref{eq:center-ML-node-factors}, with normal Euler classes $t+h+q^*l$ at $\iota(E)$ and $e_{-t}(N\otimes L^\vee)$ at $s(S)$. In particular, at a node joining two covers directly, the two tangent characters have the same sign, so each such node has nonzero smoothing character. Virtual localization \cite{Chen-Li2006,Hirschi2025} now gives an integral over the matched vertex and edge data for each decorated tree. After pushing each edge gerbe to $E$, the multiplicity of a graph $\Gamma$ is $1/(|\aut(\Gamma)|\prod_e a_e)$, where $a_e$ is the degree of the edge $e$.

\paragraph{Transfers along a path.}
Expand the smoothing factors in descendants at the vertices and ordinary classes on the edge spaces, as in Section~\ref{sec:center-edged-contributions}. We also have a similar result as the edge transfers Lemms \ref{lem:forward-edge-transfer}. Indeed, in each term the moving factor and the decorations on an edge give a class $g\in H(E)\otimes\Q(t)$ on its parameter space. The endpoint maps then give the two transfers
\begin{equation}\label{eq:projective-edge-transfers}
 k\mapsto g\smile q^*k,\qquad
 x\mapsto q_*(g\smile x)
\end{equation}
for $k\in H(S)$ and $x\in H(E)$. For any graded cup-ideal $K$ of $H(S)$, the first map sends $K$ into $W(K)$, and the second sends $W(K)$ into $K$ by the projection formula. Taking $K^\perp$ in the same argument gives the two inclusions for $K^\perp$ and $W(K)^\perp=W(K^\perp)$.

Suppose the two distinguished insertions restrict at their respective targets to the indicated ideal and its orthogonal. Contract the branches off the unique path joining their markings. They provide auxiliary insertions at the vertices on that path. If mixed descendant vanishing with the specified inverse Euler twist holds in the classes of its stable vertices, the adapted-basis contraction of Remark~\ref{rem:path-adapted-basis} gives zero: the transfers \eqref{eq:projective-edge-transfers} preserve the two ideals in both directions, and every unstable end or node contributes an identity, a cup product, or an endpoint pairing. The two proofs below verify this vertex hypothesis on their respective sets of effective classes.

\subsection{Stability on the base and on the projective bundle}
\label{sec:projective-gw-stability}

Now we can prove Theorem \ref{thm:projective-stability}. The two implications in Theorem~\ref{thm:projective-stability} use the same edge transfers \eqref{eq:projective-edge-transfers}. The choice of $L$ determines which fixed component contributes the primary invariant that we wish to recover.

We first consider the downward implication.
\begin{proposition}\label{prop:projective-stability-on-base}
Let $K\subseteq H(S)$ be a graded cup-ideal. If $W(K)$ is a GW-ideal of $H(E)$, then $K$ is a GW-ideal of $H(S)$.
\end{proposition}

\begin{proof}
Fix $a\in K$, $b\in K^\perp$, and a list $\underline\theta=(\theta_2,\ldots,\theta_{m-1})$ of auxiliary insertions on $S$. By Corollary~\ref{cor:stable=vanishing}, it suffices to prove
\begin{align}\label{eq:vanishing-on-base}
  \langle a,\underline\theta,b\rangle^S_{0,B}=0
\end{align}
for every stable datum of $S$.

We proceed by induction with respect to the following partial order
\begin{align}\label{eq:partial-order-on-Eff(S)}
B'\prec B\qquad \Longleftrightarrow B-B'\in\Eff(S)\setminus\{0\}
\end{align}
on $\Eff(S)$. This partial order is lower-bounded with least class $0$. To see this, first choose an integral class $H_S\in H^2(S;\Z)$ represented by a form taming the chosen almost complex structure as in the proof of Lemma \ref{lem:finite-lower-center-labels}. Then if $B'\prec B$, $\langle H_S,B'\rangle<\langle H_S,B\rangle$. By the bounded-area argument in the proof of Lemma \ref{lem:finite-lower-center-labels}, only finitely many effective integral classes $B'$ satisfy this inequality.

For $B=0$, the assertion \eqref{eq:vanishing-on-base} follows from $K\smile K^\perp=0$ and Lemma~\ref{lem:gw-degree-zero}.

Next suppose that $B\ne0$ and that mixed primary vanishing in \eqref{eq:vanishing-on-base} holds in every class $B'\prec B$, with arbitrary auxiliary insertions. The set of these lower classes is closed under taking effective summands. Indeed, if $B'=B_1+B_2$, then $B-B_1=(B-B')+B_2$ is still nonzero and effective, and likewise for $B_2$. Thus the descendant and twisting arguments of Theorems~\ref{coro:gw-all-descendant-vanishing} and~\ref{lem:twisted-mixed-vanishing} apply on this set. In particular mixed vanishing holds with arbitrary descendants and inverse Euler twists in each of the lower classes, using Remark~\ref{rem:symplectic-twists}.

By multilinearity and the degree axiom, we may take all insertions $a,\underline\theta,b$ homogeneous with total cohomological degree equal to the real virtual dimension of $\M_{0,m}(S,B)$. Choose $L$ with $l=c_1(L)=-kH_S$, where $k$ is a positive integer large enough that
\[
 \delta_S:=r+\langle c_1(N)-r l,B\rangle>0.
\]
Such a choice is possible since $\langle H_S,B\rangle>0$. The normal bundle of $s(S)$ has underlying bundle $N\otimes L^\vee$ and weight $-1$. Its genus-zero index has rank $\delta_S$. Consequently the complex virtual dimension in $Z_L$ for $s_*B$ exceeds the dimension for $B$ in $S$ by $\delta_S$. Pullback under $\pi$ preserves degree, so equivariant integration gives
\begin{equation}
 \mathcal J_{B,L}:=
 \langle\pi^*a,\pi^*\underline\theta,\pi^*b
             \rangle^{Z_L,T}_{0,s_*B}=0.
 \label{eq:projective-down-invariant}
\end{equation}

The fixed graph with a single vertex in $s(S)$ has class $B$, since $\pi_*s_*B=B$. On this component the insertions have exactly the degree of the virtual class. Only the ordinary degree-zero term of the inverse Euler class of the normal index contributes, giving
\[
  (-t)^{-\delta_S}\langle a,\underline\theta,b\rangle^S_{0,B}.
\]
For a graph with a single vertex in $\iota(E)$, the distinguished insertions are $q^*a\in W(K)$ and $q^*b\in W(K)^\perp$. Its contribution vanishes by the assumed GW-stability of $W(K)$ and Theorem~\ref{lem:twisted-mixed-vanishing}.

Consider a graph with at least one edge. Projecting its total class to $S$ expresses $B$ as the sum of all projected vertex classes, all effective. Every vertex in $s(S)$ has class strictly less than $B$. Indeed, if such a vertex has class $B$, it alone would represent $s_*B$ in $Z_L$. The remaining components would then have total symplectic area zero, although the graph contains an edge of positive area. Thus at each $S$-vertex the induction hypothesis gives the mixed descendant and twisted vanishing just established, and at each $E$-vertex this vanishing follows from GW-stability of $W(K)$. The two distinguished restrictions also lie in $K,K^\perp$ on $S$. The path contraction with \eqref{eq:projective-edge-transfers} now makes every contribution from a graph with edges zero. Equation~\eqref{eq:projective-down-invariant} therefore yields the desired vanishing in the individual class $B$.
\end{proof}

We next consider the upward implication.

\begin{proposition}\label{prop:projective-stability-on-total-space}
If $K\subseteq H(S)$ is a GW-ideal, then $W(K)$ is a GW-ideal of $H(E)$.
\end{proposition}

\begin{proof}
By Corollary~\ref{cor:stable=vanishing}, we only need to prove
\begin{align}\label{eq:vanishing-for-W(K)}
  \langle x,\underline\alpha,y\rangle^E_{0,\beta}=0,\qquad \forall\,\, x\in W(K),\, y\in W(K)^\perp=W(K^\perp)
\end{align}
for every stable datum and all auxiliary insertions from $H(E)$.

For $\beta\in\Eff(E)$ put $B=q_*\beta$ and $d=\langle h,\beta\rangle$. These coordinates distinguish  effective classes, as in \eqref{eq:projective-section-injective}. We will prove \eqref{eq:vanishing-for-W(K)} by induction with respect to the following partial order
\begin{equation}
 \beta'\prec\beta
 \quad\Longleftrightarrow\quad
 \begin{cases}
 B-B'\in\Eff(S)\setminus\{0\},\quad\text{or}\\
 B'=B\quad\text{and}\quad d'<d
 \end{cases}
 \label{eq:projective-class-order}
\end{equation}
over $\Eff(E)$. This partial order is well-founded. Indeed, a strict decrease of the projected class lowers the nonnegative integer $\langle H_S,B\rangle$. Once $B$ is fixed, the projective bundle symplectic form gives
\[
 0\le\epsilon d+\kappa\langle[\omega_S],B\rangle .
\]
Thus $d$ is bounded below at fixed $B$. This rules out an infinite descending sequence and proves that the partial order \eqref{eq:projective-class-order} $\Eff(E)$ is well-founded.

If $B=0$, the projection of a stable map to $S$ is constant by positivity of symplectic area. On this moduli space all evaluations therefore have the same composition with $q$. Each term of $x$ has a base factor in $K$ and each term of $y$ has a base factor in $K^\perp$. Their pullbacks multiply to zero because they are taken along this common evaluation and $K\smile K^\perp=0$. This proves the assertion for the zero class as well as for every positive multiple of the fiber line.

Suppose $B\ne0$ and assume the asserted vanishing for every class strictly lower than $\beta$. Again this lower set is closed under taking effective summands. Removing a summand with nonzero projection decreases the projected class. A nonzero effective summand with zero projection is a positive multiple of the fiber line, so removing it decreases $d$ at fixed projection. Removing the zero class leaves the original class. The descendant and twisting theorems of Section~\ref{sec:gw-ideals-and-src} thus give mixed vanishing on $E$ in all these lower classes.

By multilinearity and the degree axiom we may again take homogeneous insertions of total degree equal to the real virtual dimension for $(E,\beta)$. This time choose $l=c_1(L)=kH_S$ with $k$ sufficiently large that
\[
 d+\langle l,B\rangle>0,\qquad
 \delta_E:=1+d+\langle l,B\rangle>1 .
\]
For $z=\sum_{a=0}^{r-1}h^a q^*\theta_a\in H(E)$ use the homogeneous equivariant lift to $Z_L$ given by
\[
 \widehat z=\sum_{a=0}^{r-1}\xi^a\pi^*\theta_a .
\]
By \eqref{eq:projective-model-data}, it restricts to $z$ on $\iota(E)$ and to $\sum_a(-t-l)^a\theta_a$ on $s(S)$. In particular, the restrictions of $\widehat x$ and $\widehat y$ to $s(S)$ belong to $K[t]$ and $K^\perp[t]$, respectively. The index of the weight-$+1$ normal line $\cO_E(1)\otimes q^*L$ on $\beta$ has rank $\delta_E$. The virtual-dimension calculation therefore gives
\begin{equation}
 \mathcal I_{\beta,L}:=
 \langle\widehat x,\widehat{\underline\alpha},\widehat y
             \rangle^{Z_L,T}_{0,\iota_*\beta}=0 .
 \label{eq:projective-up-invariant}
\end{equation}
Here the hat on the list means that each auxiliary insertion is lifted by the same formula.

The only possible class of a graph supported entirely in $E$ is $\beta$, since $\iota_*$ is injective on $H_2$. Its contribution is
\[
 t^{-\delta_E}\langle x,\underline\alpha,y\rangle^E_{0,\beta},
\]
by the degree of the insertions on $E$. A graph supported entirely in $s(S)$ would have class $s_*B$ in $Z_L$. Equality with $\iota_*\beta$ would force $-\langle l,B\rangle=d$ upon pairing with $\xi_0$, contrary to the choice of $L$.

It remains to check the classes at the $E$-vertices in a graph with an edge. At such a vertex $v$ write $B_v=q_*\beta_v$ and $d_v=\langle h,\beta_v\rangle$. If $B_v\ne B$, the difference $B-B_v$ is the nonzero effective sum of the projections at all other vertices, so $\beta_v\prec\beta$. If $B_v=B$, positivity forces all other vertices to have zero projection. The remaining $E$-vertices have nonnegative fiber degrees $d_w$, every $s(S)$-vertex is constant, and each edge of covering degree $a_e$ has $\xi_0$-degree $a_e>0$. Consequently
\[
 d=d_v+\sum_{\substack{w\ne v\\w\text{ an }E\text{-vertex}}}d_w
       +\sum_e a_e>d_v .
\]
Thus $\beta_v\prec\beta$ in this case as well. The induction hypothesis supplies mixed descendant and twisted vanishing at all $E$-vertices, while the GW-stability of $K$ supplies it at the $s(S)$-vertices. Applying the same path contraction to \eqref{eq:projective-up-invariant} leaves only the single-vertex contribution on $E$. Its vanishing proves the induction step. Corollary~\ref{cor:stable=vanishing} now gives GW-stability of $W(K)$.
\end{proof}

\begin{proof}[Proof of Theorem~\ref{thm:projective-stability}]
By Lemma~\ref{lem:projective-fiber-extraction}, every GW-ideal $I\subseteq H(E)$ equals $W(q_*I)$, and Proposition~\ref{prop:projective-stability-on-base} makes $q_*I$ a GW-ideal on $S$. Conversely, Proposition~\ref{prop:projective-stability-on-total-space} gives a GW-ideal $W(K)$ on $E$ for every GW-ideal $K$ on $S$. Since $q_*W(K)=K$, the two assignments are inverse. Both preserve inclusions.
\end{proof}

\subsection{The minimal GW-ideal of a projective bundle and $\SRC$}
\label{sec:projective-src}

The correspondence determines the ideal generated by a point in $E$. Indeed, a point of $E$ can be specified by a point of $S$ and a point in the projective fiber over it. In cohomology this gives
\[
   [\pt_E]=h^{r-1}q^*[\pt_S],\qquad
   C^E_{\f;h}([\pt_E])=q^*[\pt_S].
\]
The first identity follows by integration in top degree, and the second is Lemma~\ref{lem:projective-fiber-extraction}. Thus even before applying the correspondence, one sees explicitly how the ideal generated by the point contains a second nonzero class.

\begin{corollary}\label{cor:projective-minimal-src}
For the projective bundle of Theorem~\ref{thm:projective-stability},
\begin{equation}\label{eq:projective-minimal-ideal}
   I_E=W(I_S)=\bigoplus_{a=0}^{r-1} h^a q^*I_S,\qquad q_*I_E=I_S .
\end{equation}
Here $I_S=\Q$ when $S$ is a point. The total space $E$ is always symplectically uniruled. If $\dim_{\R}S>0$, then
\[
   \SRC(E)\quad\Longleftrightarrow\quad\SRC(S).
\]
The same equivalence holds between the base and the total space of any finite tower of such projective bundles over a positive-dimensional base.
\end{corollary}

\begin{proof}
By Proposition~\ref{prop:minimal-point-ideal}, $I_E$ is the smallest nonzero GW-ideal of $H(E)$. Both directions of the correspondence in Theorem \ref{thm:projective-stability} preserve inclusions, and \eqref{eq:projective-cup-recovery} shows that $W(K)$ is nonzero exactly when $K$ is. The correspondence therefore sends the smallest nonzero GW-ideal on $S$ to $I_E$, proving \eqref{eq:projective-minimal-ideal}. This also applies to the case that $S$ is a point, whose only nonzero ideal is $\Q$.

We next consider $\SRC$ under the condition $\dim_{\R}S>0$. Then the class $q^*[\pt_S]$ in $I_E$ is nonzero because $q^*$ is injective. Its degree is $\dim_{\R}S$, strictly below $\dim_{\R}E$ since $r\ge2$. Thus $I_E$ strictly contains $\Q[\pt_E]$, proving uniruledness by Definition~\ref{def:sur-src}. For a positive-dimensional base, \eqref{eq:projective-cup-recovery} gives
\[
   1_E=q^*1_S\in W(I_S)\quad\Longleftrightarrow\quad 1_S\in I_S.
\]
An ideal containing the unit is the whole ring. This proves the equivalence of the two $\SRC$ conditions in Definition~\ref{def:sur-src}, and iteration proves the assertion for towers.
\end{proof}

\section{Applications to symplectic rational geometry}
\label{sec:app-toSUR-SRC}

For a symplectic blowup $p\co Y\rto X$, how do the classes generated by a point on $X$ compare with those generated by a point on $Y$? Every class of $I_X$ pulls back to $I_Y$. This gives the blowup implication for symplectic rational connectedness. To study the converse we use both maps associated to the inclusion of the blowup center. Restriction takes classes of $I_X$ to the center, the center GW-operators can enlarge their span, and the Gysin map takes the resulting classes back to $X$. We use the correspondence of Section~\ref{sec:blowup-ideals} to identify the smallest pair of ideals closed under these operations.

For symplectic uniruledness this calculation recovers the birational cobordism theorem of Hu--Li--Ruan \cite{Hu-Li-Ruan2008}. For symplectic rational connectedness it gives the blowup theorem for an arbitrary center and a blowdown theorem when the restriction of $I_X$ vanishes or the center is sphere-free. Throughout, $\SRC$ has the meaning of Definition~\ref{def:sur-src}, equivalently the two-point tree criterion of Proposition~\ref{prop:src-tree-criterion}.

\subsection{The minimal GW-ideal of a blowup}
\label{sec:minimal-blowup}

Let $p\co Y=\Bl_S X\rto X$ be the blowup along a connected symplectic submanifold $i\co S\rto X$ of real codimension $2r\ge4$, as in Section~\ref{sec:blowup-cohomology}. Apply Theorem~\ref{thm:intro-blowup-correspondence} to the minimal GW-ideal $I_Y$ generated by $[\pt_Y]$. Write its decomposition as
\begin{equation}
  I_Y
     =p^*J_Y\oplus\bigoplus_{a=1}^{r-1}e_aK_Y,\quad J_Y=p_*I_Y,\quad K_Y=\{\theta\in H(S)\mid e_1(\theta)\in I_Y\}.
  \label{eq:blowup-point-ideal-decomposition}
\end{equation}
So $J_Y$ is a GW-ideal of $H(X)$, $K_Y$ is a $\operatorname{GW}_{S|X}$-ideal of $H(S)$, and the two ideals satisfy $i^*J_Y\subseteq K_Y$ and $i_*K_Y\subseteq J_Y$. We first identify the properties of this pair that detect rational connectedness and uniruledness. We then determine the pair from the point class on $X$.

\begin{proposition}\label{prop:blowup-point-ideal-criteria}
We have $I_X\subseteq J_Y$. Moreover,
\begin{align}
  \SRC(Y)&\quad\Longleftrightarrow\quad
    1_X\in J_Y\quad\Longleftrightarrow\quad J_Y=H(X),
       \label{eq:blowup-src-coefficient-criterion}\\
  Y\text{ is not }\SUR&\quad\Longleftrightarrow\quad
    J_Y=\Q[\pt_X]\ \text{ and }\ K_Y=0 .
       \label{eq:blowup-sur-coefficient-criterion}
\end{align}
If $Y$ is not $\SRC$, then $J_Y^2=K_Y^2=0$.
\end{proposition}

\begin{proof}
First of all, $p^*[\pt_X]=[\pt_Y]$. Since $[\pt_Y]\in I_Y$, the recovery formula $J_Y=\{x\in H(X)\mid p^*x\in I_Y\}$ gives $[\pt_X]\in J_Y$. The inclusion $I_X\subseteq J_Y$ follows by minimality. Applying the same recovery formula to $1_Y=p^*1_X$ shows that $1_Y\in I_Y$ exactly when $1_X\in J_Y$. A cup-ideal containing the unit is the whole ring, which proves \eqref{eq:blowup-src-coefficient-criterion} by Definition~\ref{def:sur-src}. The equality $I_Y=\Q[\pt_Y]$ is equivalent, by the direct sum in \eqref{eq:blowup-point-ideal-decomposition}, to the two conditions in \eqref{eq:blowup-sur-coefficient-criterion}. Finally, if $Y$ is not $\SRC$, Proposition~\ref{prop:minimal-point-ideal} gives $I_Y^2=0$. Formula~\eqref{eq:blowup-compatible-square-zero} then gives both assertions about $J_Y^2$ and $K_Y^2$.
\end{proof}

We now describe how the center can enlarge the ambient ideal $I_X$. For a graded subspace $U\subseteq H(X)$, write $\langle U\rangle_{\mathrm{GW}_X}$ for the intersection of GW-ideals of $H(X)$ containing $U$, and for a graded subspace $U\subseteq H(S)$ write $\langle U\rangle_{\mathrm{GW}_{S|X}}$ for the intersection of $\operatorname{GW}_{S|X}$-ideals containing $U$. These intersections are stable under their respective operators and are graded cup-ideals. On the center the operators used in this closure are the sums in \eqref{eq:center-averaged-operator}.

Starting from $J_0=\Q[\pt_X]$ and $K_0=0$, set
\begin{equation}\label{eq:saturation}
  \begin{aligned}
     J_{m+1}&=\big\langle J_m+i_*K_m\big\rangle_{\mathrm{GW}_X},\quad
     K_{m+1}
     =\big\langle K_m+i^*J_m\big\rangle_{\mathrm{GW}_{S|X}},
         \qquad m\ge0 .
  \end{aligned}
\end{equation}
Since $\dim S<\dim X$, we have $i^*[\pt_X]=0$. Thus $J_1=I_X$, $K_1=0$, and $K_2=\langle i^*I_X\rangle_{\mathrm{GW}_{S|X}}$. The next ambient step takes the GW-ideal generated by $I_X+i_*K_2$.

\begin{theorem}[The minimal GW-ideal under blowup]\label{thm:saturation}
The sequences in \eqref{eq:saturation} stabilize at $(J_Y,K_Y)$. This is the least compatible pair, under inclusion in both components, consisting of a GW-ideal on $X$ containing $[\pt_X]$ and a $\operatorname{GW}_{S|X}$-ideal on $S$.
\end{theorem}

\begin{proof}
Each closure in \eqref{eq:saturation} contains its input. Hence both sequences are increasing. Whenever either inclusion is strict, $\dim J_m+\dim K_m$ increases. This integer is bounded above by $\dim H(X)+\dim H(S)$, so the pair has two consecutive equal terms and is constant thereafter. Denote its eventual value by $(J_\infty,K_\infty)$. At a stationary step \eqref{eq:saturation} gives the required stability on $X$ and on $S$ and the inclusions
\[
  i^*J_\infty\subseteq K_\infty,\qquad
  i_*K_\infty\subseteq J_\infty .
\]
Also $[\pt_X]\in J_\infty$.

Let $(J,K)$ be a compatible pair with the stated stability properties and $[\pt_X]\in J$. Then $J_0\subseteq J$ and $K_0\subseteq K$. If $J_m\subseteq J$ and $K_m\subseteq K$, compatibility gives $J_m+i_*K_m\subseteq J$ and $K_m+i^*J_m\subseteq K$. Taking the two closures preserves these inclusions by stability. Induction gives $J_\infty\subseteq J$ and $K_\infty\subseteq K$.

Finally, the direct-sum formula \eqref{eq:blowup-pair-space} identifies inclusion of the corresponding ideals of $Y$ with inclusion in both components. It also identifies $[\pt_Y]\in V_{J,K}$ with $[\pt_X]\in J$. The blowup correspondence therefore takes the least such pair to the least GW-ideal containing $[\pt_Y]$, which is $I_Y$. The uniqueness of \eqref{eq:blowup-point-ideal-decomposition} proves $(J_\infty,K_\infty)=(J_Y,K_Y)$.
\end{proof}

We next consider when will $J_Y=I_X$. The condition $i^*J_Y\subseteq K_Y$ forces $K_Y$ to contain the $\operatorname{GW}_{S|X}$-ideal generated by $i^*I_X$. So by previous theorem, to determine whether this enlargement on the center forces any enlargement on $X$, one must examine its image under $i_*$. To see this, we set
\[
K_X:=\langle i^*I_X\rangle_{\operatorname{GW}_{S|X}}.
\]
\begin{proposition}\label{prop:src-no-ambient-enlargement}
We have
\[
    J_Y=I_X \quad\Longleftrightarrow\quad i_*K_X\subseteq I_X.
\]
When these conditions hold, $K_Y=K_X$, and
\begin{equation}\label{eq:src-compatible-minimal-formula}
  I_Y=p^*I_X\oplus\bigoplus_{a=1}^{r-1}e_aK_X,
\end{equation}
and in particular, $\SRC(Y)$ is equivalent to $\SRC(X)$.
\end{proposition}

\begin{proof}
Since $I_X\subseteq J_Y$ and $K_Y$ is a $\operatorname{GW}_{S|X}$-ideal containing $i^*J_Y$, we have $K_X\subseteq K_Y$. Thus if $J_Y=I_X$, compatibility gives $i_*K_X\subseteq i_*K_Y\subseteq J_Y=I_X$. Conversely, if $i_*K_X\subseteq I_X$, the pair $(I_X,K_X)$ is compatible and its two components have the required stability. The least-pair assertion of Theorem~\ref{thm:saturation} gives $J_Y\subseteq I_X$ and $K_Y\subseteq K_X$. Combining the two inclusions in each component proves the formula. Since $1_Y\in I_Y$ exactly when $1_X\in J_Y$, the last assertion follows.
\end{proof}

\subsection{Birational cobordism invariance of uniruledness}
\label{sec:intro-sur}

The point-insertion criterion of Proposition~\ref{prop:sur-point-insertion} identifies $\SUR$ with symplectic uniruledness in the sense of Hu--Li--Ruan \cite[Definition 4.4--4.5]{Hu-Li-Ruan2008}. The blowup correspondence gives the following proof of their birational cobordism theorem \cite[Theorem~6.1]{Hu-Li-Ruan2008}.

\begin{theorem}[Hu--Li--Ruan]\label{thm:sur-birational}
Symplectic uniruledness is invariant under symplectic birational cobordism. In particular, $\SUR(X)$ holds if and only if $\SUR(Y)$ holds.
\end{theorem}

\begin{proof}
The inclusion $I_X\subseteq J_Y$ gives $p^*I_X\subseteq I_Y$. Since $p^*$ is injective and $p^*[\pt_X]=[\pt_Y]$, any class of $I_X$ outside the point line pulls back to a class of $I_Y$ outside the point line. This proves that $\SUR(X)$ implies $\SUR(Y)$.

Suppose now that $I_X=\Q[\pt_X]$. We have $i^*I_X=0$ by degree, since $S$ has positive codimension in $X$. The pair $(I_X,0)$ is therefore compatible. Reconstruction (Theorem~\ref{thm:converse-main}) shows that $V_{I_X,0}=p^*I_X=\Q[\pt_Y]$ is a GW-ideal of $Y$. As it is generated as a vector space by the point class, minimality gives $I_Y=\Q[\pt_Y]$. This proves the equivalence for a blowup.

By the Guillemin--Sternberg factorization of symplectic birational cobordisms in \cite{Guillemin-Sternberg1989}, the elementary changes are blowups, blowdowns, and $\mathbb Z$-linear deformations of the symplectic form. Deformation invariance of genus-zero GW-invariants identifies the point-generated ideals along each deformation. Applying the blowup equivalence at each of the other steps proves the theorem.
\end{proof}

\subsection{Rational connectedness under blowup and blowdown}
\label{sec:src-blowup-applications}

The criterion for $\SRC$ asks whether $I_Y$ contains $1_Y=p^*1_X$. The inclusion $I_X\subseteq J_Y$ settles this question whenever $1_X\in I_X$.

\begin{theorem}[Blowup implication]\label{thm:up-intro}
Let $Y$ be the symplectic blowup of $X$ along a smooth connected closed symplectic submanifold of complex codimension at least two. Then
\[
   \SRC(X)\ \Longrightarrow\ \SRC(Y).
\]
\end{theorem}

\begin{proof}
If $X$ is $\SRC$, then $I_X=H(X)$, hence $J_Y=H(X)$. By the recovery formula \eqref{eq:blowup-coefficient-ideals}, $1_X\in J_Y$ gives $1_Y\in I_Y$. A cup-ideal containing the unit is the whole cohomology ring, so $Y$ is $\SRC$.
\end{proof}

In terms of Proposition~\ref{prop:src-tree-criterion}, the theorem says that a nonzero primary tree invariant of $X$ with two point insertions implies the existence of one on $Y$. The proof allows both the tree and its effective classes to change under blowup.

We next consider the bidirectional‌ implication, i.e., implication for both blowups and blowdowns. We call a symplectic center $(S,\omega_S)$ \textbf{sphere-free} if it admits an $\omega_S$-compatible almost complex structure for which there are no nonconstant pseudoholomorphic spheres. This includes centers with $\omega_S|_{\pi_2(S)}=0$, by the energy identity.

\begin{theorem}[Bidirectional‌ implication]\label{thm:blowdown-implication}
If $S$ is sphere-free or $i^*I_X=0$, then
\[
   \SRC(Y)\quad\Longleftrightarrow\quad\SRC(X).
\]
For a sphere-free center the center component is $K_Y=H(S)\smile i^*I_X$. If $i^*I_X=0$, then $I_Y=p^*I_X$.
\end{theorem}

\begin{proof}
For a sphere-free center the moduli spaces of genus-zero stable maps in nonzero classes are empty for the almost complex structure in the definition. All positive-class GW-operators of $S$ therefore vanish. The degree-zero operators preserve every graded cup-ideal by Lemma~\ref{lem:gw-degree-zero}, so the $\operatorname{GW}_{S|X}$-ideal $K_X$ of Proposition~\ref{prop:src-no-ambient-enlargement} is the ordinary cup-ideal $H(S)\smile i^*I_X$. For $\theta\in H(S)$ and $x\in I_X$ the projection formula gives
\[
   i_*\bigl(\theta\smile i^*x\bigr)=i_*\theta\smile x\in I_X.
\]
Hence $i_*K_X\subseteq I_X$.

If $i^*I_X=0$, then $K_X=0$ and $i_*K_X\subseteq I_X$. Consequently, $I_Y=p^*I_X$ by \eqref{eq:src-compatible-minimal-formula}.

Applying Proposition~\ref{prop:src-no-ambient-enlargement} gives the assertion about the equivalence of $\SRC$.
\end{proof}

For example, a point is sphere-free. If $X$ fails $\SRC$, its minimal GW-ideal $I_X$ has zero degree-zero part, so its pullback to a point is zero. Thus a blowup at a point satisfies $I_Y=p^*I_X$ in this case and $I_Y=H(Y)$ when $X$ is $\SRC$. By iteration, $\SRC$ is invariant under any sequence of point blowups and blowdowns.

For an arbitrary center the saturation in Theorem~\ref{thm:saturation} can involve further steps. If $I_X$ is proper, then $Y$ is $\SRC$ precisely when these successive restrictions and Gysin images, together with the respective GW-operations, generate the ambient unit $1_X$.

\subsection*{Acknowledgements}
This work was supported by the National Natural Science Foundation of China (No.~12071322) and by the Sichuan Science and Technology Program (No.~2026NSFSC2035).

\subsection*{AI disclosure}
ChatGPT (OpenAI) was used in drafting and revising the manuscript and in exploring the localization argument. The authors take full responsibility for all mathematical claims, proofs, references, and the final text.

\bibliographystyle{amsplain}
\bibliography{chengyong}
\end{document}